\documentclass[hidelinks, 12pt]{amsart}

\usepackage[utf8]{inputenc}
\usepackage{tikz-cd}
\usepackage{eucal}
\usepackage{upgreek}
\usepackage{pdfsync}
\usepackage[all, cmtip]{xy}
\usepackage{amsfonts}
\usepackage{amsmath}
\usepackage{amssymb}
\usepackage{amscd}
\usepackage{color,xcolor}
\usepackage{amsthm}
\usepackage{amsxtra}
\usepackage{bm}
\usepackage{bbm}
\usepackage{comment}
\usepackage{graphicx}
\usepackage{mathrsfs}
\usepackage[numbers,sort]{natbib}
\usepackage{isomath}
\usepackage{enumitem}
\usepackage{latexsym} 
\usepackage{dsfont}
\usepackage{url}
\usepackage{mathtools}
\DeclareFontFamily{U}{mathx}{\hyphenchar\font45}
\DeclareFontShape{U}{mathx}{m}{n}{
      <5> <6> <7> <8> <9> <10>
      <10.95> <12> <14.4> <17.28> <20.74> <24.88>
      mathx10
      }{}
\DeclareSymbolFont{mathx}{U}{mathx}{m}{n}
\DeclareFontSubstitution{U}{mathx}{m}{n}
\DeclareMathAccent{\widecheck}{0}{mathx}{"71}

\renewcommand{\check}{\widecheck}

\newtheorem{thm}{Theorem}
\newtheorem{mainresult}{}

\newtheorem*{mainthmprime}{Main Theorem$'$}
\newcommand{\MTprime}{\hyperref[thm:main-bumpy]{Main Theorem$'$}}

\newtheorem{prop}{Proposition}%[section]
\newtheorem{lma}[prop]{Lemma}

\theoremstyle{definition}

\theoremstyle{remark}

\newtheorem{rmk}[prop]{Remark} %[subsection]
\newtheorem{ex}[prop]{Example}
\newtheorem{qtn}[prop]{Question}

\DeclarePairedDelimiter\ceil{\lceil}{\rceil}

\DeclarePairedDelimiter\floor{\lfloor}{\rfloor}

\def\mrm#1{{\mathrm{#1}}}

\def\cl#1{{\mathcal{#1}}}

\newcommand{\R}{{\mathbb{R}}}
\newcommand{\Z}{{\mathbb{Z}}}

\newcommand{\Q}{{\mathbb{Q}}}
\newcommand{\N}{{\mathbb{N}}}

\newcommand{\bK}{{\mathbb{K}}}
\newcommand{\HH}{{\mathbb{H}}}

\newcommand{\red}[1]{{\color{red} #1}}

\newcommand{\al}{\alpha}

\newcommand{\eps}{\epsilon}
\newcommand{\ep}{\eps}

\newcommand{\cB}{\mathcal{B}}

\renewcommand{\bar}[1]{\overline{#1}}

\renewcommand{\hat}[1]{\widehat{#1}}

\renewcommand{\geq}{\geqslant}
\renewcommand{\leq}{\leqslant}

\DeclareMathOperator{\kz}{{\mrm{KZ}}}

\def\H2{H^{(2)}}
\def\F{\mathbb F}

\DeclareMathOperator{\RFH}{RFH}
\DeclareMathOperator{\SH}{SH}
\DeclareMathOperator{\charac}{char}

\usepackage[hyperindex]{hyperref}

\newcommand{\esemail}{egor.shelukhin@umontreal.ca}

\newcommand{\jznote}[1]{{\textbf{{\color{blue} #1}}}}
\newcommand{\zjnote}[1]{{\textbf{{\color{orange} #1}}}}
\newcommand{\jwnote}[1]{{\textbf{{\color{purple} #1}}}}

\begin{document}
	
\title[Hyperbolic to infinitely many geodesics on spheres]{Hyperbolic to infinitely many geodesics on spheres}

\author{Egor Shelukhin}
\email{\esemail}
\address{Department of Mathematics and Statistics, University of Montreal, C.P. 6128 Succ.  Centre-Ville Montreal, QC H3C 3J7, Canada}

\author{Jun Zhang}
\email{jzhang4518@ustc.edu.cn}
\address{The Institute of Geometry and Physics, University of Science and Technology of China, 96 Jinzhai Road, Hefei Anhui, 230026, China}

\begin{abstract}
Let $(S^n,F)$ be a Finsler sphere of dimension $n\geq 4$ with reversibility $\rho$ and flag curvature $K$ satisfying $\bigl(\frac{\rho}{\rho+1}\cdot\frac{n+1}{n-1}\bigr)^2<K\leq 1.$ We prove that one even hyperbolic prime closed geodesic yields infinitely many geometrically distinct prime closed geodesics. The same conclusion holds for one odd hyperbolic prime closed geodesic when $n$ is odd, or for two geometrically distinct hyperbolic prime closed geodesics of arbitrary parity. Here the parity of a hyperbolic geodesic is the parity of the number of its Floquet multipliers in $(-1,0)$. For bumpy metrics we need only assume the weaker pinching condition $\bigl(\frac{\rho}{\rho+1}\bigr)^2<K\leq 1.$

The proof has three new ingredients. First, assuming that there are only finitely many prime closed geodesics, we use the product structure in filtered Rabinowitz Floer homology and Bockstein exact sequences to prove that the boundary depth of symplectic homology over $\Z/q^m\Z$ is finite and bounded uniformly in the odd prime $q$ for a fixed exponent $m \geq 1.$  Second, for good iterates, we use the dependence of the local BV operator on covering multiplicities, while for bad iterates we compare filtered symplectic homology with coefficients in $\Z$ and in $\mathbb F_2$. Third, we prove and use a refinement of the common index jump theorem in which the iteration multiplicity of a prescribed geodesic is of the form $Qp$ for a fixed number $Q$ and infinitely many primes $p$, which is of independent interest.
\end{abstract}

%\subjclass[2010]{53D12, 53D40, 37J05}

\maketitle

\tableofcontents

\section{Background and main results}

\subsection{Background} \label{ssec-intro-background}

The investigation of closed Finsler geodesics on the $n$-dimensional sphere $S^n$ has a rich history. Call a non-constant closed geodesic {\em prime} if it is not an iteration of another {closed geodesic} of smaller period. A classical theorem of Gromoll and Meyer proves the existence of infinitely many prime closed geodesics on a closed simply connected Riemannian manifold whenever the degree $d$ Betti number of its free loop space over a field is unbounded {as a function of $d$ \cite{GromollMeyer}}. For spheres, and more generally for compact rank-one symmetric spaces, these Betti numbers are in fact bounded, see for example \cite{CJY}. Nevertheless, on an arbitrary Riemannian $S^2$, the work of Bangert and Franks confirms the existence of infinitely many prime closed geodesics \cite{Bangert93,Franks92}. Hingston further provided a homological proof of this result and showed that the number of such geodesics of length at most $L$ grows at least as fast as $L/\log L$ \cite{Hingston93}. A recent preprint generated by an internal model of ChatGPT claims a proof of the existence of infinitely many prime closed geodesics for every smooth Riemannian metric on $S^n$ where $n\geq 2$ \cite[Theorem~1.1]{OpenAISpheres}; see also the forthcoming work of {Mazzucchelli--Shelukhin} \cite{MS}. Moreover, an AI-generated extension to other simply connected compact rank-one symmetric spaces (for brevity, CROSS) has appeared in \cite[Theorem~1.1]{ChenDengZhang}. These arguments for Riemannian spheres are expected to work equally well for reversible Finsler metrics.

For an irreversible Finsler metric, a reversed geodesic need not be a geodesic anymore, and if it is, then its two orientations may have different lengths. Katok constructed irreversible Finsler metrics on $S^n$ with only finitely many prime closed geodesics \cite{Katok73}. Ziller showed that one can arrange there to be exactly ${\kz}_n := 2\lfloor(n+1)/2\rfloor$ oriented prime closed geodesics on $S^n.$ Note that ${\kz}_n = n$ for $n$ even and ${\kz}_n = n+1$ for $n$ odd. Moreover, all of these closed geodesics are elliptic, meaning that every eigenvalue of the Poincar\'e return map lies on the unit circle \cite[Sections~1--2]{Ziller83}, and strongly non-degenerate, meaning that these eigenvalues are not roots of unity. On $S^2$, the two prime closed geodesics of the Katok--Ziller metric run once around the same equator but in opposite directions. They have the same image on the sphere but represent distinct orbits of the geodesic flow.

Furthermore, Ziller \cite{Ziller83} conjectured that a Finsler metric on $S^n$ must have at least $n$ prime closed geodesics, while Anosov conjectured the stronger estimate ${\kz}_n$ \cite{Anosov-ICM}. Bangert and Long proved that every Finsler metric on $S^2$ has at least two prime closed geodesics in \cite[Theorem~1.1]{BangertLong}. Under a curvature pinching assumption, the lower bound of ${\kz}_n$ was established for $S^{2m}$ in \cite{DuanXie}, and under a curvature pinching and non-degeneracy assumption it was proved for all $S^n$ in \cite{Wang-Anosov}, while for bumpy metrics, under hypotheses on the Morse indices of the prime closed geodesics which follow from suitable curvature conditions, sharp lower bounds of this type were proved in \cite{DuanLongWang-cross} for compact simply connected manifolds with the rational cohomology of a CROSS.

Finally, a folklore conjecture in the spirit of Hofer and Zehnder \cite{HZ-book} (see for example \cite{S-HZ}, \cite{CGG} for its analogues in other related cases) states that if a Finsler metric on $S^n$ has strictly more than $\kz_n$ prime closed geodesics, then it must have infinitely many. This ``$\kz$-or-infinity conjecture'' was completely solved for $S^2$ as a special case of the main result of \cite{CGHHL}. In higher dimensions it is mostly open, yet we refer to \cite{DuanLongWang-cross, DuanXie-elliptic} for initial progress in this direction.

\smallskip

In a related direction, which can be considered to be a preparation for approaching the $\kz$-or-infinity conjecture, Katok's example suggests asking whether finiteness of the number of prime closed geodesics is still possible if one prime closed geodesic is hyperbolic. A closed geodesic is called hyperbolic if its Poincar\'e return map has no eigenvalue on the unit circle. Hingston proved that a Riemannian sphere on which every prime closed geodesic is hyperbolic carries infinitely many prime closed geodesics \cite[(6.2)]{Hi84}. Rademacher explained how this argument extends to Finsler spheres \cite[Theorem~7.12]{RadMorse}. Curvature pinching also imposes useful control. For instance, if the flag curvature satisfies $(\rho/(\rho+1))^2<K\leq 1$, where $\rho$ is the reversibility, Duan proved that a Finsler sphere with only finitely many prime closed geodesics has at least two elliptic ones \cite[Theorem~1.1]{DuanElliptic}. Under a stronger pinching assumption in dimension $n\geq 4$, Duan and Xie obtained at least $2\lfloor n/2\rfloor-1$ non-hyperbolic prime closed geodesics in the situation of finitely many prime closed geodesics \cite[Theorem~1.2]{DuanXie}. For instance, for a Finsler metric on $S^4$ with only 4 prime closed geodesics, there could be three non-hyperbolic and one hyperbolic. 

\smallskip

There is a contact-geometric generalization of this question. Denote by $(S^n, F)$ an $n$-dimensional sphere equipped with a Finsler metric $F$. The restriction of the canonical Liouville form to the unit cosphere bundle $S^*S^n$ of $(S^n, F)$ is a contact form. One can identify its Reeb flow with the unit-speed geodesic flow of $F$ \cite[Section~1]{Ziller83}. Thus, a prime closed geodesic lifts to a prime closed Reeb orbit whose period is the length of the geodesic. Moreover, being hyperbolic is also preserved under the lifting. The recent two-or-infinity theorem of Cristofaro-Gardiner, Hryniewicz, Hutchings and Liu for Reeb flows on closed three-manifolds with torsion first Chern class applies to $S^*S^2$. In particular, they prove that every Finsler $S^2$ has either two or infinitely many prime closed geodesics; moreover, a single hyperbolic geodesic implies the existence of infinitely many prime closed geodesics \cite[Theorem~1.1 and Corollaries~1.4 and~1.8]{CGHHL}.

In higher dimensions, let $\alpha$ be a {non-degenerate} contact form supporting the standard contact structure on $S^*S^n$, with $n\geq 3$. If every closed Reeb orbit has Conley--Zehnder index at least $n-1$, then $\alpha$ carries at least $\kz_n$ simple {(i.e. prime)} closed Reeb orbits \cite[Corollary~2.10]{AM17}, \cite[Theorem~1.6]{GG-LS}. Under nondegeneracy and a weaker index hypothesis, Ginzburg, G\"urel, and Macarini proved that if there are only finitely many simple closed Reeb orbits, then at least $n$ of them are non-hyperbolic for even $n$, and at least $n-1$ are non-hyperbolic for odd $n$ \cite[Corollary~2.11]{GGM18}.
%These bounds coincide with Katok's examples.
\smallskip

On the standard contact sphere $S^{2n-1}$, examples of contact forms with finitely many prime Reeb orbits are the irrational ellipsoids in $\R^{2n}$, with only one prime closed orbit in each complex coordinate line. These ellipsoids should be considered as analogues of the contact forms on $S^*S^n$ provided by the {Katok--Ziller} metrics. Hofer, Wysocki and Zehnder introduced dynamical convexity in their study of strictly convex energy surfaces in $\R^4$ \cite{HWZ98}. On $S^{2n-1}$, the condition asks that every closed orbit have a Conley--Zehnder index of at least $n+1$ \cite[Section~1.2]{CGG}. For dynamically convex Reeb flows on the standard contact sphere, {\c C}ineli, Ginzburg and G\"urel proved that there are always at least $n$ prime closed orbits \cite[Theorem~A]{CGG}. Moreover, under a slightly weaker assumption, {\c C}ineli, Ginzburg, G\"urel and Mazzucchelli proved that the presence of one hyperbolic orbit implies infinitely many prime closed orbits \cite[Theorem~A]{CGGM}. 

\smallskip

This paper studies the situation that mixes the settings of \cite[Theorem~1.6]{GG-LS} and \cite[Theorem~A]{CGGM}: whether, under a curvature assumption, the existence of a hyperbolic closed geodesic on a Finsler sphere implies the existence of infinitely many prime closed geodesics. Such an implication is explicitly stated as an open problem in Long's survey \cite[Conjecture 4]{Long11}. Beyond the results recalled above, little was known about it for higher-dimensional Finsler spheres. To our knowledge, the results described below are the first in which a single hyperbolic closed geodesic suffices. 

\subsection{Main results}

We call a hyperbolic prime closed geodesic {\em even} if its linearized Poincar\'e return map has an even number of eigenvalues in $(-1,0)$, counted with algebraic multiplicity, and {\em odd} otherwise. For more details, see Section~\ref{ssec:pinching}. Also, we say that two prime closed geodesics $c_1,c_2$, parametrized by arc-length, are \emph{geometrically equivalent} if there is $s\in\R$ such that $c_2(t)=c_1(t+s)$ for all $t\in \R$, that is, if they coincide up to a shift of the parameter. Otherwise they are called \emph{geometrically distinct}. In particular, when the Finsler metric $F$ is reversible, then if $c$ is a closed geodesic, its reverse $\overline{c} :=\{c(-t)\}_{t \in \R}$ is also a closed geodesic, but they are considered geometrically distinct.

\begin{mainresult}\label{thm:main}
Let $(S^n,F)$ be a Finsler sphere of dimension $n\geq 4$, with reversibility $\rho$ and flag curvature $K$. Suppose that
\begin{equation} \label{pinching-main-thm}
\left(\frac{\rho}{\rho+1}\cdot\frac{n+1}{n-1}\right)^2<K\leq1. \end{equation}
Then $(S^n,F)$ has infinitely many geometrically distinct prime closed geodesics under any of the following hypotheses:
\begin{enumerate}[label={\normalfont Case \Alph*:},leftmargin=*,nosep]
\item There is an even hyperbolic prime closed geodesic.
\item There is an odd hyperbolic prime closed geodesic and $n$ is odd.
\item There are two geometrically distinct hyperbolic prime closed geodesics.
\end{enumerate}
\end{mainresult}

It is worth mentioning that when $F$ is reversible, if $c$ is a hyperbolic closed geodesic of $(S^n, F)$, then its reverse $\overline{c}$ is a hyperbolic closed geodesic of $(S^n, F)$, which is also geometrically distinct from $c$ as mentioned above. Therefore, Case C includes this situation, and it furthermore simplifies the statement of \ref{thm:main} as follows: for $(S^{n}, F),$ $n \geq 4,$ with $F$ reversible, if the pinching condition $(\frac{n+1}{2(n-1)})^2 < K \leq 1$ is satisfied, then the existence of a hyperbolic closed geodesic (either even or odd) implies infinitely many geometrically distinct prime closed geodesics. Note, however, that if the proof in \cite{OpenAISpheres} is correct (see also \cite{MS}) and extends to reversible Finsler metrics, then every reversible Finsler metric on $S^n$ has infinitely many prime closed geodesics, without assumptions on the curvature or on hyperbolicity. The main new content of \ref{thm:main} therefore concerns irreversible metrics.

\begin{rmk} The \ref{thm:main} does not cover the case where $n$ is even and the only hyperbolic prime closed geodesic $z$ is odd. We briefly explain where our argument breaks down. On the one hand, for even $n$, the group $\SH_*(D^*S^n; \Z)$ has 2-torsion (see the last paragraph in Section~\ref{ssec-background-RFH}), so the comparison between the coefficients $\Z$ and $\F_2$ in Case B fails: a class $[v]$ with $2[v]=0$ need not vanish. On the other hand, for even $n$ the argument of Case A uses that $d=k_1\mu(z)$ is divisible by $2(n-1)$. Since $n-1$ and $\mu(z)$ are odd, this forces $k_1$ to be even. Then $z^{k_1}$ is a bad iterate; its local homology over $\Q$ vanishes by (\ref{eq:prelim-local-operators}), and the argument of Case A does not apply. \end{rmk}

\begin{rmk} \label{rmk:improve-Case-B} {For $(S^n, F)$, a Finsler sphere of odd dimension $n \geq 3$, the conclusion of \ref{thm:main} for Case B still holds under a weaker pinching condition 
\begin{equation} \label{weaker-pinching-Case-B} 
\left(\frac{\rho}{\rho+1}\cdot\frac{n}{n-1}\right)^2<K\leq1. 
\end{equation}
This corresponds to the case $a=1$ in the hypothesis of Lemma \ref{lma:pinching}. The step that can be improved is the last inequality in \eqref{est-n-Case-B}; see the last paragraph of the proof of Case B in Section~\ref{sec-proof}, which also gives the required choice $\eta< \min_{1 \leq i \leq r} \hat{\mu}(x_i) - n$. The dimension $n=3$ is included because only degrees $d, d+1$ need to be excluded, as shown in the paragraph right above \eqref{est-n-Case-B} (for comparison, in Case A, the entire interval $[d-1,d+2]$ needs to be avoided). Note that the pinching condition (\ref{weaker-pinching-Case-B}) covers $n=3$ (which is $\frac{9}{4} (\frac{\rho}{\rho+1})^2< K \leq 1$). By contrast, the pinching condition in \ref{thm:main} excludes the case $n=3$ (since otherwise $(\frac{\rho}{\rho+1}\cdot\frac{3+1}{3-1})^2<1$ would imply that $\rho<1$).} \end{rmk} 

If the metric is bumpy, we may relax the pinching condition by the factor $(\frac{n+1}{n-1})^2$, which also allows us to include certain Finsler metrics on $S^3.$

\phantomsection\label{thm:main-bumpy}
\begin{mainthmprime}[bumpy Finsler metrics]
Let $(S^n,F)$ be a bumpy Finsler sphere of dimension $n\geq4$, with reversibility $\rho$ and flag curvature $K$. Suppose that
\[
\left(\frac{\rho}{\rho+1}\right)^2<K\leq1.
\]
Then $(S^n,F)$ has infinitely many geometrically distinct prime closed geodesics under any of the following hypotheses:
\begin{enumerate}[label={\normalfont Case \Alph*:},leftmargin=*,nosep]
\item There is an even hyperbolic prime closed geodesic.
\item There is an odd hyperbolic prime closed geodesic and $n$ is odd.
\item There are two geometrically distinct hyperbolic prime closed geodesics.
\end{enumerate}
Moreover, the conclusion in Case B also holds for $n=3$. 
\end{mainthmprime}

The \ref{thm:main} has a contact-geometric formulation. Recall that a Finsler metric $F$ on $S^n$ induces the contact form $\alpha_F=\lambda_{\mathrm{can}}|_{\partial D^*_F S^n}$ on the unit cosphere bundle $S^*S^n$, where $\lambda_{\mathrm{can}}$ is the canonical $1$-form of $T^*S^n$ and $D^*_F S^n$ is the unit codisc bundle of $F$, and the closed geodesics of $F$ correspond to the closed Reeb orbits of $\alpha_F$. In a more general setting $(S^*S^n, \ker\alpha)$ with $n \geq 4$ and $\alpha$ defining the standard contact structure on $S^*S^n$, by the same proof, we can obtain the following result.  

\begin{thm} If the mean index of every closed Reeb orbit $\gamma$ satisfies $\hat{\mu}(\gamma)>n+1$, then $\alpha$ admits infinitely many geometrically distinct prime closed Reeb orbits in Cases A, B, and C as in the conclusion of \ref{thm:main} (after replacing closed geodesics with closed Reeb orbits).\end{thm} Here, the indices are taken in the canonical class of trivializations. Moreover, Lemma~\ref{lma:pinching}, applied with $a=2$, precisely yields this mean index condition when we identify the closed geodesics in $(S^n, F)$ with closed Reeb orbits in $(S^*S^n, \alpha_F)$, with the corresponding gradings. If $\alpha$ is non-degenerate, the hypotheses can be relaxed as in the bumpy case: it suffices to assume that every prime closed Reeb orbit $x$ satisfies $\mu(x) \geq n-1$ and $\hat{\mu}(x)>n-1$; then the conclusion holds for $n\geq 4$ in Cases A and C, and for $n \geq 3$ in Case B. We state the main results in terms of a Finsler metric to allow a more direct comparison with the literature on closed geodesics on Finsler spheres.

\begin{ex} \label{ex-ellipsoid} We provide an example showing that the hypotheses of the \ref{thm:main} are not vacuous. We will demonstrate this for Case A. Given a set $\vec{a} = (a_1, a_2, ..., a_5) \in \R^5_{>0}$ satisfying $a_1<a_2 \leq a_3 \leq a_4<a_5$, consider a (real) 4-dimensional ellipsoid defined by 
\[ E(\vec{a}) := \left\{(x_1, ..., x_5) \in \R^5 \,\bigg| \, \frac{x_1^2}{a_1^2} + \cdots +\frac{x_5^2}{a_5^2} = 1\right\}. \]
Topologically it is an $S^4$, its semi-axes are $a_1, ..., a_5$, and denote by $g'$ the Riemannian metric on $E(\vec{a})$ induced from $\R^5$. Then, by the Gauss equation \cite[Chapter~6, Theorem~2.5]{doCarmo92}, the
sectional curvature $K_{g'}$ on $(E(\vec a), g')$ satisfies $\frac{\min K_{g'}}{\max K_{g'}} > (a_1/a_5)^6$. Then consider the rescaled Riemannian metric $g:= \max K_{g'} \cdot g'$. We claim that as long as $\frac{a_1}{a_5}>(\frac{5}{6})^{1/3} \approx 0.941$, the pinching condition in (\ref{pinching-main-thm}) is satisfied for $(E(\vec{a}), g)$. Indeed, in this Riemannian case, $\rho=1$ and $n=4$, then 
\[ \left(\frac{1}{2} \cdot \frac{4+1}{4-1}\right)^2 = \left( \frac{5}{6}\right)^2 <\left(\frac{a_1}{a_5}\right)^6<\frac{\min K_{g'}}{\max K_{g'}} = \min K_g \leq K_g \leq 1.    \]
Moreover, consider the ellipse $z: = E(\vec{a}) \cap \{x_2 = x_3 = x_4 = 0\}$. It is an even non-degenerate hyperbolic closed geodesic. Indeed, the linearized Poincar\'e return map of $z$ commutes with the differentials of the reflections $x_k \mapsto -x_k$, $k = 2,3,4$, which are isometries fixing $z$ pointwise, so it is the direct sum of the linearized Poincar\'e return maps of $z$ in the three totally geodesic two-dimensional ellipsoids $E(\vec a) \cap \{x_i = x_j = 0\}$, $2 \leqslant i < j \leqslant 4$. In each of them $z$ is the middle-length principal ellipse, which is hyperbolic \cite[Theorem~2.1]{KnieperWeiss94} of Morse index~$2$ \cite[Section~3.5]{Klingenberg95}; by the parity relation in Section~2.2, its two Floquet multipliers are positive. Hence the linearized Poincar\'e return map of $z$ has no eigenvalues in $(-1,0)$ (all the eigenvalues are positive). Then \ref{thm:main} applies. In fact, in this case, the symmetry readily implies that there are infinitely many geometrically distinct closed geodesics on $(E(\vec a), g)$: the two-dimensional ellipsoid $E(\vec a) \cap \{x_3 = x_4 = 0\}$ is totally geodesic, and it carries infinitely many closed geodesics by \cite{Bangert93, Franks92} (see also \cite[Section~3.5]{Klingenberg95}).

Now, let us break the symmetry by a Randers  perturbation 
\[ F_{\beta}(x,v) := \sqrt{g(v,v)} + \beta_x(v) \qquad v \in T_xE(\vec{a}) \]
where $\beta$ is a smooth 1-form on $E(\vec{a})$ such that $d\beta \neq 0$ and $\|\beta\|_g<1$. We require $d\beta \neq 0$ because a closed 1-form on $E(\vec{a}) \simeq S^4$ is exact, and for an exact $\beta$ the metric $F_{\beta}$ has the same geodesics as $g$, up to reparametrization. Then this is an irreversible Finsler metric on $E(\vec{a})$. When $\|\beta\|_{C^2}$ is sufficiently small, the reversibility $\rho(F_\beta)=\frac{1+b}{1-b}$, where $b:=\max_x\|\beta_x\|_g$, is close to $1$, and, up to a rescaling as from $g'$ to $g$ above, the flag curvature of $F_{\beta}$ is sufficiently close to $K_g$, so the pinching condition (\ref{pinching-main-thm}) still holds; here the smallness of $\|\beta\|_{C^2}$ is used, since the flag curvature involves the second derivatives of $\beta$. Moreover, since a non-degenerate periodic orbit persists under a $C^1$-small perturbation and its Floquet multipliers depend continuously on the perturbation, we know there exists an even hyperbolic closed geodesic $z_{\beta}$ in $(E(\vec{a}), F_{\beta})$, perturbed from $z$ above. Then \ref{thm:main} applies and implies the existence of infinitely many geometrically distinct prime closed geodesics on $(E(\vec{a}), F_{\beta})$, which is less obvious than $(E(\vec{a}), g)$ above. This illustrates Case A in \ref{thm:main}.

\end{ex}

The proof {of the \ref{thm:main}} involves three new elements of independent interest, two of which we formulate below as separate theorems. The first key new element in the proof is the upper bound on the lengths of the finite bars in the barcode of the filtered symplectic homology over a field $\bK$ of the unit cosphere bundle $S^*S^n$, denoted by $\cB(S^*S^n, \al; \bK)$; see Section~\ref{ssec-per-mod-RFH}. The proof of this ingredient appears in Section \ref{sec:proof Rab} and is based on the multiplicative structure of Rabinowitz Floer homology.

We recall that the length of a finite bar $(a,b]$ is defined to be $b -a.$ {For a coefficient ring $R$, one can also define the persistence module of symplectic homology of $S^*S^n$ over $R$, denoted by $V=V(S^*S^n, \alpha; R)$. In this case, there generally is no barcode, and we use the {\it boundary depth} $\beta(V) \in [0, \infty]$ of $V$ instead. It is defined to be the infimum of the set of numbers $B>0$ such that, for every $t \in \R$, every element of $V^t$ that maps to zero in $V^{\infty}$ already maps to zero in $V^{t+B}$; see (\ref{eq:dfn-bd}). Over a field, $\beta(V)$ is precisely the supremum of the lengths of the finite bars in the barcode.} 

\begin{thm}[Uniform bound on the {boundary depth}]\label{thm: fin}
Let $\al$ be a contact form on $S^*S^n$ for $n \geq 3$  that defines the standard contact structure and has finitely many prime periodic Reeb orbits, all of whose mean indices are non-zero. Then there exists a constant $C$ depending only on $\al$ such that the following statements hold:
\begin{itemize}
    \item[(i)] For every field $\bK$, every finite bar in the barcode $\cB(S^*S^n, \al; \bK)$ is of length at most $C$.
    \item[(ii)] For every prime $q$ such that $\SH_*(D^*S^n; \Z)$ has no $q$-torsion, that is, for every prime $q$ if $n$ is odd and for every odd prime $q$ if $n$ is even, and every integer $m \geq 1$, the boundary depth of $V(S^*S^n, \alpha; \Z/q^m\Z)$ is at most $mC$. 
\end{itemize} \end{thm}

Another key element of the proof generalizes the classical common index jump theorem on closed Reeb orbits, but allows for prime iterates of one of the orbits, up to a uniform multiplicative constant. Its proof appears in Section \ref{sec:cijt} and uses methods from number theory related to the work of Vinogradov on exponential sums over primes.

\begin{thm}[Quasi-prime common index jump] \label{thm-reeb-quasi-prime-cijt}
Let $(M^{2n-1},\ker \alpha)$ be a closed contact manifold, where $n\geq2$, and $x_1,\ldots,x_r$ be a finite collection of geometrically distinct simple closed Reeb orbits with positive\footnote{On a general $(M, \xi=\ker \alpha)$, the mean index $\hat\mu(x_i)$ depends on the trivialization, so here the positivity of $\hat{\mu}(x_i)$ is understood with respect to a fixed choice of trivialization of $\xi$ along these orbits (see Section~\ref{sec-reeb}); the positivity depends on this choice.} mean indices $\widehat{\mu}(x_i)>0,$ $1 \leq i \leq r$. Fix an integer $N \geq 1$. Then there exists a natural number $Q$, divisible by $N$ and depending only on $N$ and the orbits, with the following property. For every integer $\ell_0 \geq 1$ and real $\eta>0$, there are infinitely many primes $p\geq3$ and positive integers $k_1,\ldots,k_r,d$, {all divisible by $N$, satisfying}
\[ k_1=Qp, \qquad k_i>\ell_0 \quad\mbox{for every }i, \]
such that, for every $i$ and every $1\leq\ell\leq\ell_0$,
\begin{align}
|k_i\widehat{\mu}(x_i)-d|&<\eta, \label{reeb-qp-mean}\\
\mu_\pm(x_i^{k_i+\ell})&=d+\mu_\pm(x_i^\ell), \label{reeb-qp-positive}\\
\mu_\pm(x_i^{k_i-\ell})&=d-\mu_\mp(x_i^\ell)+b_+(x_i^\ell)-b_-(x_i^\ell). \label{reeb-qp-negative}
\end{align}
Moreover,
\begin{equation} \label{reeb-qp-center}
d-(n-1)\leq\mu_-(x_i^{k_i})\leq\mu_+(x_i^{k_i})\leq d+(n-1).
\end{equation}
Every $k_i$ and $d$ tend to infinity along these choices as $p\to\infty$.
\end{thm}

\subsubsection{Outline of the proof of the \ref{thm:main}} We briefly explain the way these ingredients come together in the proof of our main theorem.

Assume that $x_1, ..., x_r$ are all the prime closed geodesics, with $z=x_1$ hyperbolic. Then Theorem~\ref{thm-reeb-quasi-prime-cijt} gives recurrence events $k_1,\ldots, k_r, d$ with $k_1=Qp$ where $p$ is an arbitrarily large prime, $Q$ is fixed, and $k_i$ satisfy $|k_i\hat{\mu}(x_i)-d|<\eta$, and finally $d=k_1\mu(z)$. As in \cite{CGGM}, working on a Hamiltonian Floer model identified with the filtered symplectic homology, take the (Hamiltonian) Floer generators $\check{\gamma}$ and $\hat{\gamma}$ coming from a perturbation of $z^{k_1}$, whose degrees are $d$ and $d+1$, respectively. 

The argument then proceeds in two main steps. On one hand, we prove that for large $p$, there is no boundary element in the Hamiltonian Floer chain complex that has $\check{\gamma}$ or $\hat{\gamma}$ as its highest action term. On the other hand, in each of the cases of the \ref{thm:main}, we prove that such a boundary element must in fact exist. 

To show that the boundary element cannot exist, we rely primarily on Theorem \ref{thm: fin}. It implies that such a boundary would have a primitive at most $B$ higher in action than that of $\check{\gamma}, \hat{\gamma}$, for some constant $B$ that is independent of $p$. Then, a Floer cylinder of energy at most $B$ joins $\check{\gamma}$ or $\hat{\gamma}$ to a generator of another orbit $x_i^j$, of degree in $[d-1, d+2]$. Moreover, the pinching condition in the hypothesis, which implies $\hat{\mu}(x_i)>n+1$, and the index bound $|j\hat{\mu}(x_i)-d|\leq n+1$ yield $j=k_i$ (when $\eta$ in Theorem \ref{thm-reeb-quasi-prime-cijt} is sufficiently small). Therefore, the energy of this cylinder is controlled by the action-period difference of $x_i^{k_i}$ and $z^{k_1}$. However, for sufficiently large $p$, this energy is either larger than $B,$ which is impossible by construction, or smaller than the crossing energy bound of \cite{CGGM} needed to escape a neighborhood of $z^{k_1}.$ This is a contradiction.

The other new ingredients play a key role in proving that such a boundary element must in fact exist. To prove this, we will pass to homology classes. Note that when $p$ is large, our Floer complex computes the symplectic homology groups $\SH_*(D^*S^n)$ in degree $d$ and $d+1$, and the argument for each case of the \ref{thm:main} is based on some algebraic properties of these homology groups. Though $\check{\gamma}$ and $\hat{\gamma}$ are not necessarily cycles themselves, we will modify them following the argument in the previous paragraph. Explicitly, the same argument also shows that no Floer cylinder of energy at most $B+1$ goes from $\check{\gamma}$ to a generator perturbed from another orbit. So, every term appearing in $\partial \check{\gamma}$ has action strictly lower than the action of $\check{\gamma}$ by more than $B+1$. Then by Theorem~\ref{thm: fin}, $\partial \check{\gamma} = \partial h$ for some chain $h$ of action lower than $\check{\gamma}$. Then $\check{\gamma}-h$ will be our desired cycle whose highest-action term is $\check{\gamma}$. The same holds for $\hat{\gamma}$, except for some extra step in Case B.

Now, we explain the three cases, from the simplest to the most complicated. In Case C, both hyperbolic geodesics give a generator of degree $d$; then, by the previous paragraph, there are two cycles $c_1, c_2$. Since $\dim_{\F_2} \SH_d(D^*S^n; \F_2) \leq 1$, one of $c_1$, $c_2$, $c_1+c_2$ is then a boundary, and its highest action term is one of the two generators in degree $d$. In Case B, since $z$ is odd, and Theorem \ref{thm-reeb-quasi-prime-cijt} allows us to take $k_1$ even, $z^{k_1}$ is a bad iterate. This implies that $2\check{\gamma}$ enters $\partial \hat{\gamma}$  over $\Z$ (see (\ref{eq:prelim-local-operators})). On the other hand, following the previous paragraph, there exists a chain $h$ of strictly lower action such that $\hat{\gamma}-h$ is a cycle modulo $2$. Therefore, $\partial(\hat{\gamma}-h)=2v$ over $\Z$. Here, $v$ is a cycle whose highest action term is $\check{\gamma}$, and $2[v]=0$ by construction. Moreover, since $n$ is odd, $\SH_d(D^*S^n; \Z)$ is torsion-free. This implies that $[v]=0$, that is, $v$ is a boundary and so is its reduction modulo $2$.

For the most complicated one, Case A, since $z$ is even, $z^{k_1}$ is a good iterate. By the same argument as above, there are cycles denoted by $\check{c}$ and $\hat{c}$, over any coefficient ring, whose highest action terms are $\check{\gamma}$ and $\hat{\gamma}$, respectively. Suppose first that one of these generators, say $\check{\gamma}$, does not carry a spectral invariant over $\Q$; for the precise meaning of ``spectral carrier'', see the paragraph containing the equation (\ref{eq:filtration-min}). Then $\check{c}$ is homologous to a cycle $y$ of lower action (possibly $y=0$). So, $\check{c}-y$ is a boundary whose highest action term is $\check{\gamma}$ as required.

Finally, suppose that both generators carry spectral invariants; then one can show that $n$ must be odd. Then we will compare the {\em local} BV operator near $z^{k_1}$ with the {\em global} BV operator on symplectic homology. Explicitly, near $z^{k_1}$ it sends $\check{\gamma}$ to $\pm k_1 \hat{\gamma},$ see (\ref{eq:prelim-local-operators}), while on $\SH_d(D^*S^n; \Z)$, it is  the multiplication by the integer $s=d/(n-1),$ see Lemma \ref{lma:bv-odd-modtwo}. Since $d=k_1\mu(z)$, we have $s/k_1=\mu(z)/(n-1)>1$, which implies that there exists some prime $q$  dividing $\mu(z)$ (in particular, $q \leq \mu(z)$) and integer $m \geq 1$ such that $q^m \mid s$ but $q^m \nmid k_1$. Moreover, recall that the prime $p$ comes from Theorem \ref{thm-reeb-quasi-prime-cijt} and may be chosen arbitrarily large. Choose $p$ sufficiently large, say, $p>\mu(z)$, so that $q \neq p$. Since both $p,q$ are prime, we know $q \nmid p$. This implies that the power $m$ in $q^m$ does not depend on $p$. Therefore, working over the ring $\Z/q^m\Z$, the global BV operator sends the cycle $\check{c}$, obtained from $\check{\gamma}$, to a boundary (because $q^m \mid s$) but $\hat{\gamma}$ still appears in this boundary (because $q^m \nmid k_1$). Similarly to the argument in the first paragraph of this subsection, Theorem~\ref{thm: fin}(ii) then yields a Floer cylinder of uniformly bounded energy with one end on $\hat{\gamma}$. We emphasize that the independence of the power $m$ on $p$ leads to the independence of the upper bound in the conclusion of Theorem~\ref{thm: fin}(ii) on $p$. This is the crux of this subcase of Case A.

\subsubsection{Towards a Le Calvez--Yoccoz type theorem} Recall that a closed Reeb orbit is called {\it locally maximal} if it is isolated as an invariant set, i.e., it admits a neighborhood that contains no invariant set of the Reeb flow other than itself. For instance, every hyperbolic closed orbit is locally maximal. In the setting of a non-degenerate and dynamically convex contact $(S^{2n-1\geq 3}, \alpha)$, \cite[Theorem~B]{CGGM} shows that if the Reeb flow has only finitely many simple closed orbits, then no closed Reeb orbit is locally maximal. This can be regarded as a higher-dimensional analogue of the Le Calvez--Yoccoz Theorem in \cite{LeC-Y} in the Reeb dynamical setting (see also \cite[Section~4]{GG-pseudorotation}). 

It would be interesting to prove a theorem of this type in our Finsler geodesic setting. More precisely, we pose the following question:

\begin{qtn}\label{qtn-local-max} Let $(S^n, F)$ be a Finsler sphere that satisfies the pinching condition (\ref{pinching-main-thm}), and assume that it has only finitely many prime closed geodesics. Is it true that no closed geodesic of $(S^n, F)$ is locally maximal? 
\end{qtn}

Our \ref{thm:main} above answers this question for hyperbolic closed geodesics, in Cases A, B, and C. In what follows, let us briefly explain why the argument of \cite[Theorem~B]{CGGM} does not apply directly to the locally maximal situation in our setting, where the hypothesis that the given $z$ is hyperbolic is essential in our proof. Note that the crossing energy result \cite[Theorem~4.1]{CGGM} holds for every locally maximal closed orbit, so this part still stands, without hyperbolicity. The differences come from two places. 

First, the filling of $(S^{2n-1},\alpha)$ in \cite{CGGM} is a ball, with vanishing symplectic homology. Therefore, every class in the filtered symplectic homology dies after a uniform action shift (see \cite[Theorem~4.3]{CGGM}). So, a single Floer generator, corresponding to an iterate of $z$, without a short Floer cylinder already gives the desired contradiction. This involves no degree control. By contrast, in our setting, where the filling is a unit codisc bundle, its symplectic homology is non-vanishing, and such a generator may represent some non-zero homology class. Then the new ingredient in our proof, Theorem~\ref{thm: fin} above, replaces the vanishing of $\SH$ by the uniform bound on the boundary depth (which is more general). This lets us use the algebraic structure of $\SH_*(D^*S^n)$, including the BV operator, on the degrees of the two Floer generators perturbed from a certain iterate of $z$, and obtain a short Floer cylinder at one of them. 

Second, in \cite{CGGM} the dynamical convexity yields $\mu \geq n+1$ for all closed orbits (see also \cite[Remark~1.1]{CGGM}). Then, when the common index jump theorem is applied, as in Theorem~\ref{thm-reeb-quasi-prime-cijt} with iterations $k_i$, it leaves a gap between the degree windows: at least one of the two Floer generators perturbed from $z^{k_i}$ can be separated in degree from all Floer generators perturbed from other iterates $x_i^{k_i \pm \ell}$ for $\ell \geq 1$. However, in our setting, the index of a closed geodesic can be $n-1$ (note that $\SH_{n-1}(D^*S^n) \neq 0$). Therefore, when $z$ is not hyperbolic, this gap may disappear, and then the degree windows overlap.

\medskip

There are several ways to address the difficulty in the second point above, by imposing extra assumptions. For instance, one can try to control the differences $\mu(z^k)-k \hat{\mu}(z)$ by a direct study of the linearized Poincar\'e return map of $z$. By (\ref{rotation-indices}) and (\ref{hyperbolic-indices}), only the eigenvalues on the unit circle contribute. In a different direction, more globally, one can use the topology of the free loop space to control the overlap of the index windows. Explicitly, suppose $(S^n, F)$ satisfies the hypotheses of \MTprime, plus it has the minimal multiplicity in the sense that it carries exactly ${\kz}_n=2\lfloor(n+1)/2\rfloor$ prime closed geodesics, then one could argue that no closed geodesic of this $(S^n, F)$ is locally maximal (cf.~Question \ref{qtn-local-max}). The key point is that results from \cite{DuanLongWang-cross} show that the minimal multiplicity yields a unique closed prime close geodesic with index equal to $n-1$, and this uniqueness helps to control the overlap at the two ends of the index window in (\ref{reeb-qp-center}), which allows us to adapt the argument of \ref{thm:main}. More details will be provided in \cite{DSXZ}. 

Curiously, under the minimal multiplicity assumption, the argument mentioned above could also yield a rather explicit description of the barcode of the filtered symplectic homology of $D_F^*S^n$ (over $\Q$ or $\F_2$). For a systematic study of this subject, specifically for the Katok-Ziller metrics, even over $\Z$, see the forthcoming work \cite{DSX}. On the other hand, minimal multiplicity also brings us back to the ``KZ-or-infinity conjecture'' mentioned in Section \ref{ssec-intro-background}. In fact, in the setting of the bumpiness and pinching conditions in \MTprime, an affirmative answer to Question \ref{qtn-local-max} would follow directly if this conjecture were to hold. We are currently exploring this in \cite{DSXZ}. 

\section{Preliminaries}

\subsection{Notation and index formulas} \label{sec-index}
In this section, we will introduce {the necessary notation} for indices, allowing the involved paths and their iterates to be degenerate. Recall that this index theory is defined for paths $\Phi: [0,1] \to {\rm Sp}(2m)$ starting at the identity, where ${\rm Sp}(2m)$ denotes the group of symplectic linear transformations of $\R^{2m}$. We will mostly follow the notations in \cite[Section~4.1]{GG-LS}. In particular, we will use the mean index $\widehat{\mu}$, the upper and lower Conley--Zehnder indices $\mu_\pm$, and the signature multiplicities {$b_+,b_-$}. The formulas below describe separately the contributions from rotations, hyperbolic paths, and totally degenerate paths.

\subsubsection{Symplectic paths and their iterates}\label{ssec:symp-path}
Let $\Phi: [0,1] \to {\rm Sp}(2m)$ satisfy $\Phi(0)=I$, and denote its endpoint by $A=\Phi(1)$. The indices considered below depend on the homotopy class of the path with its endpoints fixed. Thus we can also regard $\Phi$ as an element of the universal covering group $\widetilde{{\rm Sp}}(2m)$. In particular, specifying the matrix $A$ alone does not specify the indices: inserting a loop into the path can change them.

For $k\in\N_{\geq1}$, the notation $\Phi^k$ denotes the $k$-fold iterate of the path. More explicitly, it is represented on the interval $[0,k]$ by
\begin{equation} \label{path-iterate}
\Phi^k(t)=\Phi(t-j)A^j \,\,\,\,\mbox{where\, $j\leq t\leq j+1$}
\end{equation}
for $j=0, \ldots, k-1$. The definitions on adjacent intervals agree, and the resulting path starts at $I$ and ends at $A^k$. We can reparametrize this path to $[0,1]$ without changing any index. Equivalently, $\Phi^k$ is the $k$-th power of $\Phi$ in $\widetilde{{\rm Sp}}(2m)$.

The path $\Phi$ is called {\it non-degenerate} if $1$ is not an eigenvalue of $A$, or equivalently, if $\det(A-I) \mathrel{\neq} 0$. It is called {\it strongly non-degenerate} if every positive iterate $\Phi^k$ is non-degenerate. This is equivalent to requiring that no eigenvalue of $A$ be a root of unity. On the other hand, $\Phi$ is called {\it totally degenerate} if all eigenvalues of $A$ are equal to $1$. Note that in this totally degenerate case, $A$ need not be the identity matrix due to the existence of nontrivial Jordan blocks. Finally, $\Phi$ is called {\it hyperbolic} if none of the eigenvalues of $A$ lies on the unit circle.

\subsubsection{The mean index and the upper and lower indices} \label{ssec:index}
For a non-degenerate path $\Phi$, denote its Conley--Zehnder index by $\mu(\Phi)\in\Z$. We use the normalization in \cite[Section~4.1]{GG-LS}: a positive planar rotation through an angle strictly between $0$ and $2\pi$ has Conley--Zehnder index $1$. The index is locally constant on the set of non-degenerate paths. In particular, it remains unchanged during a homotopy deformation as long as the endpoint {does not have the eigenvalue $1$}.

To deal with degenerate endpoints, define
\begin{equation} \label{upper-lower-definition}
\mu_-(\Phi):=\liminf_{\widetilde\Phi\to\Phi}\mu(\widetilde\Phi), \qquad \mu_+(\Phi):=\limsup_{\widetilde\Phi\to\Phi}\mu(\widetilde\Phi),
\end{equation}
where the limits are taken over non-degenerate paths $\widetilde\Phi$ starting at $I$. {In other words,} $\mu_-(\Phi)$ and $\mu_+(\Phi)$ are the smallest and largest indices obtained by sufficiently small non-degenerate perturbations of $\Phi$. Equivalently, we can view these as the lower and upper semicontinuous extensions of the Conley--Zehnder index. When $\Phi$ is non-degenerate, being locally constant yields $\mu_-(\Phi)=\mu(\Phi)=\mu_+(\Phi)$.

The mean index $\widehat{\mu}(\Phi)\in\R$ measures the asymptotic growth of these indices under iterations. It can be characterized by
\begin{equation} \label{mean-index-limit}
\widehat{\mu}(\Phi)=\lim_{k\to\infty}\frac{\mu_-(\Phi^k)}{k}=\lim_{k\to\infty}\frac{\mu_+(\Phi^k)}{k}.
\end{equation}
These limits exist and agree (which also covers the degenerate paths). By definition, the mean index satisfies $\widehat{\mu}(\Phi^k)=k\widehat{\mu}(\Phi)$ for every positive integer $k$. Moreover, our normalization assigns mean index $2$ to one full positive planar rotation. See \cite[Sections~4.1.1--4.1.2]{GG-LS} for these facts and \cite[Section~3]{SZ92} for the underlying index theory. The difference between an index and its mean is uniformly controlled by the dimension. More precisely, \cite[equation~(4.6)]{GG-LS} gives
\begin{equation} \label{mean-index-bounds}
k\widehat{\mu}(\Phi)-m\leq\mu_-(\Phi^k)\leq\mu_+(\Phi^k)\leq k\widehat{\mu}(\Phi)+m, \qquad k\geq1.
\end{equation}
From this, the mean index mainly reflects the linear growth, while the error stays bounded even in the case where the iterates are degenerate.

For the index calculations, also recall the direct-sum additivity: if $\Phi\oplus\Psi$ denotes the direct sum of two symplectic paths, then
\begin{equation} \label{index-direct-sum}
\widehat{\mu}(\Phi\oplus\Psi)=\widehat{\mu}(\Phi)+\widehat{\mu}(\Psi), \qquad \mu_\pm(\Phi\oplus\Psi)=\mu_\pm(\Phi)+\mu_\pm(\Psi).
\end{equation}
For more details, see \cite[equation~(4.5) and Lemma~4.3]{GG-LS}. Therefore, the index of a path that decomposes into symplectic blocks is precisely the sum of their indices.

\subsubsection{Rotations and hyperbolic paths}
Consider the planar rotation path
\[ R_\theta(t)=\begin{pmatrix}\cos(2\pi\theta t)&-\sin(2\pi\theta t)\\\sin(2\pi\theta t)&\cos(2\pi\theta t)\end{pmatrix}, \qquad 0\leq t\leq1, \quad \theta\in\R. \]
The sign of $\theta$ specifies the direction of rotation. Since $R_\theta^k$ is represented, after reparametrization, by $R_{k\theta}$, the planar index formula in \cite[equation~(4.1)]{GG-LS} and the definition of $\mu_\pm$ in \eqref{upper-lower-definition} give
\begin{equation} \label{rotation-indices}
\widehat{\mu}(R_\theta^k)=2k\theta, \qquad \mu_\pm(R_\theta^k)=\begin{cases}2\floor{k\theta}+1,&k\theta\notin\Z,\\2k\theta\pm1,&k\theta\in\Z.\end{cases}
\end{equation}
To explain the second case: a small perturbation of the rotation number to $k\theta-\ep$ has Conley--Zehnder index $2 k \theta -1$, while a perturbation to $k\theta +\ep$ has index $2 k \theta +1$. These are the lower and upper indices at the degenerate endpoint. 

For a hyperbolic path, every positive iterate {remains hyperbolic}, and the associated Conley--Zehnder index equals its mean index. This implies the following relation:
\begin{equation} \label{hyperbolic-indices}
\mu_\pm(\Phi^k)=\mu(\Phi^k)=k\widehat{\mu}(\Phi)=k\mu(\Phi), \qquad k\geq1.
\end{equation}
Therefore, a hyperbolic block contributes {a linear term} to the index of an iterate, while rotation blocks contribute the floor terms as in \eqref{rotation-indices}.

\subsubsection{Totally degenerate paths and signature multiplicities} \label{ssec-totally-deg}
We now define the invariants associated with the eigenvalue $1$, following \cite[Section~4.1.3 and Definition~4.5]{GG-LS}. The generalized $1$-eigenspace $E_1$ of $A=\Phi(1)$ is symplectic, and the restriction $A|_{E_1}$ is unipotent. We can write
\[ A|_{E_1}=\exp(JH), \]
where $H$ is a real symmetric matrix and $JH$ is nilpotent. Here, $J$ is the standard complex structure in symplectic coordinates on $E_1$, and we also view $H$ as the quadratic Hamiltonian $z\mapsto\frac12\langle Hz,z\rangle$. All the invariants below are defined using this restriction; the other eigenvalues of $A$ do not enter their definition. If $E_1=0$, all these invariants are set to zero.

Denote by $b_+(\Phi),b_-(\Phi)$ the numbers of $Q_+,Q_-$ blocks, respectively, in the normal form of $H$ given in \cite[Section~4.1.3, Definition~4.5]{GG-LS}. In particular, $b_+(\Phi)-b_-(\Phi)={\rm sgn}(H)$, and this difference is zero when $\Phi$ is non-degenerate. 

\subsubsection{Closed Reeb orbits} \label{sec-reeb}
Let $(M^{2n-1},\ker \alpha)$ be a closed contact manifold, where $n\geq2$, and set $\xi:=\ker\alpha$. The Reeb vector field $R_\alpha$ is determined by
\[ \alpha(R_\alpha)=1, \qquad d\alpha(R_\alpha,\cdot)=0. \]
Denote its flow by $\varphi^t$. Since this flow preserves $\alpha$, its differential preserves $\xi$ and the symplectic form $d\alpha|_\xi$. This allows us to associate a symplectic path to each closed Reeb orbit, as in \cite[Section~4.2]{GG-LS} and \cite[Section~3.1.3]{CGG}.

Fix a finite collection of geometrically distinct simple closed Reeb orbits $x_1,\ldots,x_r$. Parametrize $x_i$ by its least period $T_i>0$, so that $x_i(t)=\varphi^t(x_i(0))$ for $t\in\R/T_i\Z$. Along each orbit, choose a periodic symplectic trivialization
\[ \tau_i(t):(\R^{2(n-1)},\omega_0)\longrightarrow(\xi_{x_i(t)},d\alpha), \qquad \tau_i(t+T_i)=\tau_i(t), \]
where $\omega_0$ is the standard symplectic form. Such a trivialization exists since a symplectic vector bundle over a circle is trivial. The linearized Reeb flow in this trivialization gives {the following} path of symplectic matrices: 
\begin{equation} \label{reeb-linearized-path}
\Phi_i(s):=\tau_i(T_is)^{-1}\circ\left(D\varphi^{T_is}|_{\xi_{x_i(0)}}\right)\circ\tau_i(0)\in{\rm Sp}(2(n-1)), \qquad 0\leq s\leq1,
\end{equation}
{starting} at the identity. On the $k$-fold cover $x_i^k$, we repeat the same trivialization $k$ times. With this convention, the linearized path of $x_i^k$ represents the iterate $\Phi_i^k$ from the expression \eqref{path-iterate}.

All indices below are taken with respect to these fixed trivializations and their iterations. In particular, set
\begin{equation} \label{reeb-index-notation}
\widehat{\mu}(x_i):=\widehat{\mu}(\Phi_i), \qquad \mu_\pm(x_i^k):=\mu_\pm(\Phi_i^k), \qquad b_\pm(x_i^k):=b_\pm(\Phi_i^k).
\end{equation}
The quantities $b_\pm$ {denote} the signature multiplicities of the generalized eigenspace at $1$ of the transverse part of the return map, as defined in {Section~\ref{ssec-totally-deg}}. If $x_i$ is contractible, a capping disk gives a homotopy class of trivializations by extending a symplectic frame over the disk. When $c_1(\xi)$ vanishes on $\pi_2(M)$, the resulting indices are independent of the capping disk. This is the case for $S^*S^n$ with $n \geq 3$, which is simply connected and whose standard contact structure has vanishing first Chern class. There we always use the trivialization induced by capping disks. 

If a sufficiently small perturbation of the Hamiltonian orbit circle of an isolated iterate $x_i^k$ on the convex radial part gives a Floer generator in degree $j$, then by \cite[Example~3.7]{CGGM} we have
\begin{equation}\label{eq:prelim-local-degree}
j\in [\mu_-(x_i^k),\mu_+(x_i^k)+1]\subset[k\widehat{\mu}(x_i)-(n-1),\,k\widehat{\mu}(x_i)+n].
\end{equation}
Here the transverse path lies in ${\rm Sp}(2(n-1))$, and the extra degree at the upper endpoint comes from the orbit circle.

Recall that for a closed Reeb orbit $x$ its period satisfies 
\begin{equation} \label{dfn:contact action}
\cl A_\al(x) = \int_x \al.
\end{equation}
In the case where $\widehat{\mu}(x) \neq 0,$ we define the {\em slope} of $x$ to be 
\begin{equation} \label{dfn:slope}
\theta = \theta(x) := \frac{\cl A_\al(x)}{\widehat{\mu}(x)}.
\end{equation}
The slope measures the mean increase in action per unit of index. The reciprocal of the slope is the mean frequency of the orbit as discussed in \cite{HR, COS}: in the Finsler case, it measures the average number of conjugate points per unit length.

For a hyperbolic prime orbit $z$, perturbing the circle of $z^k$ gives two generators $\check{\gamma},\hat{\gamma}$ of degrees $\mu(z^k)$ and $\mu(z^k)+1$, respectively. The iterate is bad precisely when $z$ is odd and $k$ is even. All other iterates of $z$ are good. In our {homological grading given by the degrees above}, \cite[Definition~5.2 and Proposition~6.2]{Zhao} gives the integral local differential and the local BV operator as follows.
\begin{equation}\label{eq:prelim-local-operators}
\bigl(\partial_{\rm loc}\hat{\gamma},\,\mathcal D_{\rm loc}\check{\gamma}\bigr)=
\begin{cases}
(0,\,\pm k\hat{\gamma}) & \mbox{if $z^k$ is good},\\
(\pm2\check{\gamma},\,0) & \mbox{if $z^k$ is bad}.
\end{cases}
\end{equation}
In particular, the local differential vanishes over $\F_2$ in both cases.

\subsection{Curvature pinching conditions} \label{ssec:pinching}

For {the sphere $S^n$}, recall that the {\em reversibility} of a Finsler metric $F:TS^n \to\R_{\geq 0}$ is defined as 
\begin{equation} \label{reversibility}
\rho := \max\{F(x,-y) \mid F(x,y)=1\}\geq 1.
\end{equation}
In particular, when $\rho=1$, the metric $F$ is reversible. A closed geodesic $z$ of $(S^n, F)$ is called {\it hyperbolic} if and only if the eigenvalues (also called Floquet multipliers of $z$) of its linearized Poincar\'e return map $P_z$ do not lie on the unit circle. In the proof of the main result later, we will distinguish two different cases for a given hyperbolic closed geodesic. It is a standard fact that $P_z$ is a $2n-2$ by $2n-2$ symplectic matrix. {Then the existence} of an eigenvalue $\lambda \in (-1, 0)$ will automatically yield an eigenvalue $\lambda^{-1} \in (-\infty, -1)$. Let us call the closed geodesic $z$ {\it even} if \[\#\{\lambda \in (-1, 0) \,| \, \mbox{$\lambda$ is an eigenvalue of $P_z$}\}\] is even, counting algebraic multiplicity; otherwise we call $z$ {\it odd}. 

Denote by $\mu_-(z)$ the {Bott--Long} index of $z$ (to justify the notation, see \cite[(4.2)-(4.3)]{DLWZ}), viewed as a lower semi-continuous extension of the {Conley--Zehnder} index $\mu_{\rm CZ}$ (defined on non-degenerate paths of symplectic matrices; see Section \ref{ssec:index}). Since $z$ is hyperbolic, it is non-degenerate in the sense of Section \ref{ssec:symp-path}. Therefore, the index $\mu(z)$ is well-defined and equal to $\mu_-(z)$. Moreover, by \eqref{hyperbolic-indices} we have $\mu(z^k) = k \mu(z)$ for any $k \in \N$. Note that for hyperbolic $z$, the parity of $z$ coincides with the parity of its index. Indeed, the $2n-2$ eigenvalues of $P_z$ divide into three groups: $p$ pairs $(\lambda, \lambda^{-1})$ with $\lambda \in (0,1)$; $q$ pairs $(\lambda, \lambda^{-1})$ with $\lambda \in (-1,0)$; $c$ quadruples $(\lambda, \bar{\lambda}, \lambda^{-1}, \bar{\lambda}^{-1})$. Moreover, $n-1 = p+q+2c$. By definition, $z$ is even if and only if $q$ is even. Observe that only the pairs $(\lambda, \lambda^{-1})$ with $\lambda \in (0,1)$ contribute negative factors to $\det(I - P_z)$, so ${\rm sign}(\det(I-P_z))=(-1)^p$. Meanwhile, with the normalization of the Conley--Zehnder index from Section~\ref{ssec:index}, the determinant formula \cite[Proposition 2.6 (7)]{Gutt-CZ} for a path in ${\rm Sp}(2n-2)$ ending at $P_z$ implies that ${\rm sign}(\det(I - P_z)) = (-1)^{\mu(z) - (n-1)}$. Then 
\[ \mu(z) \equiv (n-1) +p \equiv (n-1)-p = q + 2c \equiv q \, \mbox{(mod\,$2$)}. \]
This confirms the coincidence of the parity. 

Our main theorem is stated under a certain pinching condition, which gives good control of the involved indices. For a Finsler sphere $(S^n, F)$, denote by $K$ its flag curvature. For a closed geodesic $x$, denote by $\hat{\mu}(x)$ the mean index of $x$. Note that even when $x$ is degenerate (where one can only define the extension index $\mu_-(x)$ and $\mu_+(x)$), by \eqref{mean-index-bounds}, we know $\hat{\mu}(x)$ is still well-defined. The following conclusion follows directly from \cite{Rademacher07}. 

\begin{lma} \label{lma:pinching}
{Let $a \geq 0$. If a Finsler sphere $(S^n, F)$ satisfies the following pinching condition:} 
\begin{equation} \label{eq:pinch2}
\left(\frac{\rho}{\rho+1}\cdot  \frac{n-1+a}{n-1}\right)^{2} < K \leq 1 
\end{equation}
where $\rho$ is defined in \eqref{reversibility}, then {every closed geodesic $x$ of $(S^n, F)$ satisfies} $\mu_-(x) \geq n-1,$ 
and $\hat{\mu}(x) > n-1+a.$
\end{lma}

\begin{proof} Under the hypothesis, choose {$\delta$ with $(\frac{\rho}{\rho+1}\cdot  \frac{n-1+a}{n-1})^2 < \delta \leq \min K.$ Then \cite[Theorem 1]{Rademacher07} implies that 
\[ \mbox{length}(x) \geq \frac{\pi(\rho+1)}{\rho} > \frac{\pi}{\sqrt{\delta}}. \]}
Then \cite[Lemma 1 (b)]{Rademacher07} yields $\mu_{-}(x) \geq n-1$. Moreover, \cite[Lemma 2]{Rademacher07}\footnote{To clarify the notation, in \cite{Rademacher07}, ``${\rm ind}$'' defined at the beginning of \cite[Section 2]{Rademacher07} is our $\mu_-$, and ``$\alpha$'' defined above \cite[Equation (1)]{Rademacher07} is our $\hat{\mu} $.} implies that 
\begin{align*} \hat{\mu}(x) & \geq \sqrt{\delta} \cdot \frac{\rho+1}{\rho} \cdot (n-1) \\
& > \frac{\rho}{\rho+1} \cdot \frac{n-1+a}{n-1} \cdot \frac{\rho+1}{\rho} \cdot (n-1) = n-1+a. 
\end{align*}
This completes the proof. \end{proof}

\begin{rmk} {Note that the pinching condition (\ref{eq:pinch2}) is non-vacuous only if $a< \frac{n-1}{\rho}$. In particular, if $a=2$, then $n > 2\rho+1 \geq 3$, so the smallest possible $n$ is $n=4$; if $a=1$, then $n > \rho+1 \geq 2$, so the smallest possible $n$ is $n=3$.} \end{rmk}

\subsection{Rabinowitz Floer homology on spheres}
In this section, we will briefly review Rabinowitz Floer homology {of the unit cosphere bundle of $S^n$ with the standard filling by the unit codisc bundle}, together with its filtered algebraic structures. 

\subsubsection{Background on $\RFH$} \label{ssec-background-RFH} Let $S^n$ be a sphere of dimension $n \geq 2$, equipped with a {Finsler metric}, and let $\bK$ be a field. Write $D^*S^n$ and $S^*S^n$ for the unit cotangent disc and sphere bundles. The restriction of the canonical Liouville form to the unit cosphere bundle is a contact form, and its Reeb flow is the unit-speed geodesic flow. Following the filling notation in \cite[Introduction and Theorem~1.10]{CFO}, we write
\begin{equation}\label{eq:notation}
\RFH_*(D^*S^n;\bK):=\RFH_*(S^*S^n,T^*S^n;\bK).
\end{equation}
The notation in \eqref{eq:notation} specifies the standard cotangent filling. The exterior ambient manifold can be omitted while keeping this filling fixed, by \cite[Proposition~3.1]{CFO}. The product and BV operator below refer to the standard filling.

\medskip

Throughout we use the absolute integer homological grading $\deg$ of \cite[Remark~1.1 and Theorem~1.10]{CFO}. In the ring expressions, we write $|X|=\deg(X)-n$ for a homogeneous class $X$. Following \cite[discussion preceding Example~2.17]{CHO}, we write
\begin{equation}\label{eq:shift}
\mathcal R_j:=\RFH_{j+n}(D^*S^n;\bK) \quad \mbox{and} \quad  \HH_j(\Lambda S^n;\bK):=H_{j+n}(\Lambda S^n;\bK).
\end{equation}
The relation between $\RFH$ and free loop homology is given by the exact sequence of Cieliebak--Frauenfelder--Oancea; see \cite[equation (3)]{CFO}. More explicitly, under the identifications via Viterbo's isomorphism, \cite[Theorem~1.5; proof of Theorem~1.10]{CFO} give
\begin{equation}\label{eq:exact}
\cdots \rightarrow H^{-k}(\Lambda S^n;\bK)
\rightarrow H_k(\Lambda S^n;\bK)  \xrightarrow{\iota}\RFH_k(D^*S^n;\bK) \rightarrow H^{1-k}(\Lambda S^n;\bK)
\rightarrow \cdots.
\end{equation}
The first map can be non-zero only in degree zero, where it is the multiplication by the Euler characteristic. In particular, Lemma~1.11 of \cite{CFO} gives
\begin{equation}\label{eq:euler}
\ker\iota=\bK\cdot\chi(S^n)[\mathrm{pt}] = \bK\cdot (1+(-1)^n) [\mathrm{pt}].
\end{equation}
Therefore, the point class $[\mathrm{pt}] \in H_0(\Lambda S^n;\bK)$ survives in RFH for odd spheres (over any $\bK$) or even spheres over $\bK$ with ${\rm char}(\bK) =2$. For even spheres with ${\rm char}(\bK) \neq 2$, the point class maps to zero.

Over $\Z$, Viterbo's isomorphism in \cite[Theorem~7.1(a)]{CHO} identifies $\SH_*(D^*S^n;\Z)$ with $H_*(\Lambda S^n;\Z)$, since $S^n$ is spin. By the sphere computation in \cite[Section~3]{CJY}, these groups are torsion-free for odd $n$, and all their torsion is annihilated by $2$ for even $n$.

\subsubsection{Product structure}
Rabinowitz Floer homology carries a pair-of-pants product. It can be constructed in the Hamiltonian Floer approach by counting rigid solutions on a three-punctured sphere with two inputs and one output, followed by the appropriate action truncations and limits; see \cite[Section~4.2]{CHO}. This yields a product
\begin{equation}\label{eq:product}
\mu:\RFH_p(D^*S^n;\bK)\otimes_{\bK}\RFH_q(D^*S^n;\bK) \longrightarrow\RFH_{p+q-n}(D^*S^n;\bK) \quad \end{equation} whose degree and algebraic properties of the operation are stated in \cite[Introduction, discussion preceding equation~(2), and Theorem~1.2]{CHO}; in particular it is graded commutative in the sense that for all homogeneous $x,y$ \[\mu(x \otimes y)=(-1)^{|x||y|}\mu(y \otimes x)\] and has degree $-n$. The product is also associative and unital. Its unit, denoted by $1$, is the image of the fundamental class of the sphere $[S^n]$ represented by the whole family of constant loops; see \cite[Section~6]{HR} and \cite[Theorems~4.12 and~7.1(a)]{CHO}. In particular, the unit has degree $n$. Moreover, the canonical map $\iota$ from symplectic homology to RFH preserves products. Since the Viterbo isomorphism identifies the symplectic homology product with the Chas--Sullivan product, Theorems~4.12 and~7.1(a) of \cite{CHO} imply the following relation 
\begin{equation}\label{eq:compatibility}
\iota(X\bullet Y)=\mu(\iota(X) \otimes \iota(Y))
\end{equation}
where $\bullet$ on the left-hand side denotes the Chas--Sullivan product (the loop product, for short). Also, we will denote $\mu(x\otimes y)$ by $xy$. 
 
For the standard round sphere, periodicity of the geodesic flow produces a class whose image in RFH is invertible. Explicitly, this class comes from the top Morse–Bott class of the prime geodesic family in {$H_*(\Lambda S^n; \bK)$}, where its degree $3n-2$ encodes both the dimension of that family and its Morse index. In the notation of \eqref{eq:shift}, this class is denoted by 
\begin{equation}\label{eq:period}
\Theta\in\HH_{2n-2}(\Lambda S^n;\bK) \quad \mbox{and} \quad |\Theta|=2n-2.
\end{equation}
Under the canonical map $\iota$, we obtain a class $\iota(\Theta) \in \mathcal R_{2n-2}$ (which is denoted by $s$ in \cite[Example~2.17]{CHO}). In what follows, for simplicity we use the same notation $\Theta$ for the class in (\ref{eq:period}) and its RFH image. The following result is implicit in \cite[Corollary~2.14(a) and Example~2.17]{CHO} and \cite[Theorem 4.5]{Uebele}; we include the proof for completeness. 

\begin{lma} \label{localization-RFH} In terms of the notations in (\ref{eq:shift}), when $n \geq 3$, we have a ring isomorphism
\begin{equation}\label{eq:localization}
\mathcal R_*\cong\HH_*(\Lambda S^n;\bK)[\Theta^{-1}]
\end{equation}
where $\HH_*(\Lambda S^n;\bK)[\Theta^{-1}]$ denotes the localization of $\HH_*(\Lambda S^n;\bK)$ with respect to $\{\Theta^N\}_{N \in \N}$. 
\end{lma}

\begin{proof} Since the class $\Theta$ is invertible in $\mathcal R_{*}$ by \cite[Corollary~2.14(a) and Example~2.17]{CHO} (see also \cite[Theorem 4.5]{Uebele}), by (\ref{eq:compatibility}), the map $\iota: \HH_*(\Lambda S^n;\bK) \to \mathcal R_{*}$ in (\ref{eq:exact}) maps every element $\Theta^N$ to an invertible element in $\mathcal R_*$. Then the universal property of the localization $\HH_*(\Lambda S^n;\bK)[\Theta^{-1}]$ yields a ring homomorphism $\Phi: \HH_*(\Lambda S^n;\bK)[\Theta^{-1}] \to \mathcal R_{*}$ such that the following diagram commutes.
\[ \xymatrix{
\HH_*(\Lambda S^n;\bK) \ar[rr] \ar[rd]^-{\iota} && \HH_*(\Lambda S^n;\bK)[\Theta^{-1}] \ar@{-->}[ld]^-{\Phi}\\
& \mathcal R_{*} & }
\]
In particular, for each element $\frac{X}{\Theta^N} \in \HH_*(\Lambda S^n;\bK)[\Theta^{-1}]$, we have $\Phi(\frac{X}{\Theta^N}) = \iota(X)\Theta^{-N}$. In what follows, we will show that $\Phi$ is an isomorphism. 

For surjectivity, for any $x \in \mathcal R_j$ (with shifted degree $j$), there exists a sufficiently large $N$ such that the shifted degree $|\Theta^N x| = j + N(2n-2) \geq 2-n$. By (\ref{eq:exact}), with all degrees shifted by $n$, we know $\iota: \HH_{j + N(2n-2)}(\Lambda S^n;\bK) \to \mathcal R_{j + N(2n-2)}$ is an isomorphism, in particular, surjective. Therefore, there exists some $X \in \mathcal \HH_{j + N(2n-2)}(\Lambda S^n;\bK)$ such that $\Theta^N x = \iota(X)$. Therefore, $x = \iota(X) \Theta^{-N}$. 

For injectivity, suppose $\Phi(\frac{X}{\Theta^N})=0$, that is, $\iota(X)\Theta^{-N}=0$. Then $\iota(X)=0$. Recall from (\ref{eq:euler}) that $\ker \iota$ is contained in $\bK \cdot[\rm pt]$, which lies in the shifted degree $-n$. In other words, $\ker \iota$ concentrates only at shifted degree $-n$. This implies $|X|=-n$. However, consider the loop product $\Theta \bullet X$ in $\HH_{*}(\Lambda S^n;\bK)$. On the one hand, its degree is $|\Theta \bullet X| = (2n-2) + (-n) = n-2$, which is not equal to $-n$ (since $n \geq 3$); on the other hand, by (\ref{eq:compatibility}), we have 
\[ \iota(\Theta \bullet X) = \Theta \iota(X) = 0.\]
Hence, $\Theta \bullet X =0$ (otherwise $\Theta \bullet X$ will be a kernel element, with shifted degree not at $-n$). Then $\frac{X}{\Theta^N}= \frac{\Theta \bullet X}{\Theta^{N+1}} = 0$ in $\HH_*(\Lambda S^n;\bK)[\Theta^{-1}]$. This completes the proof. 
\end{proof}

The graded algebras in Lemma \ref{localization-RFH} were explicitly computed in \cite[Example~2.17]{CHO}, while the characteristic two case can be found in \cite[Theorem~4.5, equation~(51)]{Uebele}:
\begin{equation}\label{eq:rings}
\mathcal R_*\cong
\begin{cases}
\bK[a,u,u^{-1}]/(a^2),&
n\text{ odd or }\charac \bK=2,\\[2mm]
\bK[b,v,v^{-1}]/(b^2),&
n\text{ even and }\charac \bK\ne2.
\end{cases}
\end{equation}
More explicitly on the generators:
\begin{enumerate}[label=(\roman*),leftmargin=*,align=left, labelsep=0pt, nosep]
\item{} The class $a$ denotes the point class with $|a|=-n$, class $u$ serves as the generator of the polynomial ring component with $|u|=n-1$, and there is an extra relation $\Theta=u^2$. This applies to the first case of (\ref{eq:rings}). 
\item{} The class $b$ comes from the generator of based loop homology (in degree $n-1$) with $|b|=-1$, class $v$ is equal to the class $\Theta$, hence with $|v|=2n-2$. This applies to the second case of (\ref{eq:rings}). 
\end{enumerate} 

\begin{rmk} {In terms of the notations in \cite{HR}, the classes $a, u$ are the images under the canonical map $\iota$ from loop space homology (or symplectic homology) to $\RFH$ of classes denoted by $A$ and $U$, respectively; similarly, $b, v$ are the images of classes denoted by $W, \Theta$, respectively.} \end{rmk}

\subsubsection{{\rm BV} operator}
It has been shown in \cite[Theorem~5.4]{CS} that the loop product and the operator induced by loop rotation make $\HH_*(\Lambda M)$ for a closed oriented $n$-manifold $M$ into a Batalin--Vilkovisky (BV) algebra. For the sphere, let $r:S^1\times\Lambda S^n\to\Lambda S^n$ be the circle action that rotates the loop parameter. As recalled in \cite[Section~5, Proposition~5.1]{CS} and \cite[Section~2]{COS}, the BV operator on the loop space homology is defined on a class $X\in H_k(\Lambda S^n;\bK)$ by
\begin{equation}\label{eq:bv-loop}
\Delta_{\Lambda}(X):=r_*\bigl([S^1]\times X\bigr).
\end{equation}
Here $[S^1]$ is the fundamental class of the oriented circle, $\times$ is the external homology cross product, and $r_*$ is the map induced on homology by the rotation action. This operator has degree one.

The corresponding RFH statement is \cite[Theorem~2.3]{COS}, which gives a BV algebra structure with certain local coefficients. In the sphere case these coefficients are untwisted since the sphere is both oriented and spin (hence, both the orientation local system and the spin local system are trivial; see \cite[Appendix~A.2]{CHO}). Constant field coefficients therefore give the ordinary BV structure described in \cite[Definition~2.2 and Theorem~2.3]{COS}. Its BV operator satisfies
\begin{equation}\label{eq:bv-degree}
\Delta:\mathcal R_j\longrightarrow\mathcal R_{j+1},
\qquad \Delta^2=0.
\end{equation}
The comparison map in \eqref{eq:exact} intertwines the two operators: $\Delta(\iota(X))=\iota(\Delta_{\Lambda}(X))$ by \cite[Theorem~4.1.1]{Abouzaid} and \cite[Theorem~2.7]{COS}. Therefore, the BV operator on the loop space homology determines $\Delta$ of $\RFH$ on the image of the canonical map $\iota$, which helps the computations.

\medskip

Now, let us describe the BV operator $\Delta$ on $\mathcal R_*$. This will be divided into two cases, corresponding to the two cases in \eqref{eq:rings}. These computational results will be used in the proof of Lemma \ref{lma:rfh-inverse-cost}.

\begin{lma}\label{lma:bv-odd-modtwo}
For {the sphere} $S^n$, assume that either $n\geq3$ is odd, or $n\geq4$ is even and ${\rm char}(\bK)=2$. Then for generators $a$ and $u$ in the first case of \eqref{eq:rings}, we have, for every integer $m$,
\begin{equation}\label{eq:bv-odd-modtwo}
\Delta(u^m)=0 \quad \mbox{and} \quad \Delta(au^m)=mu^{m-1}.
\end{equation}
\end{lma}

The identities in the conclusion include the situation when $m=0$, i.e., $\Delta(1)=\Delta(a)=0$. For non-negative powers of $u$, this is \cite[Theorem~16]{Menichi} in odd dimensions\footnote{To clarify the notations in odd dimensions: our $u,a$ correspond to $u_{n-1},a_{-n}$ in \cite[Theorem~16]{Menichi}. Thus the subscripts record $|u|$ and $|a|$.} and \cite[Lemma~6.2, equation~(23)]{HR} in even dimensions at least four with characteristic-two coefficients. We will extend to negative powers following the argument in \cite[proof of Theorem~4.9]{COS}.

\begin{proof}[Proof of Lemma~\ref{lma:bv-odd-modtwo}]
The class $u$ is invertible in $\mathcal R_*$, so $u^{-m}$ is a valid class in $\mathcal R_*$. If $n$ is odd, then $|u|=n-1$ is even, so moving a power of $u$ past another class causes no sign change. If $n$ is even, then $|u|$ is odd, and such a move produces a sign change in general; however, in this case we also assume that ${\rm char}(\bK) =2$, so $-1 = 1$ in $\bK$. Thus, in both cases, powers of $u$ can be moved past any class without a sign change. Moreover, the non-negative power computations in \cite[Theorem~16]{Menichi} and \cite[Lemma~6.2 and its proof]{HR}, together with the comparison in \cite[Theorem~2.7]{COS}, give
\begin{equation}\label{eq:bv-nonnegative-powers}
\Delta(u^r)=0,\qquad r\geq 0.
\end{equation}
Denote by $z$ either $1$ or $a$, and let $m<0$. Apply the identity \cite[Section~2, equation~(5)]{COS} to the three factors $zu^m$, $u^{-m}$, and $u$. The terms involving the BV operator on $u^{-m}$, $u$ or $u^{1-m}$ vanish by \eqref{eq:bv-nonnegative-powers}, since these powers are positive. So their signs, which involve $(-1)^{|zu^m|}$, play no role. The only other sign is the one in front of $u^{-m}\Delta(zu^{m+1})$, that is, $(-1)^{(|zu^m|+1)|u^{-m}|}$. It is equal to $1$, since $|u^{-m}|$ is even if $n$ is odd, and since ${\rm char}(\bK)=2$ if $n$ is even. Thus the identity reduces to
\begin{equation}\label{eq:bv-seven-term-specialization}
\Delta(zu)=u\Delta(z)+u^{-m}\Delta(zu^{m+1})-u^{1-m}\Delta(zu^m).
\end{equation}
Then, multiplying \eqref{eq:bv-seven-term-specialization} by $u^{m-1}$ and rearranging, we obtain the following recurrence formula
\begin{equation}\label{eq:bv-negative-recurrence}
\Delta(zu^m)=u^{-1}\Delta(zu^{m+1})+u^m\Delta(z)-u^{m-1}\Delta(zu),
\qquad m<0.
\end{equation}
In particular, no value on a negative power was used to derive this recurrence. 

Then taking $z=1$ in \eqref{eq:bv-negative-recurrence} and using \eqref{eq:bv-nonnegative-powers} gives $\Delta(u^m)=u^{-1}\Delta(u^{m+1})$. Starting from $\Delta(1)=0$ (so $m = -1$), downward induction proves that $\Delta$ vanishes on all negative powers of $u$. Taking $z=a$, since $\Delta(a)=0$ and $\Delta(au)=1$, formula \eqref{eq:bv-negative-recurrence} gives
\begin{equation}\label{eq:bv-extension}
\Delta(au^m)=u^{-1}\Delta(au^{m+1})-u^{m-1},
\qquad m<0.
\end{equation}
Starting from $\Delta(a)=0$ (so $m=-1$), we prove the second identity in \eqref{eq:bv-odd-modtwo} by downward induction. Indeed, suppose that it holds with $m+1$ in place of $m$, for some $m<0$, then substituting the induction hypothesis into \eqref{eq:bv-extension} gives
\begin{equation*}
\Delta(au^m) =u^{-1}\bigl((m+1)u^m\bigr)-u^{m-1} =m u^{m-1}.
\end{equation*}
Together with the known non-negative power computations, this proves \eqref{eq:bv-odd-modtwo} for every integer power. The argument only uses the invertibility of $u$ and does not divide by any integer, so the same conclusion holds over an arbitrary coefficient field $\bK.$
\end{proof}

\begin{lma}\label{lma:bv-even}
For the sphere $S^n$, assume $n\geq4$ is even and ${\rm char}(\bK)\neq2$. Then for the generators $b$ and $v$ in the second case of \eqref{eq:rings}, we have, for every integer $m$, 
\begin{equation}\label{eq:bv-even}
\Delta(v^m)=0,
\qquad \Delta(bv^m)=(2m+1)v^m.
\end{equation}
\end{lma}

Again, the identities in the conclusion include the situation when $m=0$, i.e., $\Delta(1)=0$ and $\Delta(b)=1$. For non-negative powers of $v$, this is \cite[Theorem~17]{Menichi}. 

\begin{proof}[Proof of Lemma~\ref{lma:bv-even}]
Since $v$ is invertible and has even degree, the proof for negative powers is the same as that of Lemma~\ref{lma:bv-odd-modtwo}: use the recurrence \eqref{eq:bv-negative-recurrence} with $v$ in place of $u$ and $z$ equal to $1$ or $b$, together with $\Delta(b)=1$ and $\Delta(bv)=3v$ from \cite[Theorem~17]{Menichi}.
\end{proof}

Finally, for the two-sphere $S^2$, the BV operator on RFH has already been computed in \cite[Theorems~4.11 and~4.13]{COS}, including all negative powers.

\begin{rmk}\label{rem:prime-field}
One may take the coefficient field to be the prime field of any prime characteristic, i.e., 
\begin{equation}\label{eq:prime-field}
\bK=\F_p=\Z/p\Z,\qquad p\ \text{prime}.
\end{equation}
Then still the first case of \eqref{eq:rings} applies for odd-dimensional spheres or characteristic two, and the second case for even-dimensional spheres in {odd} characteristic. Every integer coefficient in the BV formulas is reduced modulo the prime. In particular, the formulas in Lemmas~\ref{lma:bv-odd-modtwo} and~\ref{lma:bv-even} give $\Delta(au^m)=0$ if and only if $p\mid m$, and $\Delta(bv^m)=0$ if and only if $p\mid(2m+1)$.
\end{rmk}

\subsubsection{Persistence module}\label{ssec-per-mod-RFH} 

Consider $(S^*S^n, \alpha)$ filled by $D^*S^n$, {where $\alpha = \lambda_{\rm can}|_{S^*S^n}$ defines the standard contact structure}. Let us introduce some notations. For any $b \in \R$, denote by ${\SH}_*^{<b}(D^*S^n; \bK)$ the filtered symplectic homology of $(D^*S^n, \alpha)$ below the action level $b$. More precisely, if $b$ is neither $0$ nor the period of a closed Reeb orbit, then the group ${\SH}_*^{<b}(D^*S^n; \bK)$ is well-defined (and finite-dimensional). Recall that the set of periods of closed Reeb orbits of $\alpha$ is closed and nowhere dense in $\R$. So, if $b$ is $0$ or a period, we can define 
\begin{equation} \label{dfn-SH-filtration}
{\SH}_*^{<b}(D^*S^n; \bK): = \varinjlim_{s<b} {\SH}_*^{<s}(D^*S^n; \bK)
\end{equation}
where $s$ runs over levels $s<b$ that are neither $0$ nor periods of closed Reeb orbits. For any $b\leq b'$, there exists a natural map ${\SH}_*^{<b}(D^*S^n; \bK) \to {\SH}_*^{<b'}(D^*S^n; \bK)$. Similarly, denote by ${\SH}^*_{<b}(D^*S^n; \bK)$ the symplectic cohomology of $(D^*S^n, \alpha)$ below the action level $b$ (i.e., the cohomology of the homological sublevel complex). Denote by ${\SH}^*_{>b}(D^*S^n; \bK)$ the cohomology of the homological quotient complex at action level $b$. Moreover, on the filtered $\RFH$ chain complex level, for any $a<s<t$ where $a, s, t$ are different from $0$ and from $\pm T$ for every period $T$ of a closed Reeb orbit of $\alpha$, we have a short exact sequence 
\begin{equation} \label{eq-chain-inclusion} 0 \to {\rm RFC}_*^{(a,s)}(D^*S^n; \bK) \to{\rm RFC}_*^{(a,t)}(D^*S^n; \bK) \to {\rm RFC}_*^{(s,t)}(D^*S^n; \bK) \to 0 
\end{equation}
where ${\rm RFC}_*$ denotes the complex of a small non-degenerate perturbation. This defines the (two-sided) truncated $\RFH$, denoted by $\RFH_*^{(s,t)}(D^*S^n; \bK)$, and it is independent of the choice of the small perturbation. Now, define 
\begin{equation} \label{eq:filtered-RFH}
\hat{V}^t_*(\bK): = \varprojlim_{a \to -\infty} \RFH_*^{(a,t)}(D^*S^n; \bK) 
\end{equation}
and $\pi_*^{s,t}: \hat{V}^s_*(\bK) \to \hat{V}^t_*(\bK)$ by the map from $\RFH_*^{(a,s)}(D^*S^n; \bK) \to \RFH_*^{(a,t)}(D^*S^n; \bK)$ and the functoriality of the inverse limit. In particular, $\hat{V}_*^{\infty}(\bK) = \RFH(D^*S^n; \bK)$. At a level where $t$ is either $0$ or $\pm T$ for a period $T$, we define $\hat{V}^t_*(\bK)$ as in (\ref{dfn-SH-filtration}). It is readily verified that 
\begin{equation} \label{dfn-per-mod-RFH}
\hat{V}_*(S^*S^n, \al; \bK) = \left(\left\{\hat{V}^t_*(\bK)\right\}_{t \in \R}; \{\pi_*^{s,t}\}_{s \leq t \in \R} \right)
\end{equation}
defines a persistence $\bK$-module. We call a level {\it regular} if it is neither $0$ nor $\pm T$ for a period $T$ of a closed Reeb orbit of $\al$. Then for every regular level $t$ and every degree $j$, the group $\hat{V}_j^t(\bK)$ is finite-dimensional. Indeed, for $t>0$ this follows from the second exact sequence in the proof of Lemma \ref{lma: Rab to sh}, which holds in every degree $j$, and in which $\SH_j^{<t}$ and $\SH^{1-j}$ are finite-dimensional; for $t< 0$, it follows from the exact sequence induced by (\ref{eq-chain-inclusion}) for the levels $t<s$ with $s>0$ regular, since $\RFH_{j+1}^{(t,s)}$ and $\hat{V}_j^s(\bK)$ are finite-dimensional.

Assume\footnote{This assumption is needed only to apply \cite[Theorem~1.1]{CB}, instead of \cite[Theorem~1.2]{Schmahl} (see Remark \ref{rmk:no-cond-barcode}), and for the local groups in (\ref{dfn:local-RFH}). It is not used for the definitions of persistence modules themselves, nor in Lemma~\ref{lma-cr-comp}, Remark~\ref{rmk:dual-action}, and Lemma~\ref{lma:rfh-inverse-cost}.} now that within every bounded action window there are only finitely many periodic Reeb orbits up to time reparametrization. This holds, for instance, when there are only finitely many prime closed Reeb orbits. Then this persistence module $\hat{V}_*(S^*S^n, \al; \bK)$ is also pointwise finite-dimensional. Indeed, the regular levels were treated above. Moreover, if $t$ is not a regular level, then, by the assumption, all levels $s<t$ sufficiently close to $t$ are regular. So by (\ref{eq-chain-inclusion}), the structure maps between these levels are isomorphisms, and the direct limit which defines $\hat{V}^t_j(\bK)$ as in (\ref{dfn-SH-filtration}) is finite-dimensional. So, by the standard persistence module theory (see \cite[Theorem~1.1]{CB}), one can associate a barcode to $\hat{V}_*(S^*S^n, \al; \bK)$ denoted by $\hat{\cB}(S^*S^n, \al; \bK)$, called the {\it Rabinowitz Floer barcode with coefficients in a field $\bK$} of $(S^*S^n, \al)$. Note that we have the splitting by degrees $r\in \Z,$ 
\[\hat{\cB}(S^*S^n, \al; \bK) = \bigsqcup_{r \in \Z} \hat{\cB}_r(S^*S^n, \al; \bK) \quad \mbox{and} \quad \hat{V}(S^*S^n, \al; \bK) = \bigoplus_{r\in \Z} \hat{V}_r(S^*S^n, \al; \bK).\]
Imitating this notation, let us denote the persistence $\bK$-module and associated barcode from ${\SH}_*^{<b}(D^*S^n; \bK)$ by 
\begin{equation} \label{dfn-per-mod-SH}
V_r(S^*S^n, \al; \bK) \quad \mbox{and} \quad \cB(S^*S^n, \al; \bK).
\end{equation}

\begin{rmk} \label{rmk:no-cond-barcode} The barcodes $\hat{\cB}(S^*S^n, \al; \bK)$ and $\cB(S^*S^n, \al; \bK)$ can actually be defined for every contact form $\al$, {\it without} assuming that every bounded action window contains only finitely many periodic Reeb orbits. Indeed, recall that the set of all regular levels is dense in $\R$. Moreover, as shown right below (\ref{dfn-per-mod-RFH}), the group $\hat{V}_j^r(\bK)$ is finite-dimensional for every regular level $r \in \R$ and every degree $j$. Then for every two arbitrary levels $s<t$, there exists a regular level $r$ such that $s<r<t$ and the canonical map $\pi_j^{s,t}: \hat{V}_j^{s}(\bK) \to \hat{V}_j^{t}(\bK)$ decomposes as the following composition 
\[ \hat{V}_j^{s}(\bK) \xrightarrow{\pi_j^{s,r}} \hat{V}_j^{r}(\bK) \xrightarrow{\pi_j^{r,t}} \hat{V}_j^{t}(\bK).\]
In particular, ${\rm rank}(\pi_j^{s,t}) \leq \dim_{\bK}\hat{V}_j^r(\bK)$, which is finite (since the group $\hat{V}_j^{r}(\bK)$ is finite-dimensional). In other words, $\hat{V}_*(S^*S^n, \al; \bK)$ is q-tame (for this definition, see Section 2.1 in \cite{CdeSGO}). Moreover, it is also lower semi-continuous in the sense that for every $t \in \R$, the canonical map $\varinjlim_{s<t} \hat{V}_j^s(\bK) \to \hat{V}_j^t(\bK)$ is an isomorphism. In fact, when $t$ is not a regular level, then this follows directly from the definition as in (\ref{dfn-SH-filtration}); when $t$ is a regular level, then this holds since $\pi_j^{s,t}$ is an isomorphism when $s<t$ is sufficiently close to $t$. Then \cite[Theorem~1.2]{Schmahl} implies the existence of a barcode associated to $\hat{V}_*(S^*S^n, \al; \bK)$. The same argument works for $V_*(S^*S^n, \al; \bK)$. Finally, by the uniqueness of the decomposition into interval modules, assuming any bounded action window contains only finitely many periodic Reeb orbits, the barcode from \cite[Theorem~1.2]{Schmahl} coincides with the barcode from \cite[Theorem~1.1]{CB}.
\end{rmk}

By spectrality, every endpoint of a bar in $\hat{\cB}(S^*S^n, \al; \bK)$ corresponds to the spectrum (action), denoted by $t$, of a closed Reeb orbit $x^m$. Moreover, a sufficiently small two-sided truncation near this level $t$ recovers what is called the local level Rabinowitz homology of $x^m$ defined in \cite[paragraph right above Proposition 2.28]{CHO}, that is, 
\begin{equation} \label{dfn:local-RFH}
\RFH_*^{(t-\ep, t+\ep)}(D^*S^n; \bK) = \RFH_*^{\mathrm{loc}}(x^m;\bK).
\end{equation}
Then, by the following long exact sequence induced from \eqref{eq-chain-inclusion}
\[ \cdots \to \RFH_{*+1}^{\mathrm{loc}}(x^m;\bK) \to \hat{V}^{t-\ep}_*(\bK) \to \hat{V}^{t+\ep}_*(\bK) \to \RFH_*^{\mathrm{loc}}(x^m;\bK) \to \cdots,\]
we conclude that if $\RFH_*^{\mathrm{loc}}(x^m;\bK) =0$, then {the} persistence structure map $\pi_*^{t-\ep, t+\ep}$ is an isomorphism. In fact, these local level Rabinowitz homologies form the first page of a spectral sequence to compute any truncated $\RFH_*^{(s, t)}(D^*S^n; \bK)$. In particular, if within the action window $(s,t)$, all the local $\RFH$ vanish, then $\pi_*^{s,t}$ is an isomorphism.  

\begin{lma}\label{lma: Rab to sh}
For all degrees $j \geq 2$ we have 
\[ \hat{V}_j(S^*S^n, \al; \bK) \simeq {V}_j(S^*S^n, \al; \bK). \]
Therefore, $\hat{\cB}_j(S^*S^n, \al; \bK) ={\cB}_j(S^*S^n, \al; \bK).$ 
\end{lma}

In other words, for any degree $j\geq 2$, the Rabinowitz Floer homology barcode and the symplectic homology barcode coincide.

\begin{proof}[Proof of Lemma~\ref{lma: Rab to sh}] Apply the filtered long exact sequence \cite[Proposition 2.9, Equation (16)]{CFO}, and we get 
\begin{align*}
\cdots \to \SH_{<-a}^{-j}(D^*S^n; \bK)  \to  \SH_j^{<b}&(D^*S^n; \bK)  \to \RFH_j^{(a,b)}(D^*S^n; \bK) \\
& \to \SH_{<-a}^{1-j}(D^*S^n; \bK) \to \SH_{j-1}^{<b}(D^*S^n; \bK) \to \cdots
\end{align*}
for {all $a<0<b$ such that $-a$ and $b$ are not periods of closed Reeb orbits}. Then taking $a \to -\infty$, in terms of notations introduced above we obtain 
\begin{align*}
\cdots \to \SH^{-j}(D^*S^n; \bK) \to \SH_j^{<b}(D^*S^n; \bK)&  \to \hat{V}_j^b(\bK) \\
& \to \SH^{1-j}(D^*S^n; \bK) \to \SH_{j-1}^{<b}(D^*S^n; \bK) \to \cdots.
\end{align*}
The exactness is preserved because all groups are finite-dimensional over $\bK$, and hence the Mittag-Leffler condition is satisfied. If $j \geq 2$, then both $-j, 1-j \leq -1$ and $\SH^{-j}(D^*S^n; \bK) =\SH^{1-j}(D^*S^n; \bK)=0$ (when identified with loop space cohomology). Therefore, we have an isomorphism $\SH_j^{<b}(D^*S^n; \bK) \simeq \hat{V}_j^b(\bK)$. Moreover, one can check that this isomorphism commutes with the persistence structure maps, which leads to the persistence isomorphism between $ {V}_j(S^*S^n, \al; \bK)$ and $\hat{V}_j(S^*S^n, \al; \bK)$. Finally, if $b$ is a period, the same isomorphism follows by passing to the direct limit over the levels $s<b$ as in (\ref{dfn-SH-filtration}). 
\end{proof}

Let us recall a numerical invariant from \cite[Section 6]{COS}. For a non-zero class $x \in \SH_j(D^*S^n; \bK)$, define  
\begin{equation} \label{dfn-spectral-inv}
{\rm Cr}_{\SH}(x):=\inf\left\{t \in \R \,\big| \, x \in {\rm im}(\SH_j^{<t}(D^*S^n; \bK) \to \SH_j(D^*S^n; \bK)) \right\}. 
\end{equation}
We also set ${\rm Cr}_{\SH}(0)=-\infty$. This function ${\rm Cr}_{\SH}$ satisfies the following triangle inequality: for every two classes $x,y \in \SH_*(D^*S^n; \bK),$ we have
\begin{equation} \label{triangle-Cr}
{\rm Cr}_{\SH}(x \ast y) \leq {\rm Cr}_{\SH}(x) + {\rm Cr}_{\SH}(y)
\end{equation}
where $x \ast y$ denotes the pair-of-pants product in $\SH_*(D^*S^n; \bK)$. In a similar way (see \cite[Definition 2.5 (1)]{CHO}), one can define the same type of function on classes of $\RFH$. Explicitly, for any non-zero class $X \in \hat{V}_j^{\infty}$, define
\begin{equation} \label{dfn-spectral-inv-2}
{\rm Cr}_{\RFH}(X):=\inf\left\{t \in \R \,\big| \, X \in {\rm im}(\pi_j^{t, \infty}) \right\}. 
\end{equation}
We also set ${\rm Cr}_{\RFH}(0)=-\infty$. Then \cite[Theorem~2.6 (1)]{CHO} says that ${\rm Cr}_{\RFH}$ also satisfies the same triangle inequality as in \eqref{triangle-Cr}, with respect to the product on $\RFH$ introduced in \eqref{eq:product}. Moreover, at the filtered level the product takes $\hat V_p^s(\bK)\otimes\hat V_q^t(\bK)$ to $\hat V_{p+q-n}^{s+t}(\bK)$, by \cite[Theorem~2.1 and Section~4.2]{CHO}.

The following computational result will be useful later. This can be viewed as a corollary of Lemma~\ref{lma: Rab to sh}. Recall the canonical map $\iota: \SH_*(D^*S^n; \bK) \to \hat{V}^{\infty}_*(\bK)$. 

\begin{lma} \label{lma-cr-comp}
(i) If $x \in \SH_j(D^*S^n; \bK)$ is non-zero and {$j\geq 2$}, then $${\rm Cr}_{\RFH}(\iota(x)) = {\rm Cr}_{\SH}(x).$$ (ii) Denote by $1$ the multiplicative identity of the pair-of-pants product on ${\SH}_*(D^*S^n; \bK)$, then 
\[ {\rm Cr}_{\SH}(1) = 0.\]
The same holds for the multiplicative identity $1$ of the product \eqref{eq:product} on $\RFH_*(D^*S^n; \bK)$ with respect to ${\rm Cr}_{\rm RFH}$ in \eqref{dfn-spectral-inv-2}. \end{lma}

%Here is a remark on the condition $j>n+1$ in the hypothesis of Lemma~\ref{lma-cr-comp}. If the action level is positive and smaller than the minimal period of closed Reeb orbits on $(S^*S^n, \alpha)$, then only constant loops contribute to filtered symplectic homology. So ${\rm SH}_j^{\tiny{\mbox{small}}}(D^*S^n; \bK)=0$ for $j >n+1$. In degree $j=n$, the small-action filtered group is one-dimensional, and its generator maps to the multiplicative identity $1$ of symplectic homology. 

\begin{proof} For degree {$j\geq 2$}, Lemma~\ref{lma: Rab to sh} shows that the canonical map $\iota$ is a persistence isomorphism. So a class $x$ lies in the image of $\SH_j^{<t}(D^*S^n; \bK) \to  \SH_j(D^*S^n; \bK)$ if and only if $\iota(x)$ lies in the image of $\pi_j^{t, \infty}: \hat{V}_j^t \to \hat{V}_j^{\infty}$. By the definition of ${\rm Cr}_{\SH}$ in \eqref{dfn-spectral-inv} and the definition of ${\rm Cr}_{\RFH}$ in \eqref{dfn-spectral-inv-2}, we obtain the conclusion (i). For the multiplicative identity $1$ in $\SH_n(D^*S^n; \bK)$, by \cite[discussion above Lemma A.3]{CO-ES}, we know ${\rm Cr}_{\SH}(1) \leq 0$. Also, in our case, by identifying with the filtered loop space homology, $\SH^{<0}_*(D^*S^n; \bK) = 0$ (in particular for $*=n$), therefore, ${\rm Cr}_{\SH}(1) \geq 0$. Therefore, ${\rm Cr}_{\SH}(1) =0$, as required. For the final conclusion, observe that the multiplicative identity of $\RFH$ is in fact the image of $1$ for $\SH$, under the canonical $\iota$ (as an isomorphism by Lemma \ref{lma: Rab to sh}). Then the desired conclusion comes from conclusion (i). This completes the proof.
\end{proof}

%\begin{rmk}\label{rmk:cr-co-SH}
%{Write $t=-b$ with $b>0$. Filtered Poincar\'e duality reverses the action window $(-a,-b)$ to $(b,a)$, where Rabinowitz Floer homology and symplectic homology agree. Therefore, letting $a\to\infty$, we obtain, for every degree $j \in \Z$,
%\[
%\hat V_j^{-b}(\bK)\simeq \SH^{1-j}_{>b}(D^*S^n;\bK).
%\]
%For $0<b_1<b_2$, the structure map $\pi_j^{-b_2,-b_1}$ is induced by the inclusion of cochains vanishing below $b_2$ into those vanishing below $b_1$ \cite[Theorem~3.1]{CHO}, \cite[proof of Theorem~1.2, diagram~(17)]{CFO}.}
%\end{rmk}

\begin{rmk} \label{rmk:dual-action}
Since for symplectic homology $\SH_j=\SH_{j-1}=0$ for all $j\leq -1$, the exact sequence \cite[equation (3)]{CFO} identifies each non-zero $x\in\RFH_j$ with a class $\xi\in\SH^{1-j}$. By naturality of the filtered exact sequence \cite[Proposition~2.9 and diagram~(18)]{CFO}, $x$ comes from the sublevel $-b$ precisely when $\xi$ restricts to zero below $b$. This implies that 
\[
{\rm Cr}_{\RFH}(x)=-{\rm cr}_{\SH}(\xi),
\]
where ${\rm cr}_{\SH}(\xi)$ is the supremum of the positive regular levels below which $\xi$ restricts to zero, with value zero if there are none \cite[Definition~2.3(2)]{CHO}. For $x=\Theta^{-k}$ with $k \geq 2$ in Lemma~\ref{lma:rfh-inverse-cost}, we have $j<-n$, so $\SH^{1-j}_{>0}\simeq\SH^{1-j}$ and $a_{-k}=-{\rm cr}_{\SH}(\xi)$ with the convention of \cite[proof of Lemma~6.4]{COS}.
\end{rmk}

Finally, recall the BV monotonicity, right above \cite[Lemma~6.4]{COS}: for any class $X \in \SH_*(D^*S^n; \bK)$, we have 
\begin{equation} \label{eq:BV-mon}
{\rm Cr}_{\SH}(\Delta(X)) \leq {\rm Cr}_{\SH}(X). 
\end{equation}

\subsubsection{Comparison between symplectic homology and Floer homology of a fixed Hamiltonian} \label{ssec-comp-symp-Floer}

In this subsection, we will compare the contact action, defined in (\ref{dfn:contact action}) on closed Reeb orbits and used to filter symplectic homology, with the symplectic action filtration on the Hamiltonian Floer complex, defined in (\ref{eq:ham-filtration}) below and used in Section~\ref{sec-proof}. Recall that on the cylindrical end of the completion $T^*S^n$ of $(D^*S^n, \alpha)$, the Liouville form is $r\alpha$. Fix an admissible Hamiltonian $H$, zero on the interior of $D^*S^n$ and given on the end by a convex function $h(r)$, strictly convex for $1<r<r_{\max}$ for some $r_{\max}>1$ sufficiently close to $1$, and linear of slope $\sigma$ for $r\geq r_{\max}$. In the following result, we will consider $kH$ for $k \in \N$, and we always fix $r_{\max}=r_{\max}(H)$ when $k$ varies.

\begin{lma}\label{lma:action-comparision}
Suppose that $k\sigma$ lies outside the Reeb period spectrum. Then a closed Reeb orbit $x$ of contact action $T=\int_x\alpha<k\sigma$ corresponds to a one-periodic orbit $y$ of $kH$ at the radius determined by $kh'(r)=T$. Its symplectic action is $\mathcal A_{kH}(y)=rT-kh(r)=:\mathfrak a_{kH}(T)$. Also, for $0\leq T_1\leq T_2\leq k\sigma$ we have
\begin{equation} \label{eq:action-comparsion}
T_2-T_1\ \leq\ \mathfrak a_{kH}(T_2)-\mathfrak a_{kH}(T_1)\ \leq\ r_{\max}(T_2-T_1).
\end{equation}
Moreover, for $0<T\leq k\sigma$ the isomorphisms $\SH_*^{<T}(D^*S^n;\bK)\simeq\mathrm{HF}_*^{<\mathfrak a_{kH}(T)}(kH;\bK)$ commute with the structure maps.
\end{lma}

\begin{proof}
On the level $r$ the Hamiltonian vector field is $kh'(r)$ times the Reeb vector field. Substituting the resulting orbit in the symplectic action gives $rT-kh(r)$. Differentiating with respect to $T$ gives $\mathfrak a_{kH}'(T)=r$, since $kh'(r)=T$. Then the inequalities in (\ref{eq:action-comparsion}) follow by integration and continuity at the endpoints, as in \cite[Section~2.1, equations~(2.3)--(2.4)]{CGGM}. Finally, the conclusion on filtered isomorphisms is  \cite[Theorem~3.5]{CGGM-barcode}.
\end{proof}

For a non-degenerate perturbation $\widetilde{H}$ of $kH$, recall that the symplectic action filtration of a Floer chain $c=\sum_y a_y y\ne0$ is defined by 
\begin{equation} \label{eq:ham-filtration} \ell(c):=\max_{a_y\ne0}\mathcal A_{\widetilde{H}}(y) 
 = \max_{a_y\ne0} \left(\int_{S^1}y^*\lambda - \int_0^1 \widetilde{H}_t(y(t))dt\right) \end{equation}
with $\ell(0)=-\infty$, where $\lambda$ is the Liouville form of $T^*S^n$, equal to $r\alpha$ on the cylindrical end. Thus $c$ lies in the subcomplex below level $t$ precisely when $\ell(c)<t$. For each fixed $k$ and $\ep>0$, one can choose the perturbation $\widetilde{H}$ sufficiently close to $kH$ so that every generator arising from a Reeb orbit of period $T$ has its symplectic action within $\ep/2$ of $\mathfrak a_{kH}(T)$, by continuity of the action on each isolated orbit circle. This, together with (\ref{eq:action-comparsion}) in Lemma~\ref{lma:action-comparision}, implies that a Floer differential cylinder $u$ in the Hamiltonian Floer homology of $\widetilde{H}$ between generators arising from orbits of periods $T_1,T_2$ satisfies
\begin{equation} \label{eq:energy-control}
|T_1-T_2|-\ep\ \leq\ E(u)\ \leq\ r_{\max}|T_1-T_2|+\ep,
\end{equation}
where $E(u)$ denotes the energy of $u$ (see \cite[equation~(3.4) and Sections~3.2.1 and~3.3.2]{CGGM}).

\section{Proof of Theorem \ref{thm: fin}}\label{sec:proof Rab}
\subsection{Field coefficients: proof of Theorem \ref{thm: fin}(i)}  
We first uniformly bound the lengths of the finite bars in Rabinowitz Floer homology, where multiplication by powers of the class $\Theta$ allows us to compare the barcodes in different degrees. Then we use Lemma~\ref{lma: Rab to sh} to obtain the same bound in symplectic homology.

\begin{prop}\label{thm: Rab}
Let $\al$ be a contact form on $S^*S^n$, where $n \geq 3$, with finitely many prime periodic Reeb orbits, all of whose mean indices are non-zero. Then there exists a constant $\hat{C}$ depending only on $\al$ (in particular, independent of the field $\bK$) such that every finite bar in $\hat{\cB}(S^*S^n, \al; \bK)$ is of length at most $\hat{C}.$\end{prop}

To prove Proposition~\ref{thm: Rab}, we need a few lemmas. List the finitely many prime closed Reeb orbits by $x_1,\ldots,x_r$. For each $1\leq i\leq r$, for brevity denote by $T_i>0$ the period of $x_i,$ by $\Delta_i:=\hat{\mu}(x_i) \neq 0$ its mean index, and by $\theta_i = \frac{T_i}{\Delta_i}$ its slope as in \eqref{dfn:slope}. We first consider the iterates that can contribute to a fixed degree.

\begin{lma}\label{lma:rfh-degree-support}
For every $m\in\N$ and $\sigma\in\{1,-1\}$, the local level Rabinowitz homology of the orbit circle of $x_i^{\sigma m}$ satisfies
\begin{equation}\label{eq:positive-local-support}
\RFH_j^{\mathrm{loc}}(x_i^{\sigma m};\bK)\neq0 \quad\Longrightarrow\quad \sigma m\Delta_i-(n-1)\leq j\leq\sigma m\Delta_i+n.
\end{equation}
Here $\sigma=-1$ denotes the critical circle of negative Rabinowitz action. Moreover, set 
\begin{equation}\label{eq:largest-action}
C_j:=1+\bigl(\max\{|j|,|j+1|\}+n\bigr)\max_{1\leq i\leq r}|\theta_i|.
\end{equation}
Then $\hat{V}_j^t(\bK)=0$ for $t<-C_j$, and $\pi_j^{t,\infty}:\hat{V}_j^t(\bK)\to\hat{V}_j^\infty(\bK)$ is an isomorphism for $t>C_j$.
\end{lma}

\begin{proof}
For a positive iterate $x_i^m$, recall that $\RFH_j^{\mathrm{loc}}(x_i^m;\bK)$ is the local level Rabinowitz homology defined in \cite[paragraph right above Proposition~2.28]{CHO}. It is computed by the local Hamiltonian Floer complex of the orbit circle on the convex part of a radial Hamiltonian. The path in Section~\ref{sec-reeb} is the restriction of the linearized Reeb flow to the contact distribution $\xi$, which is called a transverse path and has dimension\footnote{The full Hamiltonian path in ${\rm Sp}(2n)$ also acts on the plane spanned by $\partial_r$ and $R_\alpha$. For radial function $H=h(r)$, the differential of the flow fixes $R_\alpha$ and sends $\partial_r$ to $\partial_r+t h''(r)R_\alpha$, by the formula $X_H = h'(r)R_{\alpha}$ right above \cite[(2.1)]{CGGM}. This shear map has mean index zero, so the full path and its transverse part have the same mean index $m\Delta_i$.} equal to $2n-2$. 

Now, applying \eqref{mean-index-bounds} to the transverse path of $x_i^m$ gives
\[ m\Delta_i-(n-1)\leq\mu_-(x_i^m)\leq\mu_+(x_i^m)\leq m\Delta_i+(n-1). \]
By \eqref{eq:prelim-local-degree}, a local generator in degree $j$ satisfies $\mu_-(x_i^m)\leq j\leq\mu_+(x_i^m)+1$. The additional degree at the upper endpoint comes from the orbit circle family. In the non-degenerate case, its two generators have degrees $\mu(x_i^m)$ and $\mu(x_i^m)+1$. This proves \eqref{eq:positive-local-support} for a positive iterate. To deal with the negative iterates $x_i^{-m}$ where $m\in\N$, let us consider the local level Rabinowitz cohomology of $x_i^m$. Then \cite[proof of Proposition~2.28 and Theorem~3.1]{CHO} gives
\begin{equation}\label{eq:local-duality}
\RFH_j^{\mathrm{loc}}(x_i^{-m};\bK)\simeq\RFH^{1-j}_{\mathrm{loc}}(x_i^m;\bK).
\end{equation}
Over a field, the group on the right-hand side is dual to the local homology in degree $1-j$. Applying the positive degree estimate to $1-j$ gives $-m\Delta_i-(n-1)\leq j\leq-m\Delta_i+n$, as desired.

Since $\Delta_i \neq 0$, for any fixed grading $j\in\Z$, there are only finitely many iterates of each prime closed Reeb orbit that can contribute non-trivially to this grading. Indeed, \eqref{eq:positive-local-support} gives $|\sigma m \Delta_i - j| \leq n$, so $m|\Delta_i| \leq |j| +n$. Therefore, the absolute value of the action of such an iterate is at most $(|j|+n)|\theta_i|$.

Finally, recall that $\hat{V}_j(S^*S^n,\al;\bK)=\{\hat{V}_j^t(\bK)\}_{t\in\R}$ denotes the persistence $\bK$-module of the filtered $\RFH_j(D^*S^n;\bK)$. The discussion above implies that when $t<-C_j$, each finite window below $t$ has zero homology in degree $j$. Hence $\hat{V}_j^t(\bK)$ vanishes by \eqref{eq:filtered-RFH}. For $C_j<s<t$, the same argument yields zero for the filtered RFH of the finite action window in both degrees $j$ and $j+1$. Therefore, the exact sequence of \eqref{eq-chain-inclusion} implies that $\pi_j^{s,t}$ is an isomorphism, and passing to the direct limit gives the conclusion.
\end{proof}

Now, consider the class $\iota(\Theta)\in\hat{V}_{3n-2}^\infty(\bK)$, which comes from $\Theta\in\SH_{3n-2}(D^*S^n;\bK)$ defined in \eqref{eq:period}. Note that by our degree convention, $\deg(\Theta^k)=k(2n-2)+n$, where we omit the notation $\iota$. For brevity, write 
\begin{equation} \label{eq:critical-value-theta}
a_k:={\rm Cr}_{\RFH}(\Theta^k) \,\,\,\,\mbox{for $k\in\Z$}.
\end{equation}
When $k \geq 1$, the degree $k(2n-2)+n \geq 2$, so Lemma \ref{lma-cr-comp}(i) applies, and $a_k = {\rm Cr}_{\SH}(\Theta^k)$. This number is non-negative, since $\SH^{<t}_*(D^*S^n;\bK)=0$ for $t<0$; it is finite, since every class of $\SH_*(D^*S^n;\bK)$ comes from some finite level. When $k=0$, we have $a_0=0$ by Lemma~\ref{lma-cr-comp}(ii). Finally, consider $a_{-k}$ for $k\geq 1$. On the one hand, $a_{-k}<+\infty$, since again every class of $\RFH_*(D^*S^n;\bK)$ comes from some finite level. On the other hand, since $\Theta^k \Theta^{-k}=1$, the triangle inequality gives $0={\rm Cr}_{\RFH}(1)\leq a_k+a_{-k}$. Therefore, we have $a_{-k}\geq -a_k>-\infty$. In other words, $a_k$ is finite for every $k \in \Z$. The following result, proved along the same lines as Hingston--Rademacher's resonance theorem (see \cite{HR, COS}), shows that the sum $a_k + a_{-k}$ in fact admits an upper bound that is independent of $k$, and also independent of the field $\bK$ used to define Floer homologies. We emphasize that the following result is proved {\it without} assuming there are only finitely many prime closed Reeb orbits. 
 
 \begin{lma}\label{lma:rfh-inverse-cost}
Let $\al$ be a contact form on $S^*S^n$, where $n \geq 3$. Then there exists a constant $M_\al$ depending only on $\al$ such that, for every $k\in\Z$ and every coefficient field $\bK$,
\begin{equation}\label{Cr-uniform-bound}
0\leq a_k+a_{-k}\leq M_\al .
\end{equation}
\end{lma}

\begin{proof} Denote by $\Theta_\Z$ a generator of $\SH_{3n-2}(D^*S^n;\Z)\cong\Z$. We will prove \eqref{Cr-uniform-bound} with $M_\al:={\rm Cr}_{\SH}(\Theta_\Z)$, where ${\rm Cr}_{\SH}(\Theta_\Z)$ is defined as in (\ref{dfn-spectral-inv}) with integer coefficients. More precisely, fix a field $\bK$ and we will show that
\begin{equation}\label{eq:three-inequalities}
0\leq a_k+a_{-k}\leq{\rm Cr}_{\SH}(\Theta) \leq {\rm Cr}_{\SH}(\Theta_\Z) \,\,\,\,\mbox{for every $k \in \Z$}.
\end{equation}
In fact, for $k=0$, Lemma \ref{lma-cr-comp}(ii) applies and $a_0 =0$. Also, by the symmetry of the expression $a_k+a_{-k}$ in terms of $k$, it suffices to prove (\ref{eq:three-inequalities}) for $k \geq 1$.

\medskip

First, for $k \geq 1$, consider (unshifted) degree $d_k: = k(2n-2)-n+1$. Since $n \geq 3$, we have $d_k \geq 2$. Then by Lemma \ref{lma: Rab to sh}, the natural map $\iota: \SH_{d_k}(D^*S^n;\bK) \to \RFH_{d_k}(D^*S^n;\bK)$ is an isomorphism. We claim that 
\begin{equation} \label{eq: SH-1-dim}
\dim_{\bK} \SH_{d_k}(D^*S^n; \bK) = 1.
\end{equation}
Indeed, by (\ref{eq:rings}), we will consider two cases. 

\smallskip

\noindent Case 1: $n$ is odd or ${\rm char}(\bK) =2$. The computational result (\ref{eq:rings}) says $\RFH_{*}(D^*S^n;\bK)$ admits basis $u^m$ and $au^m$ for $m \in \Z$, where the unshifted degrees $\deg(u^m) = m(n-1)+n$, $\deg(au^m) = m(n-1)$, and $\Theta = u^2$. Matching the degree, note that there is no solution for $m(n-1)+n = d_k = (2k-1)(n-1)$, since otherwise $n-1 \mid n$ (which is impossible since $n \geq 3$); meanwhile, the only solution for $m(n-1) = d_k$ is $m=2k-1$. Therefore, in this case, we have 
\[ \SH_{d_k}(D^*S^n; \bK) \simeq \RFH_{d_k}(D^*S^n;\bK) \simeq \bK \left< au^{2k-1} \right>. \]

\noindent Case 2: $n$ is even and ${\rm char}(\bK) \neq 2$. The computational result (\ref{eq:rings}) says $\RFH_{*}(D^*S^n;\bK)$ admits basis $v^m$ and $bv^m$ for $m \in \Z$, where the unshifted degrees $\deg(v^m) = m(2n-2)+n$, $\deg(bv^m) = m(2n-2)-1+n$, and $\Theta = v$. Matching the degree, note that there is no solution for $m(2n-2)+n = d_k = (2k-1)(n-1)$, since again otherwise $n-1 \mid n$ (which is impossible since $n \geq 3$); meanwhile, the only solution for $m(2n-2)-1+n = d_k = (2k-1)(n-1)$ is $m = k-1$. Therefore, in this case, we have 
\[  \SH_{d_k}(D^*S^n; \bK) \simeq \RFH_{d_k}(D^*S^n;\bK) \simeq \bK \left< bv^{k-1} \right>.\]
This proves the claim (\ref{eq: SH-1-dim}). 

For brevity, for $k \geq 1$, denote by $B_k \in \SH_{d_k}(D^*S^n;\bK)$ the unique class such that $\iota(B_k) = au^{2k-1}$ for the first case, and again by $B_k \in \SH_{d_k}(D^*S^n;\bK)$ the unique class such that $\iota(B_k) = bv^{k-1}$ for the second case. Importantly, in both cases, we have the following identities in $\SH_*(D^*S^n;\bK)$:
\begin{equation} \label{eq:BV-identity}
\Theta \bullet B_k = B_{k+1} \quad \mbox{and} \quad \Delta(B_k) = (2k-1)\Theta^{k-1}. 
\end{equation}
Here, under Viterbo's isomorphism, $\bullet$ is the product $\ast$ in (\ref{triangle-Cr}). Indeed, for the first case, by (\ref{eq:compatibility}) we have $\iota(\Theta \bullet B_k) = u^2(a u^{2k-1}) = au^{2k+1} = \iota(B_{k+1})$, and Lemma \ref{lma:bv-odd-modtwo} shows 
\[ \iota(\Delta(B_k)) = \Delta(\iota(B_k)) = \Delta(au^{2k-1}) = (2k-1)u^{2k-2} = (2k-1)\Theta^{k-1}. \]
Similarly, for the second case, by (\ref{eq:compatibility}) we have $\iota(\Theta \bullet B_k) = v(bv^{k-1}) = bv^k = \iota(B_{k+1})$, and Lemma \ref{lma:bv-even} shows that 
\[ \iota(\Delta(B_k)) = \Delta(\iota(B_k)) = \Delta(bv^{k-1}) = (2k-1)v^{k-1} = (2k-1)\Theta^{k-1}. \]
This confirms identities in (\ref{eq:BV-identity}). 

\medskip

Second, we will prove that for any $k \geq 2$, the critical value $a_{-k}$ denoted  in (\ref{eq:critical-value-theta}) satisfies 
\begin{equation} \label{eq:ak-Bk}
a_{-k} = -{\rm Cr}_{\SH}(B_k).
\end{equation}
The (unshifted) degree $\deg(\Theta^{-k}) =n-k(2n-2) < -n$ when $k \geq 2$. Then Remark \ref{rmk:dual-action} says that $\Theta^{-k}$ corresponds to a non-zero class $\xi_k \in {\rm SH}^{1-(n-k(2n-2))}(D^*S^n; \bK) = {\rm SH}^{d_k}(D^*S^n; \bK)$ and $a_{-k} = -{\rm cr}_{\SH}(\xi_k)$; also, we have an isomorphism ${\rm SH}^{d_k}(D^*S^n; \bK) \simeq {\rm SH}^{d_k}_{>0}(D^*S^n; \bK)$. Moreover, for $k \geq 2$ (and recall $n \geq 3$), the degree $d_k >n+1$, therefore, by \cite[Lemma~6.4]{COS}, we have ${\rm SH}^{d_k}(D^*S^n; \bK) \simeq {\rm SH}_{d_k}(D^*S^n; \bK)^{\vee}$, the algebraic dual of ${\rm SH}_{d_k}(D^*S^n; \bK)$, and 
\[ {\rm cr}_{\SH}(\xi_k) = \inf\left\{{\rm Cr}_{\rm SH}(B) \,| \, \deg(B)=d_k, \,\, \left<B, \xi_k\right> \neq 0 \right\}. \]
By (\ref{eq: SH-1-dim}), every class $B$ of degree $d_k$ has the form $B = c B_k$ for some scalar $c \in \bK$. Since $\xi_k \neq 0$, we have $\left<B_k, \xi_k\right> \neq 0$. So $\left<B, \xi_k\right> \neq 0$ if and only if $c \neq 0$. Therefore, ${\rm cr}_{\SH}(\xi_k) = {\rm Cr}_{\rm SH}(cB_k) = {\rm Cr}_{\rm SH}(B_k)$. Combined with the previous equality $a_{-k} = -{\rm cr}_{\SH}(\xi_k)$, we confirm the equality (\ref{eq:ak-Bk}). 

\medskip

Third, we will prove that for any $k \geq 2$, the following inequality holds:
\begin{equation} \label{eq:Cr-Bk}
{\rm Cr}_{\SH}(\Theta^k) \leq {\rm Cr}_{\SH}(B_k) + {\rm Cr}_{\SH}(\Theta). 
\end{equation}
This will be derived from (\ref{eq:BV-identity}), where two constants $2k+1$ and $2k-1$ are involved. Observe that at least one of them is non-zero. Indeed, if ${\rm char}(\bK)=0$, then both are non-zero; if ${\rm char}(\bK)>0$, then if both are zero, then ${\rm char}(\bK) \mid 2k-1$ and ${\rm char}(\bK) \mid 2k+1$, which implies that ${\rm char}(\bK) \mid 2$. The only possibility is ${\rm char}(\bK) = 2$, then it contradicts divisibility ${\rm char}(\bK) \mid 2k-1$ or ${\rm char}(\bK) \mid 2k+1$. 

Now, if $2k+1 \neq 0$, then the second identity in (\ref{eq:BV-identity}) says that $\Delta(B_{k+1}) = (2k+1)\Theta^k$, which yields $\Theta^k = (2k+1)^{-1} \Delta(B_{k+1})$. Then by the triangle inequality of ${\rm Cr}_{\SH}$ in (\ref{triangle-Cr}) and the BV monotonicity in (\ref{eq:BV-mon}), 
\begin{align*}
{\rm Cr}_{\SH}(\Theta^k) = {\rm Cr}_{\SH}((2k+1)^{-1} \Delta(B_{k+1})) & = {\rm Cr}_{\SH}(\Delta(B_{k+1}))\\
& \leq {\rm Cr}_{\SH}(B_{k+1}) \\
& = {\rm Cr}_{\SH}(\Theta \bullet B_{k}) \leq {\rm Cr}_{\SH}(B_k) + {\rm Cr}_{\SH}(\Theta).
\end{align*}
Similarly, if $2k-1 \neq 0$, then again from the second identity in (\ref{eq:BV-identity}), we have $\Theta^{k-1} = (2k-1)^{-1} \Delta(B_k)$. Then by the triangle inequality of ${\rm Cr}_{\SH}$ in (\ref{triangle-Cr}) and the BV monotonicity in (\ref{eq:BV-mon}),
\begin{align*}
{\rm Cr}_{\SH}(\Theta^k) & \leq {\rm Cr}_{\SH}(\Theta^{k-1}) + {\rm Cr}_{\SH}(\Theta) \\
& =  {\rm Cr}_{\SH}((2k-1)^{-1} \Delta(B_k)) + {\rm Cr}_{\SH}(\Theta)\\
& = {\rm Cr}_{\SH}(\Delta(B_k)) + {\rm Cr}_{\SH}(\Theta) \leq {\rm Cr}_{\SH}(B_k) + {\rm Cr}_{\SH}(\Theta).
\end{align*}
This confirms (\ref{eq:Cr-Bk}). Therefore, together with (\ref{eq:ak-Bk}), we have for $k \geq 2$, 
\begin{equation} \label{ak-k2}
a_k + a_{-k} = {\rm Cr}_{\SH}(\Theta^k) - {\rm Cr}_{\SH}(B_k) \leq {\rm Cr}_{\SH}(\Theta) (=a_1). 
\end{equation}
For $k = 1$, the class $\Theta^{-1}$ has (unshifted) degree $2-n \leq -1$. Then Remark \ref{rmk:dual-action} says that $\Theta^{-1}$ corresponds to some class $\xi_1 \in \SH^{1-(2-n)}(D^*S^n; \bK) = \SH^{n-1}(D^*S^n; \bK)$, and $a_{-1} = -{\rm cr}_{\SH}(\xi_1)\leq 0$. Therefore, 
\[ a_1 + a_{-1} \leq a_1 = {\rm Cr}_{\SH}(\Theta). \]
Therefore, we have proved the second inequality in (\ref{eq:three-inequalities}). Moreover, using the relation $\Theta^k \Theta^{-k} =1$, Lemma \ref{lma-cr-comp}(ii) and triangle inequality of ${\rm Cr}_{\RFH}$ give
\[ 0 = {\rm Cr}_{\RFH}(1) \leq {\rm Cr}_{\RFH}(\Theta^k) +  {\rm Cr}_{\RFH}(\Theta^{-k}) = a_k + a_{-k}. \]
This proves the first inequality in (\ref{eq:three-inequalities}). 

\medskip

Finally, we will prove ${\rm Cr}_{\SH}(\Theta) \leq {\rm Cr}_{\SH}(\Theta_{\Z})$. For any filtered symplectic homology group over $\Z$, tensoring with $\bK$ induces a homomorphism 
\[ \rho^t: \SH_*^{<t}(D^*S^n; \Z) \to \SH_*^{<t}(D^*S^n; \bK) \,\,\,\,\mbox{for $t \in \R$}. \]
In particular, taking the direct limit over $t$, we get a homomorphism $\rho^{\infty}: \SH_*(D^*S^n; \Z) \to \SH_*(D^*S^n; \bK)$. Moreover, changing the coefficient commutes with the filtration inclusion and the continuation maps, therefore, at degree $3n-2$ and for every $t \in \R$, we have the following commutative diagram:  
\begin{equation}\label{eq:coefficient-square}
\xymatrix{
\SH^{<t}_{3n-2}(D^*S^n; \Z) \ar[r]^-{\pi^{t,\infty}_{\Z}} \ar[d]_-{\rho^t} & \SH_{3n-2}(D^*S^n; \Z) \ar[d]^-{\rho^\infty} \\
\SH^{<t}_{3n-2}(D^*S^n; \bK) \ar[r]^-{\pi^{t,\infty}_{\bK}} & \SH_{3n-2}(D^*S^n; \bK)
}
\end{equation}
Moreover, observe that $\rho^{\infty}(\Theta_\Z)$ is non-zero. Indeed, by the universal coefficient theorem, the map 
\[ \SH_{3n-2}(D^*S^n; \Z) \otimes \bK \to \SH_{3n-2}(D^*S^n; \bK) \,\,\,\,\mbox{by $X \otimes c \mapsto c \rho^{\infty}(X)$} \]
is injective. Meanwhile, $\SH_{3n-2}(D^*S^n; \Z) = \Z\left<\Theta_{\Z}\right>$ and $\Theta_{\Z} \otimes 1 \neq 0$, which implies that $\rho^{\infty}(\Theta_{\Z}) \neq 0$. Also, $\SH_{3n-2}(D^*S^n; \bK) = \bK\left<\Theta\right>$, then 
\begin{equation} \label{image-Theta}
\rho^{\infty}(\Theta_{\Z}) = c \,\Theta \,\,\,\,\mbox{for some non-zero $c \in \bK$.}
\end{equation}
Now, let $t \in \R$ be a level such that $\Theta_{\Z}$ lies in the image of $\pi_{\Z}^{t, \infty}$, say $\Theta_{\Z} = \pi_{\Z}^{t, \infty}(y)$ for some $y \in \SH^{<t}_{3n-2}(D^*S^n; \Z)$. Then the commutative diagram (\ref{eq:coefficient-square}) yields the following diagram that keeps track of each element:
\[ 
\xymatrix{
y \ar@{|->}[r] \ar@{|->}[d] & \Theta_\Z \ar@{|->}[d] \\ \rho^t(y) \ar@{|->}[r] & c\,\Theta
}
\]
Explicitly, we have $\pi^{t,\infty}_{\bK} \big(\rho^t(y)\big) = \rho^\infty \big(\pi^{t,\infty}_{\Z}(y)\big) = \rho^\infty(\Theta_\Z) = c\,\Theta$. This means $c\,\Theta$ lies in the image of $\pi^{t,\infty}_{\bK}$, in particular, the class $\Theta$ also lies in the image of $\pi^{t,\infty}_{\bK}$. This proves that ${\rm Cr}_{\SH}(\Theta) \leq {\rm Cr}_{\SH}(\Theta_{\Z})$ as desired. This completes the proof. \end{proof}

Finally, since multiplication by $\Theta^k$ takes degree $j$ to $j+k(2n-2)$ and multiplication by $\Theta^{-k}$ returns to degree $j$, we can use Lemma~\ref{lma:rfh-inverse-cost} to compare the two persistence modules.

\begin{lma}\label{lma:rfh-filtered-periodicity}
Let $\al$ be a contact form on $S^*S^n$, where $n \geq 3$, with finitely many prime periodic Reeb orbits, all of whose mean indices are non-zero. Then there exists a constant $C'$ depending only on $\al$ such that for every $j,k\in\Z$ and every coefficient field $\bK$, the persistence modules $\hat{V}_j(\bK)$ and $\hat{V}_{j+k(2n-2)}(\bK)[c_k]$ are $C'$-interleaved for a suitable shift $c_k$.
\end{lma}

Here, the notation $\hat{V}_{*}(\bK)[c_k]$ means the persistence module $\hat{V}_*(\bK)$ shifted by constant $c_k$, where $\hat{V}_*(\bK)[c_k]^t: = \hat{V}_*(\bK)^{t+c_k}$ for any $t \in \R$.

\begin{proof}[Proof of Lemma \ref{lma:rfh-filtered-periodicity}]
The proof of the required interleaving relation follows the argument in \cite[Section~4, Proposition~36]{KS-bounds}. Let $L$ be sufficiently large, more explicitly $L>\max\{C_n,M_\al+2\}$, where $C_n$ is from \eqref{eq:largest-action} and $M_\al$ is from Lemma \ref{lma:rfh-inverse-cost}. Denote by $e_L$ the unique preimage of the multiplicative identity $1$ in $\hat{V}_n^\infty$ under the map $\pi_n^{L,\infty}$, which is an isomorphism by Lemma~\ref{lma:rfh-degree-support}. For $k\in\Z$, denote $A_k=a_k+1$ where recall $a_k = {\rm Cr}_{\RFH}(\Theta^k)$. Then by \eqref{dfn-spectral-inv-2} we can choose $x_k\in\hat{V}_{n+k(2n-2)}^{A_k}$ mapping to $\Theta^k$. Moreover, $A_k+A_{-k}<L$ by \eqref{Cr-uniform-bound} in Lemma \ref{lma:rfh-inverse-cost}. Hence
\begin{equation}\label{eq:unique-e}
\pi_n^{A_k+A_{-k},L}(x_kx_{-k})=e_L,
\end{equation}
since at level $L$ the class $e_L$ is the unique class that maps to $1$. The same equality holds if we switch the factors $x_k$ and $x_{-k}$.

Next, denote by $\tau_k=(L-A_k-A_{-k})/2>0$. Then multiplication by $x_k$ and $x_{-k}$, followed by the structure maps of shift $\tau_k$, provides the persistence morphisms
\[ \cdot x_k:\hat{V}_j\longrightarrow\hat{V}_{j+k(2n-2)}[A_k+\tau_k],\qquad \cdot x_{-k}:\hat{V}_{j+k(2n-2)}\longrightarrow\hat{V}_j[A_{-k}+\tau_k], \]
by the filtered product in \cite[Theorem~2.1]{CHO}. The equality \eqref{eq:unique-e} implies that their composition, with the indicated shifts, is multiplication by $e_L$. In particular, the unit, represented at action zero, maps to $e_L$ from any sufficiently small positive level. By the filtered unit relation in \cite[Section~5.3]{CHO} and \cite[Section~10.1, Proposition~10.1]{CO-ES}, multiplication by $e_L$ is the canonical structure map of shift $L$. Indeed, for small $\ep>0$, let $1_{\ep} \in \hat{V}_n^{\ep}$ be the unit at level $\ep$, so that $e_L = \pi_n^{\ep, L}(1_{\ep})$. Multiplication by $1_{\ep}$ is the structure map $\pi^{t,t+\ep}$, and the filtered product commutes with the structure maps. Therefore, multiplication by $e_L$ is $\pi^{t+\ep, t+L} \circ \pi^{t, t+\ep} = \pi^{t, t+L}$. The same conclusion holds for the other composition. Therefore, after adjusting the action shift in a symmetric way, we obtain the desired $C'$-interleaving relation with $C'=L/2$ and $c_k=(A_k-A_{-k})/2$.
\end{proof}

Now we are ready to prove Proposition \ref{thm: Rab}. 

\begin{proof}[Proof of Proposition~\ref{thm: Rab}]
By Lemma~\ref{lma:rfh-degree-support}, the finite bars in $\bigsqcup_{0\leq r<2n-2}\hat{\cB}_r(S^*S^n,\al;\bK)$ have length at most $B':=2\max_{0\leq r<2n-2}C_r$, where $C_r$ is defined in (\ref{eq:largest-action}). Since any degree can be written as $j=r+k(2n-2)$ with $0\leq r<2n-2$, Lemma~\ref{lma:rfh-filtered-periodicity} compares its persistence module with one of these $2n-2$ modules by a $C'$-interleaving up to shift. Therefore, their associated barcodes are at bottleneck distance at most $C'$ up to shift, by \cite[Section~2.3]{KS-bounds}. For any $\ep>0$, take a matching of cost at most $C'+\ep$. A finite bar in degree $j$ matched to a zero-length bar has length at most $2(C'+\ep)$. If it is matched to a finite bar with positive length in degree $r$, the two lengths differ by at most $2(C'+\ep)$. Letting $\ep$ tend to zero, we see that $\hat{C}=B'+2C'$ serves as the desired constant.
\end{proof}

Finally, we prove Theorem \ref{thm: fin}(i). 

\begin{proof}[Proof of Theorem \ref{thm: fin}(i)]
Fix a degree $r \in \Z$ and a level $t>0$ outside the period spectrum, and denote the canonical map $V_r^t(\bK)\to\hat V_r^t(\bK)$ by $\iota_t$. We claim that 
\[ \iota_t|_{\ker(V_r^t(\bK)\to V_r^\infty(\bK))}: \ker(V_r^t(\bK)\to V_r^\infty(\bK)) \to \hat V_r^t(\bK) \quad \mbox{is injective}.\]
Rewrite the second long exact sequence in the proof of Lemma \ref{lma: Rab to sh}:
\[ \cdots \to \SH^{-r}(D^*S^n; \bK) \xrightarrow{c_t} V_r^t(\bK) \xrightarrow{\iota_t} \hat{V}_r^t(\bK) \to \SH^{-r+1}(D^*S^n; \bK) \to \cdots,\]
then $\ker \iota_t = {\rm im} \, c_t$. Moreover, by choosing $0<\ep<t$ sufficiently small (say, smaller than the smallest period of the Reeb orbits), then we have the following commutative diagram 
\begin{equation*}
    \xymatrix{
    \SH^{-r}(D^*S^n; \bK)\ar[rr]^{c_t} \ar[rd]_-{c_\ep} && V_r^t(\bK) \\
    & V_r^{\ep} \simeq H_r(S^n; \bK) \ar[ru]_-{\pi_r^{\ep,t}} &}
\end{equation*}
where $V_r^{\ep} \simeq H_r(S^n; \bK)$ holds since at this level, only the constant loops contribute. In particular, $c_t = \pi_r^{\ep, t} \circ c_{\ep}$ and any image of $c_t$ is already an image of $c_{\ep}$. Now, suppose $x \in \ker(V_r^t(\bK)\to V_r^\infty(\bK))$ such that $\iota_t(x)=0$, so $x = \pi_r^{\ep, t}(y)$ for some $y \in H_r(S^n; \bK)$. Then since $\pi_r^{t, \infty}(x) = 0$, we have
\[ 0 = \pi_r^{t, \infty}(x) = \pi_r^{t, \infty}(\pi_r^{\ep, t}(y)) = \pi_r^{\ep, \infty}(y).\]
Moreover, under Viterbo's isomorphism, the map $\pi_r^{\ep, \infty}$ is induced by the inclusion of the constant loops (see \cite[Lemma 1.11 and Corollary 1.12]{CFO}), which has the evaluation map $\gamma \mapsto \gamma(0)$ as a left inverse. Therefore, $\pi_r^{\ep, \infty}$ is injective and then $y=0$, which implies that $x=0$. This confirms our claim. 

Next, let us take $C = \hat{C}$, the constant in Proposition \ref{thm: Rab}, and we will prove that all finite bars in ${\cB}_r(S^*S^n, \al; \bK)$ are of length at most $\hat{C}$. Suppose not, then there exists a finite bar with endpoints $b<d$ but $d-b>\hat{C}$. Since symplectic homology vanishes below the level $0$, the left endpoint $b \geq 0$. Choose $t<s$ outside the period spectrum, $t$ sufficiently close to $b$ and $s$ sufficiently close to $d$, such that 
\[ 0 \leq b<t <s < d \quad \mbox{and} \quad s-t>\hat{C}.\]
Then, there exists a non-zero element $x$ at level $t$ and lying in $\ker(V_r^t(\bK) \to V_r^{\infty}(\bK))$. By the injectivity in the claim above, the image $\iota_t(x) \neq 0$ in $\hat{V}^t_r(\bK)$. Meanwhile, consider $\pi_r^{t,s}(x) \in V_r^{s}(\bK)$, which is non-zero. For the same reason as the injectivity in the claim above (applied at level $s$), we know the image $\iota_s(\pi_r^{t,s}(x))$ is non-zero in $\hat{V}^s_r(\bK)$.

Finally, denote by
$\widehat{\pi}^{t,s}_r \colon \widehat{V}^t_r(\mathbb{K}) \to \widehat{V}^s_r(\mathbb{K})$ the structure maps of
$\widehat{V}_r(\mathbb{K})$, so that $\iota_s \circ \pi^{t,s}_r = \widehat{\pi}^{t,s}_r \circ \iota_t$. On the one
hand, $\widehat{\pi}^{t,s}_r(\iota_t(x)) = \iota_s(\pi^{t,s}_r(x)) \neq 0$. On the other hand,
$\widehat{\pi}^{t,\infty}_r(\iota_t(x)) = \iota_\infty(\pi^{t,\infty}_r(x)) = 0$, so $\iota_t(x)$ has no
component along the infinite bars of $\widehat{V}_r(\mathbb{K})$. Hence some finite bar of
$\widehat{V}_r(\mathbb{K})$ contains both levels $t$ and $s$, and its length is at least $s - t > \widehat{C}$.
This contradicts Proposition~\ref{thm: Rab}, which completes the proof.\end{proof}

\subsection{Ring coefficients: proof of Theorem \ref{thm: fin}(ii)} \label{ssec-uniform-bd-gbd} Recall that for a persistence module $V = (\{V^t\}_{t \in \R}; \{\pi^{s,t}: V^s \to V^t\}_{s \leq t \in \R})$, over a general coefficient ring $R$, we define the boundary depth $\beta(V) \in [0,\infty]$ as
\begin{equation}\label{eq:dfn-bd}
\beta(V) := \inf\bigl\{B>0\,\big|\, \pi^{t,t+B}\bigl(\ker \pi^{t,\infty}\bigr)=0\ \text{for every }t\in\R\bigr\}. 
\end{equation}
For a graded persistence module we require the same bound in every degree. Over a field, $\beta(V)$ is the supremum of the lengths of its finite bars, with value zero if there are no finite bars. In what follows, we will consider the persistence module of filtered symplectic homology $V(S^*S^n, \al; R)$ over a specified family of coefficient rings $R$.

%\begin{prop}\label{thm: fin gen}
%Let $\al$ be a contact form on $S^*S^n$, \jznote{where $n \geq 3$}, with finitely many prime periodic Reeb orbits, all of whose mean indices \jznote{are non-zero. Then there exists a constant $C$, depending only on $\alpha$, such that for every prime\footnote{\jznote{In fact, the same proof works when $q=2$ and the dimension $n$ is odd.}} $q>2$ and every integer $m \geq 1$, the boundary depth of $V(S^*S^n, \al; \Z/q^m\Z)$ is at most $mC.$}\end{prop}

\begin{proof}[Proof of Theorem \ref{thm: fin}(ii)]
For a coefficient ring $R$, set $V(R) := V(S^*S^n, \al; R)$ and $\beta(R) := \beta(V(R))$ for brevity. Now, specify $R_i := \Z/q^i\Z.$ Note that for all $1 \leq i < m,$ the multiplication map by $q$ produces the exact sequence
\[ 0 \to \Z/q^i\Z \xrightarrow{\times q} \Z/q^{i+1}\Z \to \Z/q\Z \to 0. \]
The filtered Floer chain groups over $\Z$ are free, and the change of coefficients commutes with the filtration inclusions and continuation maps. This induces a Bockstein long exact sequence of persistence modules over these ring coefficients:
\begin{equation} \label{VR-les} 
\ldots \to V_{*+1}(\Z/q\Z) \xrightarrow{\delta_{*+1}} V_*(R_{i}) \xrightarrow{\iota_*} V_*(R_{i+1}) \xrightarrow{p_*} V_*(\Z/q\Z) \to V_{*-1}(R_i)\to\ldots 
\end{equation}
where $\delta_{*+1}$ denotes the connecting morphism. Passing to the direct limit in the filtration gives the same exact sequence for total symplectic homology. At this level, $\delta_{*+1}^{\infty}: V_{*+1}^{\infty}(\Z/q\Z) \to V_*^{\infty}(R_i)$ is defined in the following way: choose a class $[\bar{x}] \in V_{*+1}^{\infty}(\Z/q\Z)$ represented by $\bar{x}$ in the chain complex at degree $*+1$ over $\Z/q\Z$ with a lift $x$ over $\Z$. The element $\bar{x}$ being a cycle means that $\partial x = qx'$ for some $x'$ (over $\Z$) at degree $*$. Then $0 = q\partial x'$ implies that $\partial x'=0$. In other words, $[x']$ represents a class over $\Z$ with $q[x'] =0$ (since $[qx'] = [\partial x] =0$). Then
\begin{equation} \label{dfn:delta-connect} \delta_{*+1}^{\infty}([\bar{x}]) = [x' \, \mbox{mod\,$q^i$}] \in V^{\infty}_{*}(R_i).
\end{equation}
For the corresponding boundary depths, we will prove that
\begin{equation} \label{eq:bd-tri}
\beta(R_{i+1}) \leq \beta(R_i) + \beta(\Z/q\Z).
\end{equation}

By our assumption, $\SH_*(D^*S^n; \Z)$ has no $q$-torsion. Recall from \cite[Section~3]{CJY} and \cite[Theorem~7.1(a)]{CHO} that this holds for every prime $q$ when $n$ is odd and for every odd prime $q$ when $n$ is even. Then by \eqref{dfn:delta-connect} we conclude that $\delta_{*+1}^{\infty}: V_{*+1}^{\infty}(\Z/q\Z) \to V_*^{\infty}(R_{i})$ vanishes: indeed, $q[x']=0$ and hence $[x']=0$ in $\SH_*(D^*S^n; \Z)$. This implies that
\begin{equation} \label{eq:delta-injective}
\iota_*^{\infty}: V_{*}^{\infty}(R_i) \to V_*^{\infty}(R_{i+1}) \quad \mbox{is injective for any $\ast$.}
\end{equation}

Suppose inductively that $\beta(R_i)<\infty$. Under our hypothesis, this holds for $i=1$ by Theorem~\ref{thm: fin}(i). Choose $b>\beta(\Z/q\Z)$ and $c>\beta(R_i)$, and set $s=t+b$. Then we will carry out a diagram chase along the following commutative diagram:
\[
\xymatrix@C=3em@R=4em{
V_j^t(R_i) \ar[r]^{\iota_j^t} \ar[d]^{\pi_j^{t,s}}
& V_j^t(R_{i+1}) \ar[r]^{p_j^t} \ar[d]^{\pi_j^{t,s}}
& V_j^t(\Z/q\Z) \ar[d]^{\pi_j^{t,s}}
\\
V_j^s(R_i) \ar[r]^{\iota_j^s} \ar[d]_{\pi_j^{s,\infty}}
& V_j^s(R_{i+1}) \ar[r]^{p_j^s} \ar[d]^{\pi_j^{s,\infty}}
& V_j^s(\Z/q\Z)
\\
V_j^\infty(R_i) \ar[r]^{\iota_j^{\infty}}
& V_j^\infty(R_{i+1}) &
}
\]
Start from $z \in V_j^t(R_{i+1})$ such that $\pi_j^{t, \infty}(z) = 0$, i.e., $z \in \ker(V_j^t \to V_j^{\infty})$. Then $p_j^t(z)$ also maps to zero in $V^{\infty}_j(\Z/q\Z)$. Therefore, by the choice of $b$, we have
\[ p_j^s(\pi_j^{t,s}(z))=\pi_j^{t,s}(p_j^t(z))=0. \]
By the exactness of the middle row in the diagram above, there exists $y \in V_j^s(R_i)$ such that $\iota_j^s(y)=\pi_j^{t,s}(z)$. Then $\iota_j^{\infty}(\pi_j^{s,\infty}(y))=\pi_j^{s,\infty}(\iota_j^s(y))=\pi_j^{t,\infty}(z)=0$.
Then by \eqref{eq:delta-injective}, we know $\pi_j^{s,\infty}(y)=0$. In other words, $y$ maps to zero in $V_j^{\infty}(R_i)$. By the choice of $c$, we have $\pi_j^{s,s+c}(y)=0$. Therefore, we have
\[ \pi_j^{t,t+b+c}(z)=\pi_j^{s,s+c}(\iota_j^s(y))=\iota_j^{s+c}(\pi_j^{s,s+c}(y))=0. \]
Since this holds for any $z \in \ker(V_j^t \to V_j^{\infty})$, in every degree $j$ and at every level $t$, we conclude that $\beta(R_{i+1})\leq b+c$. Taking the infimum over $b$ and $c$ proves \eqref{eq:bd-tri}.

Therefore, from \eqref{eq:bd-tri} and induction on the exponent $m$, we have
\[\beta(R_m) \leq m\beta(\Z/q\Z)\leq mC,\]
%\begin{align*}
%    \beta(R_m) & = \beta(R_m) - \beta(R_{m-1}) + \beta(R_{m-1}) - \cdots +\beta(R_2) - \beta(\Z/q\Z) + \beta(\Z/q\Z)\\
%    & = \left(\beta(R_m) - \beta(R_{m-1})\right) + \cdots +\left(\beta(R_2) - \beta(\Z/q\Z)\right) + \beta(\Z/q\Z)\\
%    & \leq (m-1) \beta(\Z/q\Z) + \beta(\Z/q\Z) \leq m C
%\end{align*}}
where $C$ is the uniform constant from Theorem~\ref{thm: fin}(i) (when applied to the field coefficient $\bK = \Z/q\Z$). This completes the proof.
\end{proof}

\subsection{Boundary depth in Hamiltonian Floer homology}

Back to the definition of boundary depth in (\ref{eq:dfn-bd}), let us emphasize a relation in terms of the filtration introduced by (\ref{eq:ham-filtration}) that will appear quite often in the proof of \ref{thm:main}. By the last conclusion in Lemma \ref{lma:action-comparision}, we know that for any degree $j \in \Z$, any action level $0<T<k\sigma$, we have the following isomorphism 
\[ V_j^T(\bK) \simeq {\rm HF}_j^{<\mathfrak a_{kH}(T)}(kH; \bK)\]
that commutes with the structure maps. This means the persistence module of $kH$ agrees with $V_j(\bK)$ up to action level $k\sigma$ and then stays constant. The same identification holds for $V_j(R)$ with $R=\mathbb{Z}/q^m\mathbb{Z}$ as in
Theorem~\ref{thm: fin}(ii). Indeed, the proofs
of \cite[Proposition 3.1]{CGGM} and \cite[Theorem 3.5]{CGGM-barcode} use only monotone continuation maps, the resulting isomorphisms preserve the
grading, and the proofs apply in the same way over any coefficient ring. For the rest, we will use $R$ to denote either a field $\bK$ or the ring $\Z/q^m\Z$.

Observe that any $x \in V_j^T(R)$ dies in the persistence module of $kH$ precisely when $\pi_j^{T, k\sigma}(x)=0$ where $\pi_j^{T, k\sigma}$ is the structure map for $V_j(R)$. In particular, $\pi_j^{T, \infty}(x)=0$ in $V_j^{\infty}(R)$. For any $D> \beta(V_j(R))$, by definition (\ref{eq:dfn-bd}) we also have $\pi_j^{T, T+D}(x)=0$. Therefore, 
\[ \pi_j^{T, S}(x) =0 \qquad S:= \min\{k\sigma, T+D\}. \]
In particular, $S-T \leq D$. Then by (\ref{eq:action-comparsion}), we know that the symplectic action levels satisfy 
\[ \mathfrak a_{kH}(S) - \mathfrak a_{kH}(T) \leq r_{\max}(H)(S-T) \leq r_{\max}(H)D \]
where $r_{\max}(H)$ is a constant that only depends on $H$ and can be arbitrarily close to $1$. In other words, the boundary depth of the persistence module of $kH$, at degree $j$, is no bigger than $r_{\max}(H) \cdot \beta(V_j(R))$. This holds for any sufficiently small perturbation $\tilde{H}$ of $kH$.

Now, let $B>r_{\max}(H)\cdot \beta(V_j(R))$ and recall the filtration $\ell$ in (\ref{eq:ham-filtration}), associated to the Hamiltonian Floer homology of the non-degenerate perturbation $\widetilde{H}$. Then every non-zero boundary $b$ at degree $j$ has a primitive $h$ of degree $j+1$ satisfying
\begin{equation}\label{eq:prelim-boundary-primitive}
\partial h=b,\qquad \ell(h)<\ell(b)+B.
\end{equation}
Indeed, since the perturbation changes the boundary depth by at most a quantity that tends to $0$, by our condition on $B$, $[b] = 0$ in ${\rm HF}_j^{<\ell(b)+B}(\widetilde H; R)$, so there exists a primitive of $b$ already on the level of $\ell(b)+B$.

\section{Proof of Theorem \ref{thm-reeb-quasi-prime-cijt}}\label{sec:cijt}

In this section we prove a version of the common index jump theorem, also known as index recurrence, when only iterations of the form $Qp$ for a fixed number $Q$ and a prime $p$ of one of the symplectic paths are considered.

\subsection{Quasi-prime approximation} \label{sec-qp-app} For a number $a \in \R$, the notation $\floor{a}$ denotes the largest integer that is no bigger than $a$, $\ceil{a}$ denotes the smallest integer that is strictly bigger than $a$, and $\{a\} : = a - \floor{a}$ (that is, the fractional part of $a$). Thus we use the strict upper-integer convention $\ceil{a} = \floor{a} +1$. Finally, denote by
\begin{equation} \label{dfn-nearest-dist}
\|a\| : = \min\{a - \floor{a}, \ceil{a} - a\}
\end{equation}
which measures the distance from $a$ to its nearest integer.

\medskip

Let us start from the following proposition.

\begin{prop} \label{prop-app}
Let $\alpha_1,\ldots,\alpha_n$ be arbitrary real numbers. Then there exists a natural number $Q$, depending on $\alpha_1, ..., \alpha_n$, such that, for any given $\ep>0$, there exist infinitely many primes $p \geq 3$ satisfying
\[ \max_{1 \leq i \leq n} \|p \cdot Q\alpha_i\| < \ep \]
where $\|\cdot\|$ is the distance-type function defined in (\ref{dfn-nearest-dist}).
\end{prop}

\begin{rmk} The role of $Q$ in Proposition \ref{prop-app} is necessary in the sense that one cannot always take $Q =1$. For instance, if $n=1$ and $\alpha_1=\frac12$, then for any prime $p \geq 3$ (and if $Q = 1$), we have $\|p \cdot \frac{1}{2}\| = \frac{1}{2}$. However, if one allows to choose $Q = 2$, then obviously, for any prime (in fact, integer) $p \geq 3$, we have $\|p \cdot \frac{Q}{2}\| = 0$ and it satisfies the conclusion of Proposition \ref{prop-app}.
\end{rmk}

In order to prove Proposition \ref{prop-app}, let us recall that the distance-type function $\|\cdot\|$ defined in (\ref{dfn-nearest-dist}) satisfies the following triangle inequality,
\begin{equation} \label{equ-triangle}
\|x+y\| \leq \|x\| + \|y\|.
\end{equation}
However, it does {\it not} satisfy the rescaling property, that is, $\| \lambda x\| = |\lambda|\cdot \|x\|$, for the obvious reason that $\| \cdot \| \leq \frac{1}{2}$ by definition. In fact, even the inequality $\| \lambda x\| \leq |\lambda| \cdot \|x\|$ often fails. For instance, take $\lambda = \frac{1}{2}$ and $x = 3$, then $\frac{1}{2} = \|\lambda x \| >  |\lambda| \cdot \|x\| = 0$. Interestingly, if $\lambda$ is an integer, then we have the following property.

\begin{lma} \label{lem-integer}
For any $n \in \Z$ and $x \in \R$, we have $\|nx\| \leq |n| \cdot \|x\|$.
\end{lma}

\begin{proof} Choose an integer $m$ nearest to $x$. Since $nm \in \Z$, it follows from (\ref{dfn-nearest-dist}) that $\|nx\| \leq |nx - nm| = |n|\cdot \|x\|$. \end{proof}

Now, let us prove Proposition \ref{prop-app}.

\begin{proof} [Proof of Proposition \ref{prop-app}]
If all $\alpha_i$ for $i=1,\ldots,n$ are rational, write $\alpha_i=p_i/q_i$ with $q_i\in\N$, and take $Q=q_1\cdots q_n$. Then $Q\alpha_i\in\Z$, and for every prime $p$ we have $\|p\cdot Q\alpha_i\|=0<\ep$.

Now suppose that at least one of $\alpha_1,\ldots,\alpha_n$ is irrational. After reordering, choose a $\Q$-basis $1,\alpha_1,\ldots,\alpha_m$ of $\operatorname{span}_{\Q}\{1,\alpha_1,\ldots,\alpha_n\}$. We include $1$ to account for rational constant terms, which become integers after clearing denominators. By (1.3) in \cite[p.~406]{Har89}, proved at the end of Section~3 on p.~410--411, for every $\delta>0$ there are infinitely many primes $p\geq3$ such that the following inequality holds:
\begin{equation} \label{har-ineq}
\max_{1\leq i\leq m}\|p\cdot\alpha_i\|<\delta.
\end{equation}
Indeed, rational independence with $1$ implies the compatibility required there: a combination over $\Z$ of $\alpha_1,\ldots,\alpha_m$ that is rational must be zero. 

Now, for each $j=m+1,\ldots,n$, there exist $b_{j0},b_{j1},\ldots,b_{jm}\in\Q$ such that
\[ \alpha_j=b_{j0}\cdot1+b_{j1}\alpha_1+\cdots+b_{jm}\alpha_m. \]
Take
\[ Q:=\text{product of all denominators of } \{b_{jk}\}_{m+1\leq j\leq n,\,0\leq k\leq m}, \]
where we take $Q=1$ if all denominators are $1$. In particular,
\[ Q\alpha_j=\widetilde b_{j0}\cdot1+ \widetilde b_{j1}\alpha_1+\cdots+\widetilde b_{jm}\alpha_m, \qquad \widetilde b_{jk}=Qb_{jk}\in\Z. \]
We emphasize that the integer $Q$ has been chosen independently of $\delta$ and $\ep$. Then, for the primes satisfying \eqref{har-ineq}, Lemma~\ref{lem-integer} gives
\begin{equation} \label{pQ-est-1}
\max_{1\leq i\leq m}\|p\cdot Q\alpha_i\| \leq Q\max_{1\leq i\leq m}\|p\alpha_i\|<Q\delta.
\end{equation}
Moreover, for $m+1\leq j\leq n$, the triangle inequality \eqref{equ-triangle} and Lemma~\ref{lem-integer} yield
\begin{align*}
\|p\cdot Q\alpha_j\| &=\left\|p\widetilde b_{j0}+p\widetilde b_{j1}\alpha_1+ \cdots+p\widetilde b_{jm}\alpha_m\right\| \\
&=\left\|p\widetilde b_{j1}\alpha_1+ \cdots+p\widetilde b_{jm}\alpha_m\right\| \\
&\leq |\widetilde b_{j1}|\,\|p\alpha_1\|+ \cdots+|\widetilde b_{jm}|\,\|p\alpha_m\|.
\end{align*}
Set
\[ D:=\max\left(\{0\}\cup \left\{\sum_{k=1}^m|\widetilde b_{jk}|:m+1\leq j\leq n\right\}\right). \]
Then, with an empty maximum interpreted as zero,
\begin{equation} \label{pQ-est-2}
\max_{m+1\leq j\leq n}\|p\cdot Q\alpha_j\| \leq D\max_{1\leq i\leq m}\|p\alpha_i\|.
\end{equation}
Given $\ep>0$, choose $\delta=\ep/\max\{Q,D\}$. For the infinitely many primes satisfying \eqref{har-ineq}, \eqref{pQ-est-1}--\eqref{pQ-est-2} imply
\[ \max_{1\leq i\leq n}\|p\cdot Q\alpha_i\| \leq\max\{Q,D\}\max_{1\leq i\leq m}\|p\alpha_i\|<\ep. \]
This proves the proposition, including the case $m=n$.
\end{proof}

\begin{rmk} From the proof of Proposition \ref{prop-app}, if $1, \alpha_1, ..., \alpha_n$ are rationally independent, then one can take $Q = 1$. \end{rmk}

\subsection{Quasi-prime common index jump theorem} \label{sec-quasi-prime-cijt}
We now combine Proposition~\ref{prop-app} with the index recurrence calculation in the proof of \cite[Theorem~5.2]{GG-LS}. The resulting theorem allows degenerate paths and degenerate iterates, and prescribes the iteration of a distinguished path in the form of $Qp$, where $Q$ is fixed and $p$ ranges over infinitely many primes. Along the proof, we will use the notations introduced in Section~\ref{sec-index}. 

\begin{prop}\label{thm-quasi-prime-cijt}
Let $\Phi_i\in\widetilde{{\rm Sp}}(2m)$, $i=1,\ldots,r$, be a finite collection of symplectic paths with positive mean indices $\widehat{\mu}(\Phi_i)>0$. Fix an integer $N \geq 1$. Then there exists a natural number $Q$, divisible by $N$ and depending only on $N$ and the paths, with the following property. For every integer $\ell_0 \geq 1$ and real $\eta>0$, there are infinitely many primes $p \geq 3$ for which one can choose positive integers $k_1,\ldots,k_r,d$, all divisible by $N$, satisfying
\begin{equation} \label{qp-centers}
k_1=Qp, \qquad k_i>\ell_0 \quad\mbox{for all }i,
\end{equation}
such that, for every $i$ and every $1\leq\ell\leq\ell_0$,
\begin{align}
|k_i\,\widehat{\mu}(\Phi_i)-d|&<\eta, \label{qp-mean}\\
\mu_\pm(\Phi_i^{k_i+\ell})&=d+\mu_\pm(\Phi_i^\ell), \label{qp-positive-side}\\
\mu_\pm(\Phi_i^{k_i-\ell})&=d-\mu_\mp(\Phi_i^\ell)+b_+(\Phi_i^\ell)-b_-(\Phi_i^\ell). \label{qp-negative-side}
\end{align}
Moreover, the indices at the centers satisfy
\begin{equation} \label{qp-center-indices}
d-m\leq\mu_-(\Phi_i^{k_i})\leq\mu_+(\Phi_i^{k_i})\leq d+m.
\end{equation}
Along these choices, every $k_i$ and $d$ tend to infinity as $p\to\infty$. 
\end{prop}

\begin{ex}[The non-degenerate case] \label{ex-nondegenerate-cijt}
Suppose that every path $\Phi_i$ in Proposition~\ref{thm-quasi-prime-cijt} is strongly non-degenerate, that is, every positive iterate is non-degenerate. Then all the degeneracy invariants vanish, and $\mu_-=\mu_+=\mu$ at every iterate. Then Proposition~\ref{thm-quasi-prime-cijt} says that there is a fixed $Q$ such that for every $\ell_0$ and $\eta>0$ one can choose infinitely many primes $p$ and positive integers $k_1,\ldots,k_r,d$ with $k_1=Qp$ and $k_i>\ell_0$, satisfying
\begin{align*}
|k_i\,\widehat{\mu}(\Phi_i)-d|&<\eta, \qquad d-m\leq\mu(\Phi_i^{k_i})\leq d+m,\\
\mu(\Phi_i^{k_i+\ell})&=d+\mu(\Phi_i^\ell), \qquad 1\leq\ell\leq\ell_0,\\
\mu(\Phi_i^{k_i-\ell})&=d-\mu(\Phi_i^\ell), \qquad 1\leq\ell\leq\ell_0.
\end{align*}
There is no signature correction in the last line because $b_+(\Phi_i^\ell)=b_-(\Phi_i^\ell)=0$. If furthermore the distinguished path $\Phi_1$ is hyperbolic, then $\widehat{\mu}(\Phi_1)=\mu(\Phi_1)\in\Z$ by \eqref{hyperbolic-indices}. Moreover, taking $\ell=1$, we get 
\[ d=\mu(\Phi_1^{k_1+1}) - \mu(\Phi_1) = k_1\widehat{\mu}(\Phi_1)=Qp \cdot \widehat{\mu}(\Phi_1). \]
Thus in this case the common shift is the mean index of the ``center'' iterate of $\Phi_1$. \end{ex}

\begin{proof}[Proof of Proposition~\ref{thm-quasi-prime-cijt}]
Write $\Delta_i:=\widehat{\mu}(\Phi_i)>0$ for $i=1,\ldots,r$. Recall from Section~\ref{sec-qp-app} that $\|x\|$ is the distance from $x$ to the nearest integer. For brevity, introduce the notation 
\[ [x]:=\floor{x+1/2}. \]
Then $|x-[x]|=\|x\|$ and thus $[x]$ is the nearest integer whenever $\|x\|<1/2$. For each $i$, let $A_i=\Phi_i(1)$, and let $D_i$ be the least common multiple (lcm) of the orders of the root-of-unity eigenvalues of $A_i$ (which come from the rational rotation blocks of $A_i$), with $D_i=1$ if there are none. Choose the angles of the irrational unit-circle eigenvalues of $A_i$ from their conjugate pairs so that these eigenvalues can be expressed in the following way, 
\[ \exp(\pm2\pi\sqrt{-1}\theta_{iq}), \qquad \theta_{iq}\in(0,1/2)\setminus\mathbb{Q}, \quad q=1,\ldots,s_i. \]
The list could be empty if $A_i$ has no such eigenvalues. Note that since only the distances of the angles $\theta_{iq}$ to the integers will be used, replacing any angle by its negative does not affect the arguments below. Set
\[ D:=\operatorname{lcm}(D_1,\ldots,D_r), \qquad c_i:=\frac{\Delta_1}{\Delta_i}>0. \]
In particular, $c_1=1$, and we emphasize that these data depend only on the paths.

We first consider the case $N =1$. Let us choose the desired multiplier $Q$ in the following way. Apply Proposition~\ref{prop-app} to the following set of real numbers:
\begin{equation} \label{qp-approximation-list}
\left\{\frac{c_i}{D}:1\leq i\leq r\right\}\cup\{\Delta_1\}\cup\left\{c_i\theta_{iq}:1\leq i\leq r,\ 1\leq q\leq s_i\right\}.
\end{equation}
Let $Q_0$ be the multiplier guaranteed by Proposition~\ref{prop-app}, and set $Q:=DQ_0$. Then for every $\delta>0$, there are infinitely many primes $p$ such that
\begin{equation} \label{qp-prime-returns}
\left\|Qp\cdot \frac{c_i}{D}\right\|<\delta, \qquad \left\|Qp\cdot\Delta_1\right\|<\delta, \qquad \|Qp \cdot c_i\theta_{iq}\|<\delta
\end{equation}
where the first two inequalities hold for every $1\leq i\leq r$, and the last holds for every $1\leq i\leq r$ and $1\leq q\leq s_i$. Indeed, apply Proposition~\ref{prop-app} to \eqref{qp-approximation-list} with $\ep = \delta/D$, and then use Lemma~\ref{lem-integer} multiplying by $D$. 

Now fix $\ell_0$ and $\eta$ as in the statement; without loss of generality, assume $\eta < 1/4$. Recall the sufficient condition and index calculation from the proof of \cite[Theorem~5.2, Section~5.2.1]{GG-LS} (which is more explicit in \cite[Lemma~5.6]{CGG}). For each $i$, there exists $\ep_i>0$ (depending on $\Phi_i, \ell_0, \eta$) such that for every integer $k$ satisfying
\begin{equation} \label{local-return}
k>\ell_0, \qquad D_i\,|\,k, \qquad \|k\theta_{iq}\|<\ep_i \quad\mbox{for all $1\leq q \leq s_i$}
\end{equation}
we have for $d_i(k):=[k\Delta_i]$ (depending on $k$) the following holds:
\begin{equation} \label{local-mean-error}
|k\Delta_i-d_i(k)|<\eta \leq \frac14,
\end{equation}
and, for $1\leq\ell\leq\ell_0$,
\begin{align}
\mu_\pm(\Phi_i^{k+\ell})&=d_i(k)+\mu_\pm(\Phi_i^\ell), \label{local-positive}\\
\mu_\pm(\Phi_i^{k-\ell})&=d_i(k)-\mu_\mp(\Phi_i^\ell)+b_+(\Phi_i^\ell)-b_-(\Phi_i^\ell). \label{local-negative}
\end{align}

Next, we will carefully pick integers $k_1, ..., k_r$ so that for each $i$, the integer $k_i$ satisfies \eqref{local-return} for the path $\Phi_i$ and {all} the resulting shifts $d_i(k_i)$ agree. To start, let us choose $\delta>0$ sufficiently small so that
\begin{equation} \label{qp-delta-choice}
(D\Delta_i+1)\delta<\eta\,\,\,\,\mbox{and}\,\,\,\, (1+D|\theta_{iq}|)\delta<\ep_i
\end{equation}
with the first inequality imposed for every $1\leq i\leq r$, and the second for every $1\leq i\leq r$ and $1\leq q\leq s_i$. For a prime satisfying \eqref{qp-prime-returns}, for simplicity write $K:=Qp (=DQ_0p)$ and define
\begin{equation} \label{qp-rounded-centers}
k_i:=D\left[\frac{Kc_i}{D}\right], \qquad d:=\left[K\Delta_1\right].
\end{equation}
Since $K$ is divisible by $D$ and $c_1=1$, we have $k_1=K=Qp$, as required in \eqref{qp-centers}. Also, $D\,|\,k_i$ (hence, $D_i\,|\,k_i$) and $d\in\Z$. The approximation in \eqref{qp-prime-returns} yields
\begin{align*}
|k_i-Kc_i| =\left|D\left[\frac{Kc_i}{D}\right]-Kc_i\right| =D\left|\left[\frac{Kc_i}{D}\right]-\frac{Kc_i}{D}\right| = D\left\|\frac{Kc_i}{D}\right\| <D\delta, 
\end{align*}
and 
\begin{align*}
|d-K\Delta_1| =|[K\Delta_1]-K\Delta_1| = \|K\Delta_1\| <\delta.
\end{align*}
Using $c_i\Delta_i=\Delta_1$, we obtain
\begin{align*}
|k_i\Delta_i-d| & \leq |k_i\Delta_i - K \Delta_1| + |K\Delta_1 - d| \\
&\leq\Delta_i|k_i-Kc_i|+|K\Delta_1-d| <(D\Delta_i+1)\delta<\eta, 
\end{align*}
which proves \eqref{qp-mean}, and similarly, 
\begin{align*}
\|k_i\theta_{iq}\|&\leq\|Kc_i\theta_{iq}\|+\|(k_i-Kc_i)\theta_{iq}\|\\
& \leq \|Kc_i\theta_{iq}\|+|(k_i-Kc_i)\theta_{iq}| <(1+D|\theta_{iq}|)\delta<\ep_i.
\end{align*}
The second estimate follows from the triangle inequality \eqref{equ-triangle} and $\|x\|\leq|x|$. Moreover, we also obtain that  
\begin{equation} \label{bounded-error}
k_i=Qpc_i+\mathcal O(1) \qquad \mbox{and} \qquad d=Qp\Delta_1+\mathcal O(1),
\end{equation}
where the errors $\mathcal O(1)$ are bounded independently of $p$. Since every $c_i$ and $\Delta_1$ are positive, discarding finitely many primes ensures that all $k_i>\ell_0$ and $d>0$. Then for every remaining (still infinitely many) prime $p$, the integers $k_i$ satisfy \eqref{local-return}. 

Let us check that all the shifts $d_i(k_i)$ agree with the integer $d$ in \eqref{qp-rounded-centers}. Indeed, 
\[ |d_i(k_i)-d|\leq|d_i(k_i)-k_i\Delta_i|+|k_i\Delta_i-d|<\frac14+\frac14=\frac12, \]
and two integers at distance less than $1/2$ must coincide. Substituting $d_i(k_i)=d$ into \eqref{local-positive} and \eqref{local-negative} proves the desired identities \eqref{qp-positive-side} and \eqref{qp-negative-side}, respectively. Finally, \eqref{mean-index-bounds} and $|k_i\Delta_i-d|<1/4$ give
\[ d-m-\frac14<\mu_-(\Phi_i^{k_i})\leq\mu_+(\Phi_i^{k_i})<d+m+\frac14. \]
Since all indices, $d$, and $m$ are integers, this is \eqref{qp-center-indices}. The estimates \eqref{bounded-error} also show that every $k_i$ and $d$ tend to infinity with $p$.

For general $N$, set $L:=ND$ and apply Proposition~\ref{prop-app} to the coordinates $c_i/L$, $\Delta_1/N$, and $c_i\theta_{iq}$, and let $Q_0$ denote the resulting multiplier. Set $Q:=LQ_0$. Then still with $K=Qp$, we can consider
\[ k_i:=L\left[\frac{Kc_i}{L}\right], \qquad d:=N\left[\frac{K\Delta_1}{N}\right]. \]
Then $k_1=Qp$, $L\,|\,k_i$, and $N\,|\,d$. As above, applying the approximation with $\ep = \delta/L$ before multiplying by $L$ gives the rounding errors $|k_i-Kc_i|<L\delta$ and $|d-K\Delta_1|<N\delta$. Then choosing $\delta$ sufficiently small yields the same argument and desired conclusions. This completes the proof. 
\end{proof}

Now we are ready to prove Theorem~\ref{thm-reeb-quasi-prime-cijt}.

\begin{proof}[Proof of Theorem~\ref{thm-reeb-quasi-prime-cijt}]
Fix $N \geq 1$ and apply Proposition~\ref{thm-quasi-prime-cijt} to the paths \eqref{reeb-linearized-path}, with $m=n-1$. \end{proof}

\section{Proof of the \ref{thm:main}} \label{sec-proof}

Suppose, to the contrary, that $(S^n,F)$ has only finitely many geometrically distinct prime closed geodesics, which we label $x_1,\ldots,x_r$. Let $z=x_1$ be the hyperbolic one. Our pinching condition is equivalent to $\left(\frac{\rho}{\rho+1}\cdot  \frac{n-1+a}{n-1}\right)^{2} < K \leq 1$ with $a=2$. Then Lemma~\ref{lma:pinching} gives, for all $1\leq i\leq r$, 
\begin{equation} \label{eq:index-xi}
\mu_-(x_i) \geq n-1 \quad \mbox{and} \quad \hat{\mu}(x_i)>n-1+a = n+1. 
\end{equation}
Let $T_i=\mathcal A_\alpha(x_i)$ and $\theta_i=T_i/\hat{\mu}(x_i)$, be the periods and the slopes of the prime closed geodesics, as in (\ref{dfn:contact action}) and (\ref{dfn:slope}). Choose a radial Hamiltonian $H$ as in \cite[Section~5.1]{CGGM}, with slope $\sigma>\mu(z)\max_{1 \leq i \leq r} \theta_i$ such that every positive integer multiple of $\sigma$ lies outside the period spectrum. In Case C below, when a second hyperbolic prime closed geodesic $x_2$ is involved, we label these two geodesics so that $\theta_2 \leq \theta_1$, and we further require that every positive integer multiple of $\frac{\mu(x_2)}{\mu(x_1)} \sigma$ lies outside the period spectrum. Such a $\sigma$ exists, since the period spectrum is at most countable. For the entire proof, we fix this $H$, and later we will change the iteration number $k$. Note that for sufficiently large $k$, the natural map from ${\rm HF}_*(kH; R)$ to ${\SH}_*(D^*S^n; R)$ is an isomorphism for degree $k\mu(z)$ and $k\mu(z)+1$. Here, $R$ can be any of the coefficient rings used below. Indeed, if $jT_i>k\sigma$, then \eqref{mean-index-bounds} gives
\begin{align*}
\mu_-(x_i^j) &\geq j\hat{\mu}(x_i)-(n-1) \\
& =\frac{jT_i}{\theta_i}-(n-1) >k\mu(z)+k\left(\frac{\sigma}{\max_{1 \leq i \leq r}\theta_i}-\mu(z)\right)-(n-1).
\end{align*}
The term in parentheses is positive, so for all sufficiently large $k$, every generator added beyond the slope $k\sigma$ has degree greater than $k\mu(z)+2$ by \eqref{eq:prelim-local-degree}. Then by \cite[Proposition~3.1 and Corollary~3.5]{CGGM}, both maps in
\begin{equation} \label{eq:SH-HF-iso}
\mathrm{HF}_*(kH;R)\longrightarrow\SH_*^{<k\sigma}(D^*S^n;R)\longrightarrow\SH_*(D^*S^n;R)
\end{equation}
are isomorphisms in degrees $k\mu(z)$ and $k\mu(z)+1$.

\medskip 

The proof splits into several cases. 

\medskip

\noindent {\bf Case A}. {\it Assume that $z$ is even (as defined in Section~\ref{ssec:pinching}).} Every iterate $z^m$ is good, so its local differential vanishes by \eqref{eq:prelim-local-operators}. Hence its local symplectic homology is 
\begin{equation} \label{eq:local-SH-good}
\SH_{*}^{\rm loc}(z^m; \Q) \simeq \Q[\mu(z^m)] \oplus \Q[\mu(z^m)+1].
\end{equation}
Here, $\Q[\mu(z^m)]$ means a copy of $\Q$ in degree $\mu(z^m)$; similarly for $\Q[\mu(z^m)+1]$. Fix $N=n-1$ for odd $n$ and $N=2(n-1)$ for even $n$. Fix $0<\eta < \min\{1, \min_{1 \leq i \leq r} \hat{\mu}(x_i) - (n+1)\}$, which is possible by (\ref{eq:index-xi}), choosing it small enough so that also $r_{\max}(H) \eta \max_{1 \leq i \leq r} \theta_i < C_0$, where $C_0$ is the crossing energy bound for $z$ that will be used below; this is done before choosing the prime $p$. The parameter $\ell_0$ of Theorem~\ref{thm-reeb-quasi-prime-cijt} plays no role in this proof, so we will take $\ell_0 = 1$. By Theorem~\ref{thm-reeb-quasi-prime-cijt} and Proposition~\ref{thm-quasi-prime-cijt}, we may fix $Q$ divisible by $N$, depending only on $N$ and the orbits. Then there is an increasing sequence of primes $p$ for which $k_1=Qp$, $N\mid d$, and \eqref{reeb-qp-mean} hold. Since $z$ is hyperbolic, by \eqref{hyperbolic-indices} and \eqref{reeb-qp-mean}, we have $|k_1\mu(z)-d|<\eta<1$. Both terms are integers, so $\mu(z^{k_1})=k_1\mu(z)=d$, where $d = (n-1)s$ for some $s\in\N$ depending on $p$. Then \eqref{eq:local-SH-good} says that the local symplectic homology of $z^{k_1}$ is supported in degrees $d$ and $d+1$.

Next, we will subdivide this case into two further subcases, depending on whether the two generators carry spectral invariants. For brevity, denote the two generators obtained by perturbing the orbit circle of $z^{k_1}$ by $\hat{\gamma}$ and $\check{\gamma}$, where $\deg(\hat{\gamma}) = d+1$ and $\deg(\check{\gamma}) = d$. For $d=k_1\mu(z)$ and $k_1=Qp$, the discussion above identifies the Hamiltonian Floer homology of $k_1H$ with symplectic homology in degrees $d$ and $d+1$ for sufficiently large $p$. Then, recall the definition of a spectral carrier. Consider first a non-degenerate Hamiltonian $\widetilde{H}$ and a fixed non-zero class $X \in {\rm HF}_*(\widetilde{H}; \Q)$. Following \cite[Section~2.4]{GG-CCR}, we say that a generator $x$ {\it carries the spectral invariant of $X$} if there is a cycle $c$ representing $X$ such that $x$ shows up in the expression of $c$ with a non-zero coefficient and 
\begin{equation} \label{eq:filtration-min}
\ell(x) = \ell(c) = \min\{\ell(c') \,| \, [c'] = X\}.
\end{equation}
In other words, $c$ is a filtration-minimizing cycle among all representatives of $X$. Then, consider the possibly degenerate Hamiltonian $k_1H$ as above and a fixed non-zero class $X \in \SH_*(D^*S^n; \Q)$. We say that an isolated orbit circle of $k_1H$ carries the spectral invariant of $X$ if there exists a sequence of non-degenerate perturbations $H_\nu \to k_1H$ in the $C^2$-sense and generators $x_\nu$ converging (up to time shift) to an orbit in that circle such that each $x_{\nu}$ carries the spectral invariant of the continuation image $X_{\nu}$ of $X.$ Now, focus on the orbit circle $z^{k_1}$, identified with an orbit circle of $k_1H$ via Lemma \ref{lma:action-comparision}, and we will choose the standard (sequence of) perturbation(s) discussed above, always with one maximum and one minimum. For our proof, one non-degenerate perturbation $\widetilde{H}$ sufficiently close to $k_1H$ is enough, and we fix this $\widetilde{H}$. Then we say that $\hat{\gamma}$ (respectively, $\check{\gamma}$) {\it carries a spectral invariant in $\SH_*(D^*S^n; \Q)$} if it carries, in the sense of (\ref{eq:filtration-min}), the spectral invariant of some non-zero class $X \in {\rm HF}_*(\widetilde{H}; \Q)$. A more conceptual description of a spectral carrier is given by Bai--Shelukhin--Wilkins--Xu \cite[Proposition~3.1, C.14, and Appendix B]{BSWX} via local Floer (co)homology.

\medskip

\noindent {\bf Case A.1}: {\it at least one of $\hat{\gamma}$ and $\check{\gamma}$ does {\rm not} carry a spectral invariant in $\SH_*(D^*S^n; \Q)$}. Let $x$ be such a generator from $\hat{\gamma}$ and $\check{\gamma}$. We will work with the Floer complex ${\rm CF}_*(\widetilde{H}; \Q)$ of the non-degenerate perturbation $\widetilde{H}$ of $k_1H$ chosen above, with differential $\partial$ and action filtration $\ell$. For two generators $y$ and $y'$, denote 
\begin{equation} \label{eq:diff-coeff}
\left<\partial y, y'\right>:= \, \mbox{the coefficient of $y'$ in $\partial y$}
\end{equation}
and call it the {\it differential coefficient} from $y$ to $y'$. If $\left<\partial y, y'\right> \neq 0$, then there exists a Floer cylinder from $y$ to $y'$, and every such cylinder $u$ will have energy 
\[ E(u) = \ell(y) - \ell(y').\]

Let $C$ be the constant from Theorem~\ref{thm: fin}(i). Fix constants 
\begin{equation} \label{cont-B-C}
B:=r_{\max}(H)\cdot C+1, \qquad C':=B+1. 
\end{equation}
Both $B$ and $C'$ only depend on $\alpha$ and $H$. In particular, they are independent of $p$. Apply Theorem~\ref{thm: fin}(i) with $\bK = \Q$, the boundary depth of filtered symplectic homology over $\Q$ is at most $C$ in every degree. Therefore, \eqref{eq:prelim-boundary-primitive} applies with this $B$ and we know that for every non-zero boundary $b \in {\rm CF}_*(\widetilde{H}; \Q)$, there exists a primitive $h$ as a chain, with $\partial h = b$, such that $\ell(h)<\ell(b)+B$.

\medskip

We claim that there are a generator $\widetilde{w} \neq x$ and a Floer cylinder $u$ of energy $E(u)<C'$ which either exits $x$ (i.e., goes from $x$ to $\widetilde{w}$ with $\left<\partial x, \widetilde{w}\right> \neq 0$), or enters $x$ (i.e., goes from $\widetilde{w}$ to $x$ with $\left<\partial \widetilde{w}, x\right> \neq 0$).

To prove the claim, suppose that no cylinder exiting $x$ has energy less than $C'$, then we will confirm the existence of a cylinder that enters $x$ with energy less than $C'$. By our assumption, every generator $y'$ with $\left<\partial x, y'\right> \neq 0$ satisfies $\ell(y') \leq \ell(x)-C'$, which implies that $\ell(\partial x) \leq \ell(x)-C'$. In what follows, we will modify $x$ to be a cycle and also lower the filtration.

If $\partial x \neq 0$, then (\ref{eq:prelim-boundary-primitive}) applies to the boundary $\partial x$ and yields a chain $h$ of degree $\deg(x)$ with $\partial h = \partial x$ and 
\[ \ell(h) < \ell(\partial x) + B \leq \ell(x) -C'+B< \ell(x).\]
If $\partial x =0$, then take $h=0$. Then $c:=x-h$ is a cycle. Moreover, since $\ell(h)<\ell(x)$, we know $\ell(c) = \ell(x)$. Next, suppose $[c]\neq 0$, where the representative $c$ contains $x$ with $\ell(c) =\ell(x)$. Meanwhile, at the corresponding degree $\deg(x)=d \,\, \mbox{or} \,\ d+1$, by (\ref{eq:SH-HF-iso}) we know the Hamiltonian Floer homology is identified with $\SH_*(D^*S^n; \Q)$. To avoid contradicting the hypothesis of this case that $x$ does not carry a spectral invariant, we conclude that $c$ is not filtration-minimizing among representatives of $[c]$ (see (\ref{eq:filtration-min})). In other words, there exists a cycle $y$ with $[y]=[c]$ and $\ell(y)<\ell(c) = \ell(x)$. If $[c]=0$, then take $y=0$. In both cases, $c-y$ is a boundary and $\ell(c-y)=\ell(x)$.

Now, apply (\ref{eq:prelim-boundary-primitive}) to the boundary $c-y$, and then there exists a chain $h'$ of degree $\deg(x)+1$ with $\partial h'=c-y=x-h-y$ and 
\[ \ell(h')<\ell(c-y)+B = \ell(x) + B.\]
Since $x$ shows up in $\partial h'$, there exists some generator $\widetilde{w}$ appearing in $h'$ such that the differential coefficient from $\widetilde{w}$ to $x$ is non-zero. Then every Floer cylinder $u$ from $\widetilde{w}$ to $x$ has energy 
\[ E(u)=\ell(\widetilde{w})-\ell(x) \leq \ell(h')-\ell(x)<B<C'.\]
This proves the claim.

\medskip

Next, let $u$ and $\widetilde{w}$ be the Floer cylinder and generator as in the claim. Observe that $\widetilde{w}$ is outside the pair $\{\check{\gamma},\hat{\gamma}\}$. Indeed, the local differential coefficient between $\hat{\gamma}$ and $\check{\gamma}$ vanishes by \eqref{eq:prelim-local-operators}, and for a sufficiently small perturbation their action gap is smaller than the energy needed to leave the isolating neighborhood \cite[Theorem~4.1 and Corollary~4.2]{CGGM}. Then, more precisely, we have the following four different situations:
\begin{itemize}
    \item[(i)] $\deg(\widetilde w)=\deg(\hat{\gamma})+1 = d+2$, and $u(-\infty) = \widetilde w$, $u(+\infty) = \hat{\gamma}$. 
    \item[(ii)] $\deg(\widetilde w)=\deg(\check{\gamma})+1 = d+1$, and $u(-\infty) = \widetilde w$, $u(+\infty) = \check{\gamma}$.
    \item[(iii)] $\deg(\widetilde w)=\deg(\hat{\gamma})-1 = d$, and $u(-\infty) = \hat{\gamma}$, $u(+\infty) = \widetilde w$.
    \item[(iv)] $\deg(\widetilde w)=\deg(\check{\gamma})-1 = d-1$, and $u(-\infty) = \check{\gamma}$, $u(+\infty) = \widetilde w$.
\end{itemize}
For $p$ sufficiently large, the degree of $\widetilde w$ exceeds all the degrees of the constant generators, so $\widetilde w$ comes from the perturbation of an iterate $w=x_i^j$ of a prime closed geodesic. Moreover, we claim that 
\begin{equation} \label{eq:w-iterates}
j =k_i, \quad \mbox{that is,} \quad w = x_i^{k_i}. 
\end{equation}
Indeed, by (i)-(iv) above, $\deg(\widetilde w) \in \{d-1, d, d+1, d+2\}$ and \eqref{eq:prelim-local-degree} gives 
\[ j\hat{\mu}(x_i) -(n-1) \leq \deg(\widetilde w) \leq j \hat{\mu}(x_i) + n, \]
so, $d-1-n \leq j\hat{\mu}(x_i) \leq d+n+1$. Then by \eqref{reeb-qp-mean} in Theorem~\ref{thm-reeb-quasi-prime-cijt} and the choice of $\eta$, 
\begin{align*}
    |j-k_i|\cdot \hat{\mu}(x_i) &= |j\hat{\mu}(x_i) - k_i \hat{\mu}(x_i)| \\
    &\leq |j\hat{\mu}(x_i)-d| + |k_i \hat{\mu}(x_i) - d| < n + 1 + \eta < \hat{\mu}(x_i). 
\end{align*}
Since $j-k_i$ is an integer, we have $j=k_i$, which confirms the claim.

We now use the action of the central iterate to derive the desired contradiction. Here $i\ne1$. Indeed, by (\ref{eq:w-iterates}), since $z=x_1$, $i=1$ would give $w=z^{k_1}$, while $\widetilde{w}$ lies outside the pair arising from $z^{k_1}$. In particular, the other end does not arise from an iterate $z^j$ with $j \neq k_1$. Recall that $Qp=k_1$ and $d = k_1 \hat{\mu}(z)$. Let us investigate the period difference as follows:
\begin{align*}
    \mathcal A_{\alpha}(w) - \mathcal A_{\alpha}(z^{k_1}) & = k_i T_i - k_1 T_1 \\
    & = k_i \hat\mu(x_i) \cdot \frac{T_i}{\hat{\mu}(x_i)} - k_1 \hat{\mu}(z) \cdot \frac{T_1}{\hat{\mu}(z)}\\
    & =(d + e_i) \cdot \frac{T_i}{\hat{\mu}(x_i)} - d\cdot\frac{T_1}{\hat{\mu}(z)}\\
    & = d(\theta_i-\theta_1)+e_i\theta_i.
    \end{align*}
    The third equality comes from \eqref{reeb-qp-mean} in Theorem~\ref{thm-reeb-quasi-prime-cijt} where $k_i \hat{\mu}(x_i) = d + e_i$ for some error term $e_i$ such that $|e_i| < \eta$. The action comparison at the end of Section~\ref{ssec-comp-symp-Floer}, namely (\ref{eq:energy-control}), now bounds the energy of $u$ in terms of this period difference. Then there are two cases: 

    \medskip
    
    (i) If $\theta_i = \theta_1$, then the period difference is $e_i \theta_i$ with $|e_i|< \eta$, so the estimate (\ref{eq:energy-control}) gives $E(u)\leq r_{\max}(H)\,\eta\,\theta_i+\epsilon$. By our choice of $\eta$, the first term is smaller than $C_0$, uniformly in $p$. Choosing the perturbation $\widetilde H$ so close to $k_1H$ that $\epsilon<C_0-r_{\max}(H)\,\eta\max_{1\leq i\leq r}\theta_i$, we get $E(u)<C_0$, where $C_0>0$ is the crossing energy bound for $z$ from \cite[Theorem 4.1 and Corollary 4.2]{CGGM}, independent of $p$. Contradiction. 

    \medskip
    
    (ii) If $\theta_i\neq\theta_1$, then since there are only finitely many prime closed geodesics, the absolute value of the difference between two distinct ratios admits a positive lower bound. Since $d\to\infty$ along the primes in Theorem~\ref{thm-reeb-quasi-prime-cijt}, for sufficiently large $p$ we have $E(u) \geq C'$, for the uniform constant $C'$ chosen above. Contradiction. 

\medskip

\noindent {\bf Case A.2}: {\it both $\hat{\gamma}$ and $\check{\gamma}$ carry spectral invariants in $\SH_*(D^*S^n; \Q)$}. Since both generators carry spectral invariants, we have
\begin{equation}\label{eq:non-vanishing SH}
\SH_d(D^*S^n;\Q)\neq0\quad\mbox{and}\quad\SH_{d+1}(D^*S^n;\Q)\neq0.
\end{equation}
Suppose first that $n\geq4$ is even. By our choice $N=2(n-1)$ in Theorem~\ref{thm-reeb-quasi-prime-cijt}, we have $d\equiv0\pmod{2(n-1)}$. By \eqref{eq:shift} and \eqref{eq:rings}, together with \cite[Section~3]{CJY} and \cite[Theorem~7.1(a)]{CHO}, the positive degrees in which $\SH_*(D^*S^n;\Q)$ is non-zero have the form $(2j+1)(n-1)$ or $(2j+1)(n-1)+1$, for $j\geq0$. Their residues modulo $2(n-1)$ are $n-1$ and $n$. Since $n\geq4$, neither $d$ nor $d+1$ has one of these residues. This contradicts \eqref{eq:non-vanishing SH}. Thus $n$ is odd, and we will choose a coefficient ring and apply the local BV computation.

Recall that we assume $n-1 \,| \, Q$ and by \eqref{eq:index-xi}, $\mu(z) = \hat{\mu}(z) > n-1$. Write $Q_1 = \frac{Q}{(n-1)}$. Then $k_1=Q_1p(n-1)$, where $Q_1$ is fixed as $p\to\infty$ along the primes from Theorem~\ref{thm-reeb-quasi-prime-cijt}. Also, $d=k_1\mu(z) = Q_1p\mu(z) \cdot (n-1)$. Since $\mu(z)>n-1$, there is a prime $q$ for which $v_q(\mu(z))>v_q(n-1)$, where $v_q$ denotes the exponent of $q$ in the prime factorization. \footnote{This is the only step where we use $p$ being prime, which is provided by Theorem~\ref{thm-reeb-quasi-prime-cijt}. For further comments on the proof of Case A.2, see Remark \ref{rmk-comment-B-A2}.} Take $p>\mu(z)$, so $p\neq q$. Set $m=v_q(Q_1)+v_q(\mu(z))$. Then
\begin{equation} \label{eq:division}
q^m \,| \, Q_1 p \mu(z) \quad \mbox{but} \quad q^m \nmid Q_1 p(n-1) (=k_1).
\end{equation}
In particular, both $q$ and $m$ are independent of $p$.

Next, consider the ring $R:=\Z/q^m\Z$. By \eqref{eq:prelim-local-operators}, the good iterate $z^{k_1}$ has local homology  
\begin{equation} \label{eq:local-SH-good-ring}
\SH_{*}^{\rm loc}(z^{k_1}; R) \simeq R\left<\check{\gamma}\right> \oplus R\left<\hat{\gamma}\right> = R[d] \oplus R[d+1],
\end{equation}
since the local differential already vanishes over $\Z$. Here, $R[d]$ means a copy of the ring $R$ in degree $d$; similarly for $R[d+1]$. Moreover, the local BV operator in \eqref{eq:prelim-local-operators} satisfies
\begin{equation} \label{eq:local-BV}
\mathcal D_{\rm loc}(\check{\gamma}) = \pm k_1 \hat{\gamma}.
\end{equation}
By the non-divisibility relation in \eqref{eq:division}, $k_1\neq0$ in $R$. Thus $\mathcal D_{\rm loc}$ is non-zero. We next compute the global BV operator $\Delta_d$. 

Put $s=Q_1p\mu(z)$, so $d=s(n-1)$. Since $n \geq 5$ is odd, under the degree convention in \eqref{eq:shift}, we know that the degree-$d$ symplectic homology $\SH_d(D^*S^n;R)$ is generated by $au^s$, and similarly $\SH_{d+1}(D^*S^n;R)$ is generated by the class $u^{s-1}$. Indeed, the integral groups are free by \cite[Section~3]{CJY}. Then by \cite[Theorem~4.1.1 and Corollary~6.1.2]{Abouzaid}, which holds with untwisted integer coefficients because $S^n$ is spin, there is an isomorphism $\SH_*(D^*S^n; \Z) \cong H_*(\Lambda S^n; \Z)$ that intertwines the pair-of-pants product with the loop product, and the Floer-theoretic BV operator with $\Delta_{\Lambda}$ of (\ref{eq:bv-loop}). Since both $\SH_d(D^*S^n; \Z)$ and $\SH_{d+1}(D^*S^n; \Z)$ are free of rank one, generated by $au^{s}$ and $u^{s-1}$, \cite[Theorem~16]{Menichi} gives
\[
\Delta_d(au^s)=su^{s-1} \quad\mbox{over $\Z$}.
\]
Therefore, $\Delta_d$ vanishes on $\SH_d(D^*S^n;R)$ by  \eqref{eq:division}.

Recall that by (\ref{eq:SH-HF-iso}), the canonical map $\mathrm{HF}_{d+1}(k_1H;R)\to\SH_{d+1}(D^*S^n;R)$ is injective for sufficiently large $p$. Similarly to (\ref{cont-B-C}), fix
$B:=r_{\max}(H)\cdot mC+1$, where $C$ is the constant from Theorem~\ref{thm: fin}(i). Since $n$ is odd, Theorem~\ref{thm: fin}(ii) applies to every prime $q$, including $q=2$; hence the boundary depth over $R$ is at most $mC$. Fix $C':=B+2$. Let $\mathcal D$ denote the chain-level BV operator, then take the perturbation sufficiently small that $0< \ell(\hat{\gamma})-\ell(\check{\gamma})<1$ and $\ell(\mathcal D c)\leq\ell(c)+1$ for every chain $c$, using the energy estimate in \cite[proof of Lemma~5.4, equations~(5.9)--(5.11)]{Zhao}.

Suppose that no Floer cylinder, contributing to the differential with energy less than $C'$, exits $\check{\gamma}$ or enters $\hat{\gamma}$. First, this assumption gives $\ell(\partial\check{\gamma})\leq\ell(\check{\gamma})-C'.$ By \eqref{eq:prelim-boundary-primitive} in degree $d-1$, choose a chain $h$ of degree $d$ with $\partial h=\partial\check{\gamma}$; taking $h=0$ if $\partial\check{\gamma}=0$. Then
\[
\ell(h)< \ell(\partial \check{\gamma}) + B \leq \ell(\check{\gamma})-C'+B=\ell(\check{\gamma})-2.
\]
Second, $x:=\check{\gamma}-h$ is a cycle, and denote by $[x]$ its image in $\SH_d(D^*S^n;R)$. In $\mathcal D_d(x)=\mathcal D_d(\check{\gamma})-\mathcal D_d(h)$, the second term has filtration at most $\ell(h)+1<\ell(\hat{\gamma})$. For a sufficiently small perturbation, all BV trajectories between $\check{\gamma}$ and $\hat{\gamma}$ stay in an isolating neighborhood of $z^{k_1}$ by \cite[Lemma~6.3]{Zhao}. Thus the coefficient of $\hat{\gamma}$ in $\mathcal D_d(x)$ is the local coefficient $\pm k_1\neq0$ from \eqref{eq:local-BV}. 

Third, by compatibility of the BV operator with continuation and the vanishing of $\Delta_d$ above, we have 
\[ 0 = \Delta_d([x])=[\mathcal D_d(x)] \in \SH_{d+1}(D^*S^n; R).\]
By the injectivity above, $\mathcal D_d(x)$ is already a boundary in the chosen complex. Hence by \eqref{eq:prelim-boundary-primitive} in degree $d+1$ we may choose $y$ of degree $d+2$ with $\partial y=\mathcal D_d(x)$ and $\ell(y)<\ell(\mathcal D_d(x))+B$. In particular, the coefficient of $\hat{\gamma}$ is non-zero over $R$ in the expression of $\partial y$. Therefore, some generator $\tilde y$ in $y$ has a non-zero differential coefficient at $\hat{\gamma}$. By our assumption on cylinders entering $\hat{\gamma}$, 
\[ \ell(y)\geq\ell(\tilde y)\geq\ell(\hat{\gamma})+C' = \ell(\hat{\gamma})+B+2. \]
On the other hand, $\ell(x)=\ell(\check{\gamma})$, hence $\ell(y)<\ell(\check{\gamma})+1+B<\ell(\hat{\gamma})+1+B$. This produces the desired contradiction.

Therefore, we conclude that there is at least one Floer connecting cylinder contributing to the differential that either exits $\check{\gamma}$ or enters $\hat{\gamma}$, with energy less than $C'$. Its other end has degree $d-1$ or $d+2$, respectively. The index and action estimates of Case A.1 now give the desired contradiction. 

\medskip

\noindent {\bf Case B}. {\it Assume that $z$ is odd in the sense of Section~\ref{ssec:pinching} and $n$ is odd.} In this case, we will work over both $\Z$ and $\Z/2\Z = \F_2$. 

 Apply Theorem~\ref{thm-reeb-quasi-prime-cijt} as in Case A, with $N=2$. Then $k_1=Qp$ is even, and hence $z^{k_1}$ is a bad iterate by Section~\ref{sec-reeb}. As in Case A, $\mu(z^{k_1}) = k_1\mu(z) = d$, and we denote the two generators obtained from perturbing $z^{k_1}$ by $\check{\gamma}$ and $\hat{\gamma}$, which are of degrees $d$ and $d+1$, respectively. In our homological grading, \eqref{eq:prelim-local-operators} gives the following local differential over $\Z$:
\begin{equation} \label{eq:B-local-diff}
\partial_{\rm loc}\hat{\gamma}=2\check{\gamma}, \qquad \partial_{\rm loc}\check{\gamma}=0
\end{equation}
after choosing the right sign of $\hat{\gamma}$. In particular, the local integral homology is $\Z/2\Z$ in degree $d$, and the local differential vanishes over $\F_2$.

By Theorem~\ref{thm: fin}(i), applied to $\bK = \F_2$, there exists $B>0$ ($B: = r_{\max}(H)\cdot C+1$ as in (\ref{cont-B-C}),  where $C$ is the constant of Theorem \ref{thm: fin}(i)) such that every non-zero boundary $b$ of degree $d$ in the Floer complex of $k_1H$ over $\F_2$ admits a primitive $h$ satisfying \eqref{eq:prelim-boundary-primitive}, that is,
\begin{equation} \label{eq:F2-bd-bound}
\partial h=b, \qquad \ell(h)<\ell(b)+B. 
\end{equation}

We claim that there is a Floer differential connecting cylinder of uniformly bounded energy either exiting $\hat{\gamma}$ or entering $\check{\gamma}$, with the other end outside $\{\check{\gamma},\hat{\gamma}\}$. To see this, fix $C': = B+1$ and take the perturbation sufficiently small so that $0<\ell(\hat{\gamma}) -\ell(\check{\gamma})<1$. Suppose there is no such cylinder exiting $\hat{\gamma}$ with energy at most $C'$. In the Floer complex (over $\Z$) write
\[ \partial\hat{\gamma}=2\check{\gamma}+y. \]
Then the coefficient of $\check{\gamma}$ is the local coefficient in \eqref{eq:B-local-diff}, since a cylinder leaving the isolating neighborhood has energy bounded away from zero by \cite[Theorem~4.1]{CGGM}. Every generator occurring in $y$ has action less than $\ell(\hat{\gamma})-C'$, since a non-zero differential coefficient over $\Z$ gives a connecting cylinder. Now, modulo two, we have $\partial\overline{\hat{\gamma}}=\bar y$, where a bar denotes reduction modulo two. If $\bar y\neq0$, then by \eqref{eq:F2-bd-bound} we can choose a chain $h$ of degree $d+1$ over $\F_2$ with $\partial h=\bar y$ and \[ \ell(h)<\ell(\bar y)+B<\ell(\hat{\gamma})-C'+B<\ell(\check{\gamma}).\]
If $\bar y=0$, take $h=0$. Lift $h$ to an integral chain $\tilde h$ with the same support. All coefficients of $\partial(\hat{\gamma}-\tilde h)$ are even, since $\partial\overline{\hat{\gamma}}=\bar y=\partial h$. Thus we obtain the integral chain of degree $d$
\begin{equation} \label{eq:Bock-class}
v:=\frac{\partial(\hat{\gamma}-\tilde h)}{2}=\check{\gamma}+\frac{y-\partial\tilde h}{2}. 
\end{equation}
The Floer chain complex is free over $\Z$, so $0 = \partial (2v) = 2(\partial v)$ implies $\partial v=0$. In this way, we obtain a cycle whose class $[v]\in\mathrm{HF}_d(k_1H;\Z)$ satisfies $2[v]=0$, since $2v=\partial(\hat{\gamma}-\tilde h)$. Moreover, all terms following $\check{\gamma}$ in \eqref{eq:Bock-class} have action strictly less than $\ell(\check{\gamma})$. Thus the coefficient of $\check{\gamma}$ in $v$ is $1$ and $\ell(v)=\ell(\check{\gamma})$. 

Taking $k=k_1$ and $R=\Z$, as argued above we have an injection $\iota:\mathrm{HF}_d(k_1H;\Z)\to\SH_d(D^*S^n;\Z)$ for large $p$. Moreover, $\SH_d(D^*S^n;\Z)$ is torsion-free for odd $n$, as recalled in the proof of Theorem~\ref{thm: fin}(ii). Therefore, 
\[ 2 \iota([v]) = \iota(2[v]) =\iota(0) = 0 \quad \mbox{implies that $\iota([v]) = 0$} \]
and injectivity gives $[v]=0$ in $\mathrm{HF}_d(k_1H;\Z)$. Reducing an integral primitive of $v$ modulo two shows that $\bar v$ is a boundary over $\F_2$. Choose a chain $w$ over $\F_2$ such that
\[ \partial w=\bar v, \qquad \ell(w)<\ell(\bar v)+B=\ell(\check{\gamma})+B. \]
Since the coefficient of $\check{\gamma}$ in $\partial w$ is $1$, some generator in the chain $w$ has a non-zero differential coefficient at $\check{\gamma}$. This generator is distinct from $\hat{\gamma}$, since the coefficient of $\check{\gamma}$ in $\partial\overline{\hat{\gamma}}$ is zero. Therefore, we have obtained a Floer differential connecting cylinder entering $\check{\gamma}$ with energy less than $B<C'$. This proves the claim.

\medskip

The other end of the cylinder has degree $d$ if the cylinder exits $\hat{\gamma}$ and degree $d+1$ if it enters $\check{\gamma}$. By \eqref{eq:prelim-local-degree}, for sufficiently large $p$ the end comes from some $x_i^j$ with $|j\hat{\mu}(x_i)-d|\leq n$ in either case. By \eqref{reeb-qp-mean} and \eqref{eq:index-xi}, with $a=2$ as in Case A.1, we obtain
\begin{equation} \label{est-n-Case-B}
|j-k_i|\hat{\mu}(x_i)\leq |j\hat{\mu}(x_i)-d|+|k_i\hat{\mu}(x_i)-d|<n+\eta<n+1<\hat{\mu}(x_i).
\end{equation}
Hence $j=k_i$. Since the other end is outside the pair corresponding to $z^{k_1}$, we have $i\neq1$. As in Case A.1, the difference of the Reeb periods is
\[ k_i \mathcal A_{\alpha}(x_i) -k_1 \mathcal A_{\alpha}(z) =d(\theta_i-\theta_1)+(k_i\hat{\mu}(x_i)-d)\theta_i. \]
If $\theta_i\neq\theta_1$, the absolute value of this difference tends to infinity as $p \to \infty$, so the action difference eventually exceeds $C'$, which yields a contradiction. If $\theta_i=\theta_1$, the period difference has absolute value less than $\eta\theta_i$. Choosing $\eta$ and the perturbation sufficiently small as in Case A.1 gives a contradiction to the crossing energy lower bound for $z$ from \cite[Theorem~4.1 and Corollary~4.2]{CGGM}. This completes the proof of Case B.

\medskip

Note that the estimate (\ref{est-n-Case-B}) only needs $n+\eta<\hat{\mu}(x_i)$. Therefore, Case B also holds under the weaker pinching condition (\ref{weaker-pinching-Case-B}); see Remark \ref{rmk:improve-Case-B}. Indeed, in that case Lemma~\ref{lma:pinching} with $a=1$ yields $\hat{\mu}(x_i)>n$ for all $i$. Then choosing $\eta < \min_{1 \leq i \leq r} \hat{\mu}(x_i) - n$ suffices.

\medskip

\noindent {\bf Case C}. {\it Assume that $x_1$ and $x_2$ are geometrically distinct hyperbolic prime closed geodesics.} In this case, we will work over $\F_2$. 

Let $C_0>0$ be the smaller of the crossing energy bounds from \cite[Theorem 4.1 and Corollary 4.2]{CGGM} for $x_1$ with the Hamiltonian $H$, and for $x_2$ with the Hamiltonian $G: = \frac{\mu(x_2)}{\mu(x_1)}H$. Note that $G$ is independent of $p$, and by the choice of $\sigma$ at the beginning of this section, every positive integer multiple of $ G$'s slope stays outside the period spectrum. Moreover, recall that $\sigma$ is chosen so that $\sigma > \mu(x_1) \max_{1 \leq i \leq r} \theta_i$. Then the slope of $G$ satisfies 
\[ \frac{\mu(x_2)}{\mu(x_1)}\sigma> \frac{\mu(x_2)}{\mu(x_1)} \cdot \mu(x_1) \theta_2 = \mu(x_2)\theta_2 = \hat{\mu}(x_2) \theta_2 =  T_2.\]
Also, since $\theta_2 \leq \theta_1$ by our labeling, $G$ satisfies the convexity hypothesis in \cite[Theorem~4.1]{CGGM}. Fix $0<\eta<\min\{1,\min_{1\leq i\leq r}(\widehat{\mu}(x_i)-(n+1))\}$, which is possible by (\ref{eq:index-xi}) with $a=2$, so small that $r_{\max}(H)\,\eta\max_{1\leq i\leq r}\theta_i<C_0$; this is done before the primes are chosen. Apply Theorem~\ref{thm-reeb-quasi-prime-cijt} with this $\eta$, with $N =1$ and $\ell_0=1$. For $s=1,2$, both $k_s\mu(x_s)$ and $d$ are integers, so \eqref{hyperbolic-indices} and \eqref{reeb-qp-mean} give 
\[ k_1\mu(x_1)=k_2\mu(x_2) = d.\]
This implies that $k_2G = k_2\frac{\mu(x_2)}{\mu(x_1)}H = k_1H$. Therefore, $x_2^{k_2}$ also corresponds to 1-periodic orbits of $k_1H$. 
Denote the two generators obtained by perturbing $x_s^{k_s}$ by $\check{\gamma}_s$ and $\hat{\gamma}_s$, of degrees $d$ and $d+1$, respectively. The local differential vanishes over $\F_2$ for both pairs, by \eqref{eq:prelim-local-operators}.

As in Case B, by Theorem~\ref{thm: fin}(i) (applied to $\bK = \F_2$), we may choose $B$ as in (\ref{cont-B-C}) for both degrees $d-1$ and $d$. Also, for large $p$ with $k=k_1$ and $R=\F_2$, we have an injection $\mathrm{HF}_d(k_1H;\F_2)\to\SH_d(D^*S^n;\F_2)$. Moreover, by Lemma~\ref{lma: Rab to sh} and \eqref{eq:rings}, we conclude that 
\begin{equation} \label{eq:dim-SH-cons}
\dim_{\F_2} \SH_d(D^*S^n;\F_2) \leq 1.
\end{equation}
Indeed, by \eqref{eq:shift} the degrees of $au^j$ and $u^j$ are $j(n-1)$ and $n+j(n-1)$, respectively. Since $n\geq4$ (in fact, $n\geq 3$ suffices), the two families have distinct residues modulo $n-1$, and within either family at most one value of $j$ gives degree $d$.

Fix $C':=B+1$. Similarly to the previous argument, we claim that for some $s \in \{1,2\}$, there exists a Floer differential connecting cylinder of energy at most $C'$ entering or exiting $\check{\gamma}_s$, with the other end outside $\{\check{\gamma}_s,\hat{\gamma}_s\}$. Suppose not. For $s=1,2$, every term of $\partial\check{\gamma}_s$ has action less than $\ell(\check{\gamma}_s)-C'$. By \eqref{eq:prelim-boundary-primitive} in degree $d-1$, choose $h_s$ with $\partial h_s=\partial\check{\gamma}_s$ and $\ell(h_s)<\ell(\check{\gamma}_s)$, taking $h_s=0$ if $\partial\check{\gamma}_s=0$. Thus $c_s:=\check{\gamma}_s-h_s$ is a cycle, and 
\[ [c_1], \, [c_2] \in \mathrm{HF}_d(k_1H;\F_2). \]
By injectivity and \eqref{eq:dim-SH-cons}, either one of these classes vanishes or they are equal, since the coefficient field is $\F_2$. In the latter case $[c_1+c_2]=0$. In other words, one of $c_1,c_2,c_1+c_2$ is a boundary. 

Now, denote this boundary by $c$. If $c=c_s$, then $\check{\gamma}_s$ occurs in $c$ with coefficient $1$ and $\ell(c)=\ell(\check{\gamma}_s)$. If $c=c_1+c_2$, choose $s$ so that $\ell(\check{\gamma}_s)$ is the larger of the two actions, choosing either one in case of equality. Since $\check{\gamma}_1$ and $\check{\gamma}_2$ are distinct and both remaining terms have smaller action, the same conclusion holds. By \eqref{eq:prelim-boundary-primitive} in degree $d$, write $c=\partial w$ for some chain $w$ (over $\F_2$) with $\ell(w)<\ell(\check{\gamma}_s)+B$. Some generator in $w$ therefore has a non-zero differential coefficient (see (\ref{eq:diff-coeff})) at $\check{\gamma}_s$, which confirms the existence of a Floer differential connecting cylinder entering $\check{\gamma}_s$. Moreover, since the local coefficient from $\hat{\gamma}_s$ vanishes over $\F_2$, we know that the other end of the cylinder must be outside $\{\check{\gamma}_s, \hat{\gamma}_s\}$, with energy less than $B<C'$. Contradiction, and thus we proved the claim.

Finally, we argue as at the end of Case B. The other end of this cylinder has degree $d-1$ or $d+1$. For large $p$ it comes from some $x_i^j$, and \eqref{eq:prelim-local-degree} gives $|j\hat{\mu}(x_i)-d|\leq n+1$. By our choice of $\eta$ and \eqref{reeb-qp-mean}, we have
\[ |j-k_i|\hat{\mu}(x_i)<n+1+\eta<\hat{\mu}(x_i). \]
Hence $j=k_i$ and $i\neq s$. As in Case B, either $\theta_i\neq\theta_s$ and the action difference exceeds $C'$ for large $p$, or $\theta_i=\theta_s$ and $E(u)<C_0$ by (\ref{eq:energy-control}), the choice of $\eta$ and a sufficiently small perturbation, which contradicts the crossing energy bound for $x_s$. This completes the proof of Case C. Hence, this completes the entire proof. \qed

\begin{rmk}[On the use of Theorem~\ref{thm-reeb-quasi-prime-cijt} in Case A.2]\label{rmk-comment-B-A2}
We use prime $p$ in the proof of Case A.2 precisely to guarantee that $p \neq q$ (see the argument around (\ref{eq:division})), so that the bound from Theorem~\ref{thm: fin}(ii) does not depend on $p$. Here is an alternative way to prove Case A.2 without using Theorem~\ref{thm-reeb-quasi-prime-cijt}. Let $d, k_1, ..., k_r$ be given by the classical common index jump theorem (see \cite[Theorem~5.2]{GG-LS}, with $2(n-1) \,| \, d$). Write $d=k_1\mu(z) = s(n-1)$, and choose the prime $q$ with $v_q(\mu(z)) > v_q(n-1)$ (recall $\mu(z)>n-1$), where $v_q$ is the multiplicity of the factor $q$ in the prime factorization as in the proof of Case A.2. Then set $m:= v_q(s)$. Since $\frac{s}{k_1} = \frac{\mu(z)}{n-1}$, we still have $q^m \,| \, s$ and $q^m \nmid k_1$ (because $v_q(s)-v_q(k_1)=v_q(\mu(z))-v_q(n-1)>0$). Then the same argument of Case A.2 applies over $R = \Z/q^m\Z$. Note that $m$ now depends on $s$, hence depends on $d$. However, we know $m \leq \log_q s \leq \log_q d$. Let $C$ denote the constant from Theorem~\ref{thm: fin}(i). Then, similarly to (\ref{cont-B-C}), choose $B:= r_{\max}(H) \cdot mC+1$ and $C':= B+3$, so 
\[ C' \leq r_{\max}(H) C \cdot \log_q d+ 4, \,\,\,\,\mbox{and then $C'=O(\log d)$}.\]
Then the part in the proof of Case A.2 that excludes even $n$ stays the same. For the other part, following the same argument, we arrive at the point where we need to estimate the energy of a Floer differential cylinder connecting $\hat{\gamma}$ or $\check{\gamma}$. The index analysis implies that the other end of this cylinder cannot come from $z^{k_1}$; therefore, it must be some $x_i^{k_i}$ for $2 \leq i \leq r$. Therefore, as the last part of the proof of Case A.1, their period difference is $d(\theta_i - \theta_1) + e_i \theta_i$ with $|e_i|<\eta$. If $\theta_i \neq \theta_1$, then (\ref{eq:energy-control}) gives 
\[ E(u) \geq \min_{1 \leq i \leq r} \{|\theta_i-\theta_1|\,| \, \theta_i \neq \theta_1\}\cdot d - \eta \max_{1\leq i \leq r} \theta_i - \ep.\]
When $d$ is sufficiently large, we get $E(u)>C'$, which yields the desired contradiction. If $\theta_i=\theta_1$, then the desired contradiction comes from the crossing energy bound for $z$. In this way, \ref{thm:main} can be proved with the classical common index jump theorem, bypassing Theorem~\ref{thm-reeb-quasi-prime-cijt}. A somewhat shorter argument is also possible by the bounded-gap index recurrence theorem \cite{CGG}. We have nevertheless kept Theorem~\ref{thm-reeb-quasi-prime-cijt} since working over a fixed coefficient ring makes the argument more transparent, and we expect the arithmetic control on the iterations to be useful in other problems.
\end{rmk}

\section{Proof of \MTprime} \label{sec-proof-bumpy}

The proof of \MTprime \, proceeds similarly to the proof of \ref{thm:main}, using the bumpy condition to improve the accuracy of the index estimates (and thus relax the pinching condition). 

As in Section~\ref{sec-proof}, suppose, to the contrary, that there are only finitely many prime closed geodesics $x_1, \ldots, x_r$. By Lemma~\ref{lma:pinching} with $a=0$, we have $\mu(x_i)\geq n-1$ and $\hat{\mu}(x_i)>n-1$ for every $i$. Moreover, we have 
\begin{equation} \label{eq:bumpy-iterate}
\mu(x_i^{\ell}) \geq n-1 \qquad \mbox{for every }\ell \geq 1.
\end{equation}
Indeed, in the bumpy case $\mu(x_i^{\ell}) = \mu_{\pm}(x_i^{\ell})$, and for $\ell \geq 2$ the relation in \eqref{mean-index-bounds} yields $\mu(x_i^{\ell}) \geq \ell \hat{\mu}(x_i) - (n-1) > (\ell-1)(n-1) \geq n-1$ (alternatively, one can directly apply Lemma~\ref{lma:pinching} to $x_i^{\ell}$). 

Choose an integer $\ell_0>(n+2)/\min_{1\leq i\leq r}\widehat{\mu}(x_i)$, and fix $0<\eta<1$ so small that $r_{\max}(H)\,\eta\max_{1\leq i\leq r}\theta_i<C_0$, where $H$, $\theta_i$ and the crossing energy bound $C_0$ are as in Section~5; both choices are made before the primes are chosen. Apply Theorem~\ref{thm-reeb-quasi-prime-cijt} with $N=n-1$ or $N=2(n-1)$ in
Case~A, $N=2$ in Case~B and $N=1$ in Case~C, so that $N\mid d$ and, in Case~B, $k_1=Qp$ is even along the resulting sequence of primes $p\to\infty$. Since all iterates are non-degenerate, Example~\ref{ex-nondegenerate-cijt} yields that 
 \begin{equation}\label{eq:bumpy-jump}
     \mu(x_i^{k_i+\ell}) = d + \mu(x_i^{\ell}), \qquad \mu(x_i^{k_i-\ell}) = d - \mu(x_i^{\ell})
 \end{equation}
for $1 \leq \ell \leq \ell_0$. For any hyperbolic orbit $x_s$, we have $d = k_s\mu(x_s)$, and its two generators have degrees $d$ and $d+1$. Since all mean indices are positive, the uniform boundary-depth bounds from Theorem~\ref{thm: fin} apply as in Section~\ref{sec-proof}. The prime $q$ of Case~A.2 also exists in the present setting, because $\mu(z)=\widehat{\mu}(z)>n-1$ by Lemma~\ref{lma:pinching} with $a = 0$. Similarly, we obtain a Floer differential connecting cylinder $u$ with one end at a generator perturbed from iterates of hyperbolic orbit $x_s^{k_s}$ and the other end $\widetilde w$ outside generators perturbed from $x_s^{k_s}$.

Recall that the possible degrees of $\widetilde w$ lie in $[d-1,d+2]$ in Case A, in $\{d,d+1\}$ in Case B, and in $\{d-1,d+1\}$ in Case C, as in Section~\ref{sec-proof}. For sufficiently large $p$, the other end arises from an iterate of an orbit $w=x_i^j$. In the general case its generator degree lies in $[\mu_-(w),\mu_+(w)+1]$ by \eqref{eq:prelim-local-degree}. However, under our bumpy assumption, $w$ is non-degenerate and we have $\mu(w) = \mu_{\pm}(w)$, which implies that $|\mu(w)-d|\leq2$. Then it follows from \eqref{mean-index-bounds} and \eqref{reeb-qp-mean} that 
\begin{align*}
    |j-k_i|\cdot \hat{\mu}(x_i) & \leq |j\hat{\mu}(x_i) - \mu(w)| + |\mu(w) - d| + |d-k_i \hat\mu(x_i)| \\
    & <(n-1)+2+\eta<n+2.
\end{align*}
Thus $|j-k_i|<\ell_0$ by our choice of $\ell_0$. 

For $j=k_i+\ell$ with $\ell\geq1$, \eqref{eq:bumpy-iterate} and \eqref{eq:bumpy-jump} give $\deg(\widetilde w) \geq \mu(w) \geq d+n-1$. For $j=k_i-\ell$ with $\ell\geq1$, \eqref{eq:bumpy-jump} gives $\mu(w)=d-\mu(x_i^\ell)$ exactly, so 
\[ \deg(\widetilde w)\leq d-(n-1)+1=d-n+2. \]
Note that this already holds for $a=0$. For $n\geq4$, these bounds exclude every degree in $[d-1,d+2]$ (so this covers all Cases A, B, and C). For $n=3$, the torsion-freeness of $\SH_*(D^*S^3; \Z)$ used in Case B still holds, and the bounds exclude both $d$ and $d+1$. Therefore, $j=k_i$ and $i\neq s$, since $\widetilde w$ lies outside the pair for $x_s^{k_s}$. Then the rest of the proof works in the same way: the period difference for the central iterate following \eqref{eq:w-iterates} in Case A.1 yields the desired contradiction. If $\theta_i=\theta_s$, then the energy of the cylinder $u$ will satisfy $E(u)<C_0$, and $C_0$ denotes the crossing energy bound, which also yields the desired contradiction. This completes the proof.  \qed

\section*{AI use declaration}
The results and their complete proofs in the first draft of this paper were obtained without the use of AI. All mathematical arguments were finalized during the visit of J.Z. to the IAS in the Spring of 2025. We did not release this manuscript until now, as we were attempting to remove the extra conditions on the hyperbolic geodesic for spheres of even dimension. However, we release it now in the wake of OpenAI's publication of a potential solution to the problem of the existence of infinitely many closed geodesics on every Riemannian sphere. In particular, the key step of using the product operator in Rabinowitz Floer homology to obtain a uniform bound on the boundary depth of symplectic homology in our paper significantly simplifies and generalizes the latter argument. At the final stage of writing this paper, AI was used for proofreading and literature search. During the revision, AI also suggested Example \ref{ex-ellipsoid}, a simplification of the index arguments in the proof of Case A of the \ref{thm:main} and Remark \ref{rmk-comment-B-A2}. 

%and suggested to compare ${\rm Cr}_{\SH}(\Theta)$ with ${\rm Cr}_{\SH}(\Theta_{\Z})$, which results in the last inequality in (\ref{eq:three-inequalities}) and completes the proof of Lemma \ref{lma:rfh-inverse-cost}}.

\section*{Acknowledgments}
We thank Claude Viterbo for suggesting to include strictly negative mean-indices in Proposition \ref{thm: Rab}.
E.S. was partially supported by an NSERC Discovery grant, by the Courtois chair in fundamental research, by a Sloan research fellowship, by an FRQNT teams grant, and, at the IAS, by the National Science Foundation under Grant No. DMS-1926686 during the academic year 2024-2025 as {von Neumann Fellow} and by an anonymous donor during the academic year 2026-2027. He thanks the IAS for its hospitality and a wonderful research atmosphere.

J.Z. is partially supported by the National Key R\&D Program of China (Grant No.~2023YFA1010500), and by the NSFC Grants No.~12301081, No.~12511540054, No.~12361141812, and No.~12631007. An almost final draft of this paper was completed when J.Z. visited the IAS in November 2026. He thanks Michael Hutchings for the invitation and also thanks the Institute for its hospitality and active research environment.

\

\bibliographystyle{amsplain}
\bibliography{biblio_PCIJT,references_RFH}

@article{Har89,
	author = {Harman, Glyn},
	doi = {10.1112/jlms/s2-39.3.405},
	fjournal = {Journal of the London Mathematical Society. Second Series},
	issn = {0024-6107,1469-7750},
	journal = {J. London Math. Soc. (2)},
	mrclass = {11J13},
	mrreviewer = {Antal\ Balog},
	number = {3},
	pages = {405--413},
	title = {Simultaneous {D}iophantine approximation with primes},
	url = {https://doi.org/10.1112/jlms/s2-39.3.405},
	volume = {39},
	year = {1989}}

@article{GG-LS,
	author = {Ginzburg, Viktor L. and G{\"u}rel, Ba{\c{s}}ak Z.},
	doi = {10.1007/s00209-019-02361-2},
	fjournal = {Mathematische Zeitschrift},
	journal = {Math. Z.},
	number = {1-2},
	pages = {515--582},
	title = {{Lusternik}--{Schnirelmann} theory and closed {Reeb} orbits},
	url = {https://doi.org/10.1007/s00209-019-02361-2},
	volume = {295},
	year = {2020}}

@article{SZ92,
	author = {Salamon, Dietmar and Zehnder, Eduard},
	doi = {10.1002/cpa.3160451004},
	journal = {Comm. Pure Appl. Math.},
	number = {10},
	pages = {1303--1360},
	title = {Morse theory for periodic solutions of {Hamiltonian} systems and the {Maslov} index},
	url = {https://doi.org/10.1002/cpa.3160451004},
	volume = {45},
	year = {1992}}

@unpublished{CGG,
	author = {{\c{C}}ineli, Erman and Ginzburg, Viktor L. and G{\"u}rel, Ba{\c{s}}ak Z.},
	note = {To appear in Annals of Mathematics; final author version \href{https://arxiv.org/abs/2410.13093v4}{arXiv:2410.13093v4}},
	title = {Closed orbits of dynamically convex {Reeb} flows: towards the {HZ}- and multiplicity conjectures},
	url = {https://arxiv.org/abs/2410.13093v4},
	year = {2026}}

@article{DLWZ,
	author = {Duan, Huagui and Long, Yiming and Wang, Wei and Zhu, Chaofeng},
	doi = {10.1007/s11464-026-0056-1},
	journal = {Frontiers of Mathematics},
	note = {Published online},
	pages = {1--14},
	title = {On the common index jump theorem and further developments},
	url = {https://doi.org/10.1007/s11464-026-0056-1},
	year = {2026}}

@unpublished{DSXZ,
	author = {Dickstein, Adi and Shelukhin, Egor and Xie, Dong and Zhang, Jun},
	note = {In progress},
	title = {Barcodes and minimal multiplicity on {F}insler spheres}}

@unpublished{DSX,
	author = {Dickstein, Adi and Shelukhin, Egor and Xie, Dong},
	note = {Forthcoming},
	title = {The filtered free loop space homology of the {K}atok-{Z}iller spheres}}

@article{LeC-Y,
	author = {Le Calvez, Patrice and Yoccoz, Jean-Christophe},
	doi = {10.2307/2952463},
	fjournal = {Annals of Mathematics. Second Series},
	issn = {0003-486X,1939-8980},
	journal = {Ann. of Math. (2)},
	mrclass = {58F20 (55M20)},
	mrreviewer = {L.\ Guillou},
	number = {2},
	pages = {241--293},
	title = {Un th\'eor\`eme d'indice pour les hom\'eomorphismes du plan au voisinage d'un point fixe},
	url = {https://doi-org.proxy.library.nd.edu/10.2307/2952463},
	volume = {146},
	year = {1997}}

@article{GG-pseudorotation,
	author = {Ginzburg, Viktor L. and G\"urel, Ba\c sak Z.},
	doi = {10.1007/s00222-018-0818-9},
	fjournal = {Inventiones Mathematicae},
	issn = {0020-9910,1432-1297},
	journal = {Invent. Math.},
	mrclass = {53D40 (37J10 37J45)},
	number = {3},
	pages = {1081--1130},
	title = {Hamiltonian pseudo-rotations of projective spaces},
	url = {https://doi-org.proxy.library.nd.edu/10.1007/s00222-018-0818-9},
	volume = {214},
	year = {2018}}

@book{CdeSGO,
	author = {Chazal, Fr\'ed\'eric and de Silva, Vin and Glisse, Marc and Oudot, Steve},
	doi = {10.1007/978-3-319-42545-0},
	isbn = {978-3-319-42543-6; 978-3-319-42545-0},
	mrclass = {55N10 (16G20 55U10)},
	mrreviewer = {Henry\ Hugh\ Adams},
	pages = {x+120},
	publisher = {Springer, [Cham]},
	series = {SpringerBriefs in Mathematics},
	title = {The structure and stability of persistence modules},
	url = {https://doi-org.proxy.library.nd.edu/10.1007/978-3-319-42545-0},
	year = {2016}}

@article{Schmahl,
	author = {Schmahl, Maximilian},
	doi = {10.4310/hha.2022.v24.n1.a6},
	fjournal = {Homology, Homotopy and Applications},
	issn = {1532-0073,1532-0081},
	journal = {Homology Homotopy Appl.},
	mrclass = {55N31 (16G20)},
	mrreviewer = {Haibin\ Hang},
	number = {1},
	pages = {117--128},
	title = {Structure of semi-continuous q-tame persistence modules},
	url = {https://doi-org.proxy.library.nd.edu/10.4310/hha.2022.v24.n1.a6},
	volume = {24},
	year = {2022}}

@incollection{Anosov-ICM,
	address = {Providence, RI},
	author = {Anosov, D. V.},
	booktitle = {Twenty Lectures Delivered at the International Congress of Mathematicians in Vancouver, 1974},
	doi = {10.1090/trans2/109/13},
	note = {Russian original in Proc. Internat. Congr. Math. (Vancouver, 1974), vol.~2 (1975), pp.~293--297. English translation},
	pages = {81--85},
	publisher = {American Mathematical Society},
	series = {Amer. Math. Soc. Transl. Ser. 2},
	title = {Geodesics in {Finsler} geometry},
	volume = {109},
	year = {1977}}

@article{DuanLongWang-cross,
	author = {Duan, Huagui and Long, Yiming and Wang, Wei},
	doi = {10.1007/s00526-016-1075-7},
	fjournal = {Calculus of Variations and Partial Differential Equations},
	journal = {Calc. Var. Partial Differential Equations},
	number = {6},
	pages = {Art. 145, 28},
	title = {The enhanced common index jump theorem for symplectic paths and non-hyperbolic closed geodesics on {F}insler manifolds},
	volume = {55},
	year = {2016}}

@article{Wang-Anosov,
	author = {Wang, Wei},
	doi = {10.1016/j.aim.2012.04.006},
	fjournal = {Advances in Mathematics},
	journal = {Adv. Math.},
	number = {4-6},
	pages = {1597--1617},
	title = {On a conjecture of {A}nosov},
	volume = {230},
	year = {2012}}

@article{DuanXie-elliptic,
	author = {Duan, Huagui and Xie, Dong},
	doi = {10.1016/j.jfa.2023.109861},
	fjournal = {Journal of Functional Analysis},
	journal = {J. Funct. Anal.},
	number = {8},
	pages = {Paper No. 109861, 20},
	title = {Multiplicity of closed geodesics on bumpy {F}insler manifolds with elliptic closed geodesics},
	volume = {284},
	year = {2023}}

@article{S-HZ,
	author = {Shelukhin, Egor},
	doi = {10.4007/annals.2022.195.3.1},
	fjournal = {Annals of Mathematics. Second Series},
	journal = {Ann. of Math. (2)},
	number = {3},
	pages = {775--839},
	title = {On the {H}ofer-{Z}ehnder conjecture},
	volume = {195},
	year = {2022}}

@book{HZ-book,
	author = {Hofer, Helmut and Zehnder, Eduard},
	doi = {10.1007/978-3-0348-0104-1},
	note = {Reprint of the 1994 edition},
	publisher = {Birkh\"{a}user Verlag, Basel},
	series = {Modern Birkh\"{a}user Classics},
	title = {Symplectic invariants and {H}amiltonian dynamics},
	year = {2011}}

@incollection{Long11,
	author = {Long, Yiming},
	booktitle = {Progress in variational methods},
	doi = {10.1142/9789814327848_0008},
	isbn = {978-981-4327-83-1; 981-4327-83-2},
	mrclass = {58E10 (37J45 53C22 53C60)},
	mrreviewer = {Victor\ Bangert},
	pages = {107--125},
	publisher = {World Sci. Publ., Hackensack, NJ},
	series = {Nankai Ser. Pure Appl. Math. Theoret. Phys.},
	title = {Recent progress on closed geodesics in some compact simply connected manifolds},
	volume = {7},
	year = {2011}}

@article{Gutt-CZ,
	author = {Gutt, Jean},
	doi = {10.5802/afst.1430},
	fjournal = {Annales de la Facult\'e{} des Sciences de Toulouse. Math\'ematiques. S\'erie 6},
	issn = {0240-2963,2258-7519},
	journal = {Ann. Fac. Sci. Toulouse Math. (6)},
	mrclass = {53D12 (37J10)},
	mrreviewer = {Vincent\ Humili\`ere},
	number = {4},
	pages = {907--932},
	title = {Generalized {C}onley-{Z}ehnder index},
	url = {https://doi.org/10.5802/afst.1430},
	volume = {23},
	year = {2014}}

@article{Rademacher07,
	author = {Rademacher, Hans-Bert},
	doi = {10.1017/S0143385706001064},
	fjournal = {Ergodic Theory and Dynamical Systems},
	issn = {0143-3857,1469-4417},
	journal = {Ergodic Theory Dynam. Systems},
	mrclass = {53C22 (53C60 58E10)},
	mrreviewer = {Yiming\ Long},
	number = {3},
	pages = {957--969},
	title = {Existence of closed geodesics on positively curved {F}insler manifolds},
	url = {https://doi.org/10.1017/S0143385706001064},
	volume = {27},
	year = {2007}}

@misc{CS,
	author = {Chas, Moira and Sullivan, Dennis},
	note = {\href{https://arxiv.org/pdf/math/9911159v1}{arXiv:math/9911159v1}},
	title = {{String topology}},
	year = {1999}}

@article{CFO,
	author = {Cieliebak, Kai and Frauenfelder, Urs and Oancea, Alexandru},
	doi = {10.24033/asens.2137},
	journal = {Ann. Sci. \'Ec. Norm. Sup\'er. (4)},
	number = {6},
	pages = {957--1015},
	title = {{Rabinowitz Floer homology and symplectic homology}},
	volume = {43},
	year = {2010}}

@article{CHO,
	archiveprefix = {arXiv},
	author = {Cieliebak, Kai and Hingston, Nancy and Oancea, Alexandru},
	doi = {10.1112/S0010437X25102819},
	eprint = {2008.13161v3},
	journal = {Compos. Math.},
	number = {12},
	pages = {3140--3212},
	title = {{Poincar\'e} duality for loop spaces},
	url = {https://arxiv.org/abs/2008.13161v3},
	volume = {161},
	year = {2025}}

@misc{COS,
	author = {Cieliebak, Kai and Oancea, Alexandru and Shelukhin, Egor},
	note = {\href{https://arxiv.org/pdf/2608.04691v1}{arXiv:2608.04691v1}},
	title = {{Resonances and string point invertibility for compact rank one symmetric spaces}},
	year = {2026}}

@article{HR,
	author = {Hingston, Nancy and Rademacher, Hans-Bert},
	doi = {10.4310/jdg/1357141508},
	journal = {J. Differential Geom.},
	number = {1},
	pages = {133--174},
	title = {{Resonance for loop homology of spheres}},
	volume = {93},
	year = {2013}}

@article{Menichi,
	author = {Menichi, Luc},
	doi = {10.4171/CMH/155},
	journal = {Comment. Math. Helv.},
	note = {With an appendix by G.~Gaudens and L.~Menichi},
	number = {1},
	pages = {135--157},
	title = {{String topology for spheres}},
	volume = {84},
	year = {2009}}

@article{Uebele,
	author = {Uebele, Peter},
	doi = {10.4310/JSG.2019.v17.n4.a7},
	journal = {J. Symplectic Geom.},
	number = {4},
	pages = {1201--1250},
	title = {{Periodic Reeb flows and products in symplectic homology}},
	volume = {17},
	year = {2019}}

@article{CGGM,
	author = {{\c{C}}ineli, Erman and Ginzburg, Viktor L. and G{\"u}rel, Ba{\c{s}}ak Z. and Mazzucchelli, Marco},
	doi = {10.1016/j.aim.2025.110709},
	journal = {Adv. Math.},
	pages = {110709},
	title = {Invariant sets and hyperbolic closed {Reeb} orbits},
	volume = {484},
	year = {2026}}

@article{Zhao,
	author = {Zhao, Jingyu},
	doi = {10.4310/JSG.2019.v17.n5.a9},
	journal = {J. Symplectic Geom.},
	number = {5},
	pages = {1513--1578},
	title = {Periodic symplectic cohomologies},
	volume = {17},
	year = {2019}}

@article{CO-ES,
	author = {Cieliebak, Kai and Oancea, Alexandru},
	doi = {10.2140/agt.2018.18.1953},
	journal = {Algebr. Geom. Topol.},
	number = {4},
	pages = {1953--2130},
	title = {Symplectic homology and the {Eilenberg}--{Steenrod} axioms},
	volume = {18},
	year = {2018}}

@incollection{CJY,
	address = {Basel},
	author = {Cohen, Ralph L. and Jones, John D. S. and Yan, Jun},
	booktitle = {Categorical decomposition techniques in algebraic topology},
	doi = {10.1007/978-3-0348-7863-0_5},
	note = {\href{https://arxiv.org/abs/math/0210353}{arXiv:math/0210353}},
	pages = {77--92},
	publisher = {Birkh{\"a}user},
	series = {Progr. Math.},
	title = {The loop homology algebra of spheres and projective spaces},
	volume = {215},
	year = {2004}}

@article{GG-CCR,
	author = {Ginzburg, Viktor L. and G{\"u}rel, Ba{\c{s}}ak Z.},
	doi = {10.1093/imrn/rnx137},
	journal = {Int. Math. Res. Not. IMRN},
	number = {3},
	pages = {761--798},
	title = {{Conley} conjecture revisited},
	year = {2019}}

@article{KS-bounds,
	author = {Kislev, Asaf and Shelukhin, Egor},
	doi = {10.2140/gt.2021.25.3257},
	journal = {Geom. Topol.},
	number = {7},
	pages = {3257--3350},
	title = {Bounds on spectral norms and barcodes},
	volume = {25},
	year = {2021}}

@article{CB,
	author = {Crawley-Boevey, William},
	doi = {10.1142/S0219498815500668},
	journal = {J. Algebra Appl.},
	note = {\href{https://arxiv.org/pdf/1210.0819v3}{arXiv:1210.0819v3}},
	number = {5},
	pages = {1550066},
	title = {{Decomposition of pointwise finite-dimensional persistence modules}},
	volume = {14},
	year = {2015}}

@article{GromollMeyer,
	author = {Gromoll, Detlef and Meyer, Wolfgang},
	doi = {10.4310/jdg/1214429070},
	journal = {J. Differential Geom.},
	pages = {493--510},
	title = {Periodic geodesics on compact {Riemannian} manifolds},
	volume = {3},
	year = {1969}}

@article{Franks92,
	author = {Franks, John},
	doi = {10.1007/BF02100612},
	journal = {Invent. Math.},
	pages = {403--418},
	title = {Geodesics on {$S^2$} and periodic points of annulus homeomorphisms},
	volume = {108},
	year = {1992}}

@article{Bangert93,
	author = {Bangert, Victor},
	doi = {10.1142/S0129167X93000029},
	journal = {Internat. J. Math.},
	pages = {1--10},
	title = {On the existence of closed geodesics on two-spheres},
	volume = {4},
	year = {1993}}

@misc{OpenAISpheres,
	author = {{OpenAI}},
	howpublished = {\mbox{OpenAI} Math Release preprint \href{https://github.com/openai/math/blob/main/preprints/Infinitely-many-closed-geodesic-images-on-every-Riemannian-sphere-September-24-2026/paper.pdf}{OAI:Infinitely-many-closed-geodesic-images-on-every-Riemannian-sphere-September-24-2026}},
	title = {Infinitely many closed geodesic images on every {Riemannian} sphere},
	year = {2026}}

@misc{ChenDengZhang,
	author = {Chen, Zhiqi and Deng, Shaoqiang and Zhang, Hui},
	note = {\href{https://arxiv.org/abs/2610.21054}{arXiv:2610.21054}},
	title = {Infinitely many closed geodesic images on simply connected compact rank-one symmetric spaces},
	year = {2026}}

@article{Katok73,
	author = {Katok, A. B.},
	doi = {10.1070/IM1973v007n03ABEH001958},
	journal = {Math. USSR-Izv.},
	number = {3},
	pages = {535--571},
	title = {Ergodic perturbations of degenerate integrable {Hamiltonian} systems},
	volume = {7},
	year = {1973}}

@article{Ziller83,
	author = {Ziller, Wolfgang},
	doi = {10.1017/S0143385700001851},
	journal = {Ergodic Theory Dynam. Systems},
	number = {1},
	pages = {135--157},
	title = {Geometry of the {Katok} examples},
	volume = {3},
	year = {1983}}

@article{BangertLong,
	author = {Bangert, Victor and Long, Yiming},
	doi = {10.1007/s00208-009-0401-1},
	journal = {Math. Ann.},
	number = {2},
	pages = {335--366},
	title = {The existence of two closed geodesics on every {Finsler} 2-sphere},
	volume = {346},
	year = {2010}}

@article{Hi84,
	author = {Hingston, Nancy},
	doi = {10.4310/jdg/1214438424},
	journal = {J. Differential Geom.},
	pages = {85--116},
	title = {Equivariant {Morse} theory and closed geodesics},
	volume = {19},
	year = {1984}}

@book{RadMorse,
	address = {Bonn},
	author = {Rademacher, Hans-Bert},
	publisher = {Universit\"at Bonn},
	series = {Bonner Math. Schriften},
	title = {{Morse-Theorie} und geschlossene {Geod\"atische}},
	volume = {229},
	year = {1992}}

@article{DuanElliptic,
	author = {Duan, Huagui},
	doi = {10.1016/j.jde.2016.02.025},
	journal = {J. Differential Equations},
	number = {12},
	pages = {8388--8402},
	title = {Two elliptic closed geodesics on positively curved {Finsler} spheres},
	volume = {260},
	year = {2016}}

@article{DuanXie,
	author = {Duan, Huagui and Xie, Dong},
	doi = {10.1515/crelle-2025-0081},
	journal = {J. Reine Angew. Math.},
	pages = {259--283},
	title = {On the minimal number of closed geodesics on positively curved {Finsler} spheres},
	volume = {830},
	year = {2026}}

@article{CGHHL,
	author = {Cristofaro-Gardiner, Dan and Hryniewicz, Umberto and Hutchings, Michael and Liu, Hui},
	doi = {10.1090/jams/1072},
	journal = {J. Amer. Math. Soc.},
	pages = {915--983},
	title = {Proof of {Hofer-Wysocki-Zehnder}'s two or infinity conjecture},
	volume = {39},
	year = {2026}}

@article{HWZ98,
	author = {Hofer, Helmut and Wysocki, Krzysztof and Zehnder, Eduard},
	doi = {10.2307/120994},
	journal = {Ann. of Math. (2)},
	pages = {197--289},
	title = {The dynamics on three-dimensional strictly convex energy surfaces},
	volume = {148},
	year = {1998}}

@article{AM17,
	author = {Abreu, Miguel and Macarini, Leonardo},
	doi = {10.1007/s11784-016-0348-2},
	journal = {J. Fixed Point Theory Appl.},
	number = {1},
	pages = {175--204},
	title = {Multiplicity of periodic orbits for dynamically convex contact forms},
	volume = {19},
	year = {2017}}

@article{GGM18,
	author = {Ginzburg, Viktor L. and G{\"u}rel, Ba{\c{s}}ak Z. and Macarini, Leonardo},
	doi = {10.1007/s11856-018-1769-y},
	journal = {Israel J. Math.},
	number = {1},
	pages = {407--453},
	title = {Multiplicity of closed {Reeb} orbits on prequantization bundles},
	volume = {228},
	year = {2018}}

@article{Hingston93,
	author = {Hingston, Nancy},
	doi = {10.1155/S1073792893000285},
	journal = {Internat. Math. Res. Notices},
	number = {9},
	pages = {253--262},
	title = {On the growth of the number of closed geodesics on the two-sphere},
	year = {1993}}

@misc{BSWX,
	archiveprefix = {arXiv},
	author = {Bai, Shaoyun and Shelukhin, Egor and Wilkins, Nicholas and Xu, Guangbo},
	eprint = {2607.25960},
	howpublished = {arXiv:2607.25960},
	primaryclass = {math.SG},
	title = {Quantum {Steenrod} powers and {Hamiltonian} maps},
	url = {https://arxiv.org/abs/2607.25960},
	year = {2026}}

@unpublished{MS,
	author = {Mazzucchelli, Marco and Shelukhin, Egor},
	note = {Forthcoming},
	title = {The closed geodesics conjecture for {Riemannian} spheres}}

@article{CGGM-barcode,
	author = {{\c{C}}ineli, Erman and Ginzburg, Viktor L. and G{\"u}rel, Ba{\c{s}}ak Z. and Mazzucchelli, Marco},
	doi = {10.1007/s00029-025-01062-5},
	journal = {Selecta Math. (N.S.)},
	number = {4},
	pages = {Paper No. 64},
	title = {On the barcode entropy of {Reeb} flows},
	volume = {31},
	year = {2025}}

@incollection{Abouzaid,
	address = {Z{\"u}rich},
	author = {Abouzaid, Mohammed},
	booktitle = {Free loop spaces in geometry and topology},
	doi = {10.4171/153},
	editor = {Latschev, Janko and Oancea, Alexandru},
	note = {\href{https://arxiv.org/abs/1312.3354}{arXiv:1312.3354}},
	pages = {271--485},
	publisher = {Eur. Math. Soc.},
	series = {IRMA Lect. Math. Theor. Phys.},
	title = {Symplectic cohomology and {Viterbo}'s theorem},
	volume = {24},
	year = {2015}}

@book{doCarmo92,
	address = {Boston, MA},
	author = {do Carmo, Manfredo Perdig{\~a}o},
	note = {Translated from the second Portuguese edition by Francis Flaherty},
	publisher = {Birkh{\"a}user Boston},
	series = {Mathematics: Theory \& Applications},
	title = {Riemannian geometry},
	year = {1992}}

@book{Klingenberg95,
	address = {Berlin},
	author = {Klingenberg, Wilhelm P. A.},
	doi = {10.1515/9783110905120},
	edition = {Second},
	publisher = {Walter de Gruyter \& Co.},
	series = {De Gruyter Studies in Mathematics},
	title = {Riemannian geometry},
	volume = {1},
	year = {1995}}

@article{KnieperWeiss94,
	author = {Knieper, Gerhard and Weiss, Howard},
	doi = {10.4310/jdg/1214454871},
	journal = {J. Differential Geom.},
	number = {2},
	pages = {229--249},
	title = {A surface with positive curvature and positive topological entropy},
	volume = {39},
	year = {1994}}

\

\end{document}